\documentclass[11pt,reqno,letterpaper]{amsart}
\usepackage[T1]{fontenc}
\usepackage{lmodern,amssymb}
\usepackage[hmargin=1.15in,vmargin=1.05in,footskip=30pt]{geometry}
\usepackage{microtype,graphicx,enumitem,needspace}
\usepackage{xcolor}
\usepackage{tikz}
\usetikzlibrary{arrows.meta,decorations.markings,calc}

\definecolor{mathInk}{RGB}{32,36,38}
\definecolor{mathAccA}{RGB}{14,74,82}
\definecolor{mathAccB}{RGB}{158,92,30}
\definecolor{mathMuted}{RGB}{142,147,145}
\definecolor{mathWash}{RGB}{239,244,244}
\definecolor{mathStrip}{RGB}{246,247,247}

\tikzset{
  rayarrow/.style={
    postaction={decorate},
    decoration={markings, mark=at position #1 with {\arrow[scale=0.92]{Stealth[length=4.0pt,width=2.8pt]}}}
  },
  rayarrow/.default=0.55
}

\setlist{leftmargin=*,topsep=4pt,itemsep=3pt,parsep=0pt}
\newtheorem{theorem}{Theorem}

\newtheorem{lemma}{Lemma}
\newtheorem{proposition}{Proposition}
\newcommand{\figref}[1]{Figure~\ref{fig:#1}}
\newcommand{\secref}[1]{Section~\ref{sec:#1}}

\usepackage[hidelinks]{hyperref}
\newcommand{\area}{\operatorname{area}}

\newcommand{\supp}{\operatorname{supp}}
\newcommand{\R}{\mathbb R}

\title[Positive metric entropy in convex billiards]{Density of positive metric entropy in convex billiards}
\author{Ren Asagiri\textsuperscript{1}}
\address[Ren Asagiri]{Stanford University, 450 Jane Stanford Way, Stanford, CA 94305-2004, USA}
\email{\href{mailto:renasagiri@eidarc.com}{renasagiri@eidarc.com}}
\author{Bo Chen\textsuperscript{2}}
\address[Bo Chen]{The University of Hong Kong, Pokfulam, Hong Kong}
\email{\href{mailto:b0chen@connect.hku.hk}{b0chen@connect.hku.hk}}
\author{Yixiong Chen\textsuperscript{3}}
\address[Yixiong Chen]{Johns Hopkins University, 3400 N. Charles Street, Baltimore, MD 21218, USA}
\email{\href{mailto:ychen646@jh.edu}{ychen646@jh.edu}}
\date{}
\hypersetup{pdftitle={Density of positive metric entropy in convex billiards},
  pdfauthor={Ren Asagiri, Bo Chen, Yixiong Chen},pdfsubject={Billiard dynamics and Liouville measure}}
\begin{document}
\setlength{\skip\footins}{11pt plus 4pt}
\begin{abstract}
We prove that every smooth convex planar billiard admits arbitrarily small $C^\infty$ perturbations with positive metric entropy for Liouville measure.
A single perturbation produces disjoint invariant open sets of positive entropy accumulating at grazing and, for tables of positive curvature, may be confined to any prescribed open arc.
Real analytic tables with positive metric entropy are also $C^\infty$ dense.
We use equality of action at consecutive phases of a periodic orbit to join their invariant manifolds.
Along this connection we construct a long return, reserving one reflection to restore eight heteroclinic arcs.
\end{abstract}
\vspace*{-32pt}
\maketitle
\footnotetext[1]{\,Stanford University\qquad
  \textsuperscript{2}\,University of Hong Kong\qquad
  \textsuperscript{3}\,Johns Hopkins University}
\vspace{-16pt}
\section{Introduction}\label{sec:intro}

\begin{figure}[!ht]
\centering
\begin{tikzpicture}[x=1cm,y=1cm,font=\small,text=mathInk]
 \begin{scope}[shift={(-4.55,-.22)}]
\coordinate (hit0) at (2.240106804,0.149784629);
\coordinate (hit1) at (1.651324804,1.068583793);
\coordinate (hit2) at (0.942924677,1.462923386);
\coordinate (hit3) at (-0.091231000,1.451157073);
\coordinate (hit4) at (-2.023480911,0.624525632);
\coordinate (hit5) at (-2.708198631,-0.010446783);
\coordinate (hit6) at (-2.752054796,-0.318357329);
\coordinate (hit7) at (-2.486841802,-0.627965147);
\coordinate (hit8) at (-0.887285378,-1.148094183);
\coordinate (hit9) at (1.442535473,-1.281815568);
\coordinate (hit10) at (2.103073643,-1.016645490);
\coordinate (hit11) at (2.332660842,-0.617069986);
  \draw[mathInk,line width=.82pt] plot[smooth cycle,domain=0:357,samples=120] ({2.53*(cos(\x)+.112*cos(-2*\x-139.801702012))},
                    {1.40*(sin(\x)+.112*sin(-2*\x-139.801702012))});
  \draw[mathAccB,line width=1.9pt,line cap=round]
      plot[smooth,domain=56:80,samples=32] ({2.53*(cos(\x)+.112*cos(-2*\x-139.801702012))},
                    {1.40*(sin(\x)+.112*sin(-2*\x-139.801702012))});
  \node[mathAccB] at (.90,1.92) {$I$};
  \foreach \i in {0,...,11}{
    \pgfmathtruncatemacro{\j}{mod(\i+1,12)}
    \draw[mathAccA!82,line width=.48pt] (hit\i) -- (hit\j);
    \fill[mathAccA] (hit\i) circle (.95pt);
  }
  \foreach \i/\j in {0/1,3/4,7/8,9/10}{
    \path[mathAccA,line width=.48pt,rayarrow=.51] (hit\i) -- (hit\j);
  }
  \fill[mathAccB] (hit6) circle (1.5pt);
  \draw[mathAccB,line width=.47pt] (hit6) circle (.125);
  \node[left=4.5pt,mathAccB] at (hit6) {$A$};
  \draw[mathAccB,densely dotted,line width=.51pt]
    ($(hit6)+(40:.125)$) -- (-1.58,.51)
    ($(hit6)+(-40:.125)$) -- (-1.68,-.15);
  \begin{scope}[shift={(-.1,-.15)}]
   \draw[mathMuted,densely dashed,line width=.52pt] (-1.55,0) -- (1.58,0);
   \draw[mathAccA,line width=.72pt,rayarrow=.39] (-1.45,0.65606970) -- (0,0);
   \draw[mathAccA,line width=.72pt,rayarrow=.91] (0,0) -- (1.45,0.65606970);
   \fill[mathAccB] (0,0) circle (1.5pt);
   \draw[mathInk,line width=.56pt] (.65,0) arc(0:24.344938:.65);
   \node at (1.03,.221) {$\varphi$};
  \end{scope}
 \end{scope}
 \node at (-4.68,-1.95) {(a)};
 \begin{scope}[shift={(-.92,-1.34)}]
  \def\xmax{4.43}
  \draw[mathInk,line width=.55pt] (0,2.68) rectangle (\xmax,0);
  \node[left] at (0,0) {$0$};
  \node[left] at (0,2.68) {$\eta$};
  \node[above] at (0,2.79) {$\varphi$};
  \node[below] at (2.21,-.015) {$s$};
  \draw[mathAccB,line width=1.7pt,line cap=round] (3.83,2.68) -- (4.29,2.68);
  \node[above=.5pt,mathAccB] at (4.06,2.68) {$\widetilde I$};
  \foreach \level/\amp in {.125/.022,.24/.025,.61/.038,1.27/.052,2.35/.084,2.48/.085}{
    \draw[mathMuted,densely dotted,line width=.60pt] plot[samples=76,domain=0:4.43]
       (\x,{\level+\amp*cos(720*\x/4.43+24)});
  }
  \foreach \y/\amp/\numlevels/\radx/\rady/\num in
     {1.82/.070/6/.163/.095/1,.940/.048/9/.115/.063/2,.420/.038/13/.078/.042/3}{
    \foreach \i in {1,...,\numlevels}{
      \pgfmathsetmacro{\arcpoint}{4.43*(\i-.5)/\numlevels}
      \pgfmathsetmacro{\philevel}{\y+\amp*cos(720*\arcpoint/4.43+24)}
      \draw[mathAccA,line width=.55pt,fill=mathAccA!21]
            (\arcpoint,\philevel) ellipse (\radx cm and \rady cm);
    }
    \node[left,mathAccA] at (-.025,\y) {$S_{\num}$};
  }
  \draw[mathAccB,line width=.62pt] (3.82,1.64) rectangle (4.30,2.004);
  \draw[mathAccB,densely dotted,line width=.54pt] (4.30,2.004) -- (5.25,2.32)
     (4.30,1.64) -- (5.25,.37);
  \begin{scope}[shift={(5.25,.37)}]
    \draw[mathAccB,line width=.58pt,fill=mathWash] (0,0) rectangle (2.40,1.95);
    \foreach \x/\y in {.19/1.25,.98/.74,1.77/.23}{
       \draw[mathAccA,fill=white,line width=.55pt]
             (\x,\y) rectangle ++(.44,.47);
    }
    \node[mathAccA] at (.52,.46) {$\Omega_1$};
    \node[above] at (1.20,2.06) {$B^{m_1}\Omega_1=\Omega_1$};
  \end{scope}
 \end{scope}
 \node at (2.85,-1.95) {(b)};
\end{tikzpicture}
\caption{(a) Computed periodic orbit through $I$ on a reference table, with the reflection at $A$ enlarged in the tangent frame.
(b) The normal displacement takes $I$ to $\widetilde I$. The sketch shows components of $S_j$, invariant curves (dotted) and $\Omega_1$ with its three holes.}
\label{fig:grazing}
\end{figure}
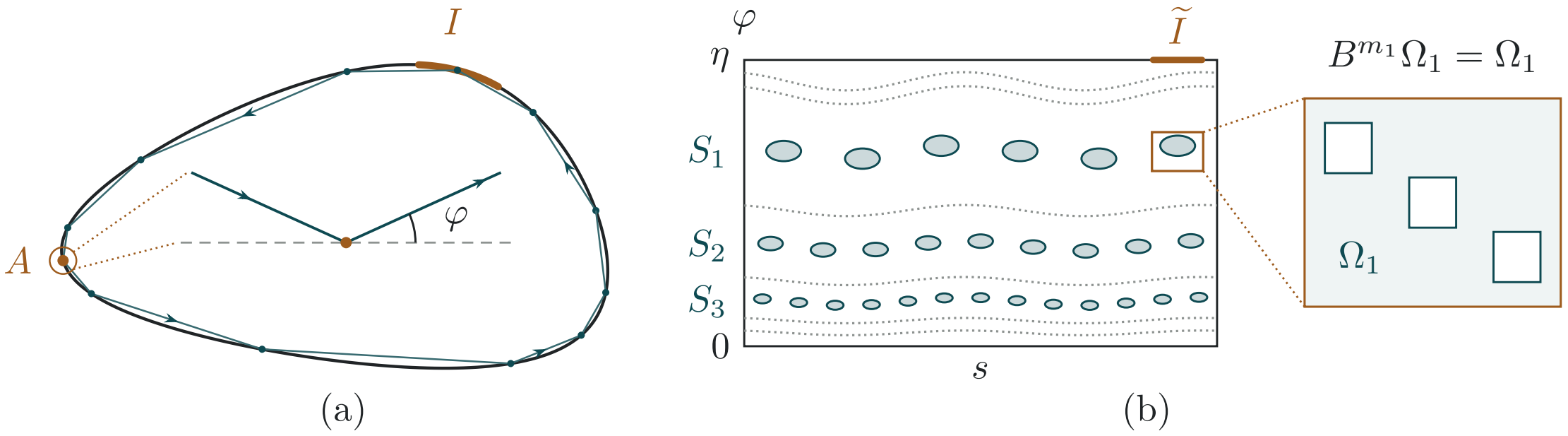

In a smooth convex billiard of positive curvature, Lazutkin curves occupy a set of positive measure near grazing~\cite{Laz}.
We construct arbitrarily small perturbations for which every grazing collar contains both such curves and open invariant sets of positive metric entropy (\figref{grazing}).

\subsection{Main results}
A smooth convex table $D$ is a bounded convex planar domain with $C^\infty$ embedded boundary.
We use the $C^\infty$ topology on boundary embeddings modulo reparametrization.
In counterclockwise arclength $s$ and outgoing angle $0<\varphi<\pi$ from the positive tangent, the specular collision map $B_D$ preserves the Liouville probability
\[
 d\mu_D=\frac{\sin\varphi}{2|\partial D|}\,ds\,d\varphi .
\]

On invariant sets of positive measure we use its normalized restriction.

\begin{theorem}[Density and coexistence]\label{thm:main}
Every $C^\infty$ neighborhood of a smooth convex table $D$ contains a smooth table $\widetilde D$ of positive curvature with
\[
 h_{\mu_{\widetilde D}}(B_{\widetilde D})>0 .
\]
There are nonempty open invariant sets $S_j$ with pairwise disjoint closures and $\sup_{S_j}\varphi\to0$ as $j\to\infty$.
Each restriction $B_{\widetilde D}|_{S_j}$ has positive metric entropy.
If $\partial D$ has everywhere positive curvature, one may prescribe any nonempty open arc $I\subset\partial D$ and obtain $\partial\widetilde D$ by a smooth normal displacement compactly supported in $I$.
\end{theorem}

\begin{theorem}[Real analytic approximation]\label{thm:analytic}
Let $D$ be a smooth convex table and $0<\eta<\pi$.
Every $C^\infty$ neighborhood of $D$ contains a table $\widetilde D$ with real analytic boundary of positive curvature and $h_{\mu_{\widetilde D}}(B_{\widetilde D})>0$.
There is a nonempty invariant open set $S$ with $\overline S\subset\{0<\varphi<\eta\}$ on which $B_{\widetilde D}$ has positive metric entropy.
\end{theorem}

Both theorems allow flat points and straight segments on $\partial D$.
In Theorem~\ref{thm:analytic} the approximation is in the real $C^\infty$ topology and the strips of analyticity may shrink.

Write $B=B_{\widetilde D}$, $\mu=\mu_{\widetilde D}$ and $\mu_S=\mu(\,\cdot\mid S)$ for any of the invariant regions $S$ in the two theorems.
Each $S$ contains an open region $\Omega$, diffeomorphic to an open disk with three disjoint closed disks removed, on which the first return time is a constant $m$.
The sets $B^a\overline\Omega$, $0\le a<m$, are disjoint compact subsets of the collision cylinder, and
\[
 S=\bigsqcup_{a=0}^{m-1} B^a\Omega .
\]
Compactness of the finitely many levels gives $\inf_S\varphi>0$.
On the analytic table of Theorem~\ref{thm:analytic}, Lazutkin curves therefore occupy a set of positive Liouville measure in $0<\varphi<\inf_S\varphi$~\cite{Laz}.
For $S_j$ the corresponding regions $\Omega_j$ have return times $m_j\to\infty$.
With natural logarithms, the bounds per collision are
\begin{equation}\label{eq:main}
 h_{\mu_S}(B)\ge\frac{\log 16}{m},\qquad
 \lambda_{\max}(B,z)\ge\frac{\log 16}{m}
 \quad\text{for $\mu$-almost every }z\in S .
\end{equation}

\subsection{The entropy problem}
In Bunimovich's stadium~\cite{Bun}, a classical example of positive metric entropy, the curvature jumps where the two focusing semicircles meet the straight sides.
Donnay~\cite{Don91} extended the construction to more general focusing arcs.
For certain strictly convex tables bounded by two circular arcs meeting at corners, Fan and Hasselblatt~\cite[Theorem~A]{Fan} proved that the billiard map is Bernoulli.

In his 1991 survey on coexistence, Strelcyn~\cite[p.~335]{Str} asked for a strictly convex $C^\infty$ billiard with positive metric entropy.
Gutkin~\cite[Problem~2]{Gut03,Gut12} asked separately for a strictly convex $C^1$ example and a convex $C^2$ example.
For a smooth wall of positive curvature, each Lazutkin curve separates the collision cylinder into two components and carries motion conjugate to an irrational rotation.
What dynamics can occur in the gaps between these curves?

On the table of Theorem~\ref{thm:main} every grazing collar contains a positive-measure family of Lazutkin curves.
We can choose such curves and positive-entropy regions alternately.
Since $\sup_{S_j}\varphi\to0$, we can take $S_j$ below any given curve, and compactness of $\overline{S_j}$ leaves room for a further Lazutkin curve below it.

Berger~\cite[Problem~2.17]{Berger} asked whether a small perturbation of an ellipse can produce positive metric entropy.
Theorem~\ref{thm:main} gives such perturbations at every smooth convex table, including the circle.
Knill's suggestion~\cite[Question~3]{Knill} that most smooth convex billiards have positive metric entropy leads to the stronger question of $C^\infty$ residuality.

A transverse homoclinic intersection gives a horseshoe and hence positive topological entropy.
Donnay~\cite{Don03} showed how a local change of the wall makes a nontransverse intersection transverse.
Bessa et al.~\cite[Corollary~1.2]{Bes} proved positivity of topological entropy on a $C^2$-open dense set of smooth convex bodies.
A horseshoe may have zero Liouville measure despite the exponential growth in the number of distinguishable orbit segments.
For metric entropy we estimate how much of an invariant region can follow a given itinerary.

For analytic tables of positive curvature, Baldom\'a et al.~\cite[Corollary~2.7]{Analytic} proved that positive topological entropy is open and dense for every fixed strip width $r>0$.
They use the supremum norm on bounded holomorphic extensions of boundary parametrizations to $|\Im z|<r$.
Does the density of tables with positive Liouville metric entropy in Theorem~\ref{thm:analytic} persist in this fixed-strip topology?

\smallskip
\noindent\emph{From maps to billiards.}
Berger and Turaev~\cite[Theorem~A]{BT} proved that a smooth area-preserving surface diffeomorphism with a nonhyperbolic periodic point can be approximated in $C^\infty$ by maps of positive metric entropy.
Berger~\cite[Theorem~A]{BerAnalytic} constructed analytic symplectic maps with positive metric entropy and elliptic islands on every closed symplectic surface.
A small change of a billiard table is specified by a single function of arclength, the normal displacement of the wall.
Two visits to the same point of the wall may be far apart in phase space, yet the same displacement and slope govern both reflections.

In a noncircular ellipse, rays from one focus reflect through the other and form a separatrix for the hyperbolic orbit along the major axis.
Jin~\cite{Jin} used this separatrix for centrally symmetric perturbations of the ellipse with semiaxes $2,\sqrt3$.
Chen~\cite{Chen} treated every noncircular ellipse by deforming a small arc.
We use the optical potentials of~\cite{Chen} and likewise reserve one reflection for the final correction.
The focal construction uses special geometry, and its passages near a diameter involve nearly normal collisions.
To work in an arbitrarily thin grazing collar on a general table, we first have to construct the connection itself.

\subsection{Outline of the proof}
A preliminary approximation handles flat points (\secref{assembly}).
For a table of positive curvature we confine all smooth changes to the prescribed arc $I$.

\smallskip
\noindent\emph{A connection near grazing.}
For large $q$, the initial conditions advancing by one circuit in $q$ reflections form a graph near the $1/q$ resonance.
Exactness gives a periodic orbit on this graph.
The one-step defect of invariance of the graph vanishes at all $q$ phases of the orbit.
Since the zeros are $O(1/q)$ apart in Lazutkin coordinates, uniform derivative bounds and Rolle's theorem make the defect smaller than any power of $1/q$.
This leaves room for a perturbation localized near one vertex and small in any prescribed finite number of derivatives.

A first displacement produces a hyperbolic orbit for the new map $B_1$.
Consecutive phases $P$ and $Q=B_1P$ are neighboring saddles of $F=B_1^q$.
In local area coordinates let $\alpha=v\,du$ and $dS_F=F^*\alpha-\alpha$.
An invariant arc $\Gamma$ from $P$ to $Q$ would give
\[
 S_F(Q)-S_F(P)=\int_\Gamma(F^*\alpha-\alpha)=0 .
\]
Our correction will leave the periodic impacts untouched, so the two actions must already agree.
Up to a common affine normalization, the action at either saddle is the perimeter of the billiard polygon.
Starting at $Q$ simply permutes its $q$ chords cyclically.

\begin{figure}[!htbp]
\centering
\begin{tikzpicture}[x=10.4cm,y=1.72cm,font=\small,text=mathInk]
  \fill[mathWash] (-.16666667,0) rectangle (.16666667,1.14);
  \fill[mathAccB!10] (.35,0) rectangle (.45,1.14);
  \fill[mathAccA!11] (.576,0) rectangle (.624,1.14);
  \foreach \p in {-.16666667,.16666667}{
     \draw[mathMuted,line width=.44pt,densely dotted] (\p,0) -- (\p,1.14);
  }
  \foreach \p in {.35,.45}{
     \draw[mathAccB!85,line width=.48pt,densely dashed] (\p,0) -- (\p,1.14);
  }
  \draw[mathAccA!85,densely dotted,line width=.65pt] (.6,0) -- (.6,1.14);
  \draw[mathMuted,line width=.46pt,densely dashed] (0,1)--(1,1)--(1,0);
  \draw[mathInk,line width=.53pt,-{Stealth[length=4pt,width=3pt]}]
        (-.214,0) -- (1.096,0) node[right] {$u$};
  \draw[mathInk,line width=.53pt,-{Stealth[length=4pt,width=3pt]}]
        (0,-.04) -- (0,1.45) node[left=1pt] {$4v$};
  \node[left] at (0,1) {\footnotesize $1$};
  \foreach \p/\t in {-.16666667/{-\tfrac16},0/{0},.16666667/{\tfrac16},.4/{\tfrac25},.6/{\tfrac35},1/{1}}{
    \draw[mathInk,line width=.5pt] (\p,.02) -- (\p,-.04)
       node[below=1pt]{\footnotesize $\t$};
  }
\draw[mathAccA,line width=1.02pt,line cap=round,line join=round] plot coordinates {
  (0.000000000,0.000000000)
  (0.100000000,0.400000000)
  (0.100574713,0.402298851)
  (0.101149425,0.404597701)
  (0.101724138,0.406896552)
  (0.102298851,0.409195402)
  (0.102873563,0.411494253)
  (0.103448276,0.413793115)
  (0.104022989,0.416092137)
  (0.104597701,0.418392260)
  (0.105172414,0.420696961)
  (0.105747126,0.423015079)
  (0.106321839,0.425363833)
  (0.106896552,0.427770839)
  (0.107471264,0.430274435)
  (0.108045977,0.432922253)
  (0.108620690,0.435768480)
  (0.109195402,0.438870424)
  (0.109770115,0.442284933)
  (0.110344828,0.446065087)
  (0.110919540,0.450257444)
  (0.111494253,0.454899960)
  (0.112068966,0.460020643)
  (0.112643678,0.465636918)
  (0.113218391,0.471755602)
  (0.113793103,0.478373425)
  (0.114367816,0.485477946)
  (0.114942529,0.493048759)
  (0.115517241,0.501058861)
  (0.116091954,0.509476086)
  (0.116666667,0.518264513)
  (0.117241379,0.527385791)
  (0.117816092,0.536800317)
  (0.118390805,0.546468269)
  (0.118965517,0.556350450)
  (0.119540230,0.566408978)
  (0.120114943,0.576607796)
  (0.120689655,0.586913057)
  (0.121264368,0.597293362)
  (0.121839080,0.607719904)
  (0.122413793,0.618166520)
  (0.122988506,0.628609670)
  (0.123563218,0.639028363)
  (0.124137931,0.649404048)
  (0.124712644,0.659720468)
  (0.125287356,0.669963503)
  (0.125862069,0.680120996)
  (0.126436782,0.690182581)
  (0.127011494,0.700139501)
  (0.127586207,0.709984442)
  (0.128160920,0.719711363)
  (0.128735632,0.729315338)
  (0.129310345,0.738792407)
  (0.129885057,0.748139431)
  (0.130459770,0.757353967)
  (0.131034483,0.766434143)
  (0.131609195,0.775378543)
  (0.132183908,0.784186107)
  (0.132758621,0.792856032)
  (0.133333333,0.801387685)
  (0.133908046,0.809780523)
  (0.134482759,0.818034013)
  (0.135057471,0.826147570)
  (0.135632184,0.834120488)
  (0.136206897,0.841951889)
  (0.136781609,0.849640660)
  (0.137356322,0.857185415)
  (0.137931034,0.864584445)
  (0.138505747,0.871835684)
  (0.139080460,0.878936671)
  (0.139655172,0.885884524)
  (0.140229885,0.892675916)
  (0.140804598,0.899307063)
  (0.141379310,0.905773707)
  (0.141954023,0.912071121)
  (0.142528736,0.918194114)
  (0.143103448,0.924137047)
  (0.143678161,0.929893864)
  (0.144252874,0.935458133)
  (0.144827586,0.940823103)
  (0.145402299,0.945981772)
  (0.145977011,0.950926976)
  (0.146551724,0.955651499)
  (0.147126437,0.960148194)
  (0.147701149,0.964410132)
  (0.148275862,0.968430766)
  (0.148850575,0.972204118)
  (0.149425287,0.975724979)
  (0.150000000,0.978989138)
  (0.150574713,0.981993604)
  (0.151149425,0.984736857)
  (0.151724138,0.987219086)
  (0.152298851,0.989442422)
  (0.152873563,0.991411165)
  (0.153448276,0.993131961)
  (0.154022989,0.994613954)
  (0.154597701,0.995868864)
  (0.155172414,0.996910981)
  (0.155747126,0.997757070)
  (0.156321839,0.998426134)
  (0.156896552,0.998939045)
  (0.157471264,0.999318014)
  (0.158045977,0.999585895)
  (0.158620690,0.999765344)
  (0.159195402,0.999877865)
  (0.159770115,0.999942834)
  (0.160344828,0.999976625)
  (0.160919540,0.999991982)
  (0.161494253,0.999997824)
  (0.162068966,0.999999572)
  (0.162643678,0.999999947)
  (0.163218391,0.999999997)
  (0.163793103,1.000000000)
  (0.164367816,1.000000000)
  (0.164942529,1.000000000)
  (0.165517241,1.000000000)
  (0.166091954,1.000000000)
  (0.166666667,1.000000000)
};
  \begin{scope}[shift={(1,0)},xscale=-1]
\draw[mathAccA,line width=1.02pt,line cap=round,line join=round] plot coordinates {
  (0.000000000,0.000000000)
  (0.100000000,0.400000000)
  (0.100574713,0.402298851)
  (0.101149425,0.404597701)
  (0.101724138,0.406896552)
  (0.102298851,0.409195402)
  (0.102873563,0.411494253)
  (0.103448276,0.413793115)
  (0.104022989,0.416092137)
  (0.104597701,0.418392260)
  (0.105172414,0.420696961)
  (0.105747126,0.423015079)
  (0.106321839,0.425363833)
  (0.106896552,0.427770839)
  (0.107471264,0.430274435)
  (0.108045977,0.432922253)
  (0.108620690,0.435768480)
  (0.109195402,0.438870424)
  (0.109770115,0.442284933)
  (0.110344828,0.446065087)
  (0.110919540,0.450257444)
  (0.111494253,0.454899960)
  (0.112068966,0.460020643)
  (0.112643678,0.465636918)
  (0.113218391,0.471755602)
  (0.113793103,0.478373425)
  (0.114367816,0.485477946)
  (0.114942529,0.493048759)
  (0.115517241,0.501058861)
  (0.116091954,0.509476086)
  (0.116666667,0.518264513)
  (0.117241379,0.527385791)
  (0.117816092,0.536800317)
  (0.118390805,0.546468269)
  (0.118965517,0.556350450)
  (0.119540230,0.566408978)
  (0.120114943,0.576607796)
  (0.120689655,0.586913057)
  (0.121264368,0.597293362)
  (0.121839080,0.607719904)
  (0.122413793,0.618166520)
  (0.122988506,0.628609670)
  (0.123563218,0.639028363)
  (0.124137931,0.649404048)
  (0.124712644,0.659720468)
  (0.125287356,0.669963503)
  (0.125862069,0.680120996)
  (0.126436782,0.690182581)
  (0.127011494,0.700139501)
  (0.127586207,0.709984442)
  (0.128160920,0.719711363)
  (0.128735632,0.729315338)
  (0.129310345,0.738792407)
  (0.129885057,0.748139431)
  (0.130459770,0.757353967)
  (0.131034483,0.766434143)
  (0.131609195,0.775378543)
  (0.132183908,0.784186107)
  (0.132758621,0.792856032)
  (0.133333333,0.801387685)
  (0.133908046,0.809780523)
  (0.134482759,0.818034013)
  (0.135057471,0.826147570)
  (0.135632184,0.834120488)
  (0.136206897,0.841951889)
  (0.136781609,0.849640660)
  (0.137356322,0.857185415)
  (0.137931034,0.864584445)
  (0.138505747,0.871835684)
  (0.139080460,0.878936671)
  (0.139655172,0.885884524)
  (0.140229885,0.892675916)
  (0.140804598,0.899307063)
  (0.141379310,0.905773707)
  (0.141954023,0.912071121)
  (0.142528736,0.918194114)
  (0.143103448,0.924137047)
  (0.143678161,0.929893864)
  (0.144252874,0.935458133)
  (0.144827586,0.940823103)
  (0.145402299,0.945981772)
  (0.145977011,0.950926976)
  (0.146551724,0.955651499)
  (0.147126437,0.960148194)
  (0.147701149,0.964410132)
  (0.148275862,0.968430766)
  (0.148850575,0.972204118)
  (0.149425287,0.975724979)
  (0.150000000,0.978989138)
  (0.150574713,0.981993604)
  (0.151149425,0.984736857)
  (0.151724138,0.987219086)
  (0.152298851,0.989442422)
  (0.152873563,0.991411165)
  (0.153448276,0.993131961)
  (0.154022989,0.994613954)
  (0.154597701,0.995868864)
  (0.155172414,0.996910981)
  (0.155747126,0.997757070)
  (0.156321839,0.998426134)
  (0.156896552,0.998939045)
  (0.157471264,0.999318014)
  (0.158045977,0.999585895)
  (0.158620690,0.999765344)
  (0.159195402,0.999877865)
  (0.159770115,0.999942834)
  (0.160344828,0.999976625)
  (0.160919540,0.999991982)
  (0.161494253,0.999997824)
  (0.162068966,0.999999572)
  (0.162643678,0.999999947)
  (0.163218391,0.999999997)
  (0.163793103,1.000000000)
  (0.164367816,1.000000000)
  (0.164942529,1.000000000)
  (0.165517241,1.000000000)
  (0.166091954,1.000000000)
  (0.166666667,1.000000000)
};
  \end{scope}
  \draw[mathAccA,line width=1.02pt,rayarrow=.51] (.16666667,1)--(.35,1);
  \draw[mathAccB,line width=1.45pt] (.35,1)--(.45,1);
  \draw[mathAccA,line width=1.02pt,rayarrow=.74] (.45,1)--(.83333333,1);
  \draw[mathAccA,line width=2.7pt,line cap=round] (.585,1)--(.615,1);
  \fill[mathInk] (0,0) circle (1.36pt) node[above left=2pt] {$P$};
  \fill[mathInk] (1,0) circle (1.36pt) node[above right=2pt] {$Q$};
  \node[mathAccB,above=1pt] at (.4,1.13) {join};
  \node[mathAccA,above=1pt] at (.6,1.13) {reserved arc};
  \node[mathAccA,above=2pt] at (.832,1) {$4v_0$};
\end{tikzpicture}
\caption{The limiting connection from one displacement near $u=0$ modulo $q$.
For the actual $q$-step return $F$, cyclic permutation of the chords gives $S_F(P)=S_F(Q)$.
The join is near $2/5$ and the reserved arc near $3/5$ is shown wider than its $O(t)$ scale.}
\label{fig:resonance}
\end{figure}
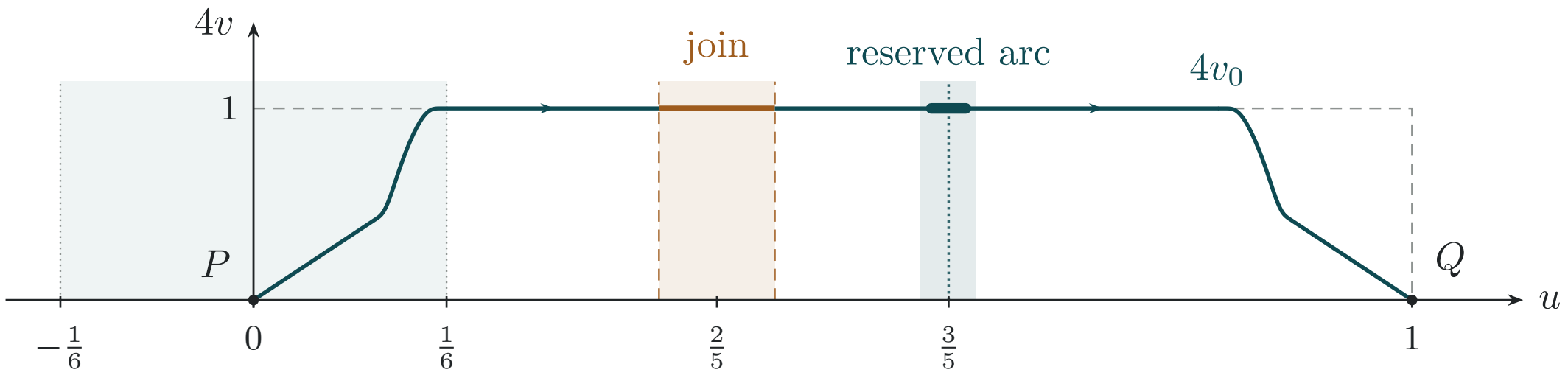

We interpolate the potentials of the unstable branch of $P$ and the stable branch of $Q$.
The action equality fixes the additive constant at both ends, so a second displacement joining the branches extends smoothly by zero (\figref{resonance}).
Callis~\cite[pp.~68--69]{Callis} suggested looking for homoclinic bands in billiards.
We choose the join so that a subarc is separated in boundary projection from all its other iterates (Proposition~\ref{prop:band}).

\smallskip
\noindent\emph{A return with one reflection free.}
The excursion can now start and end at the same small piece of wall without meeting it in between.
After centering and rescaling, a long passage near the saddle gives a horizontal shear, while changes of the wall in disjoint subintervals give vertical shears.
Products of these shears approximate a prescribed area-preserving plane diffeomorphism on a disk, with the initial reflection still available for correction (Sections~\ref{sec:transit} and~\ref{sec:words}).

In the model of Berger and Turaev~\cite{BT}, four invariant circles bound a disk with three holes.
Each circle consists of two saddles and two arcs connecting them.
The saddles persist under approximation, but the branches forming the eight arcs may separate.
We must restore all eight connections at the reserved reflection.

By Lemma~\ref{lem:model}, a smooth area-preserving embedding sufficiently $C^2$ close to the model preserves the intervening region if it maps each of four $C^2$-close circles onto itself.
On a double cover by a punctured torus, expansion in a cone bounds the probability of any prescribed length-$n$ itinerary in a fine grid by $O(16^{-n})$.
A single sign specifies the lift of a whole block of $r$ iterates, so passage to the quotient costs at most $(\log 2)/r$ per iterate.
Letting $r\to\infty$ gives entropy at least $\log 16$ for normalized area between the circles.
The return chart identifies this probability with normalized Liouville measure on $\Omega$.
Since the $m$ levels have equal mass, we obtain $h_{\mu_S}(B)\ge(\log 16)/m$ and hence $h_\mu(B)\ge\mu(\Omega)\log 16>0$.

\smallskip
\noindent\emph{Eight connections at one reflection.}
For a family of rays we integrate the tangential momentum along the wall and transport this primitive along the rays by adding signed distance.
Equating the optical potentials of the incoming and outgoing families determines the height of the mirror pointwise.
Differentiation gives the law of reflection (\secref{optics}).

The difficulty arises when a connecting arc crosses the same vertical strip twice.
In a time coordinate advancing by one under the model map, the two horizontal speeds have absolute values $1$ and $1/k$.
A trial displacement at the slow passage determines the one required at the fast passage.
Since both use the same piece of wall, we seek a fixed point of this assignment.
In the model the slow passage samples the profile $O(k)$ times, but two time derivatives give a factor $k^{-2}$ at each sample.
For large fixed $k$ the estimates for the actual reflections give bounds of all orders on a convex set of profiles compact in $C^2$.
Schauder's theorem then gives a common profile.
We restore the long arc of each circle using the map already corrected on its short arc, treating the inner circles first (\secref{restoration}).

\smallskip
\noindent\emph{Repetition and analytic approximation.}
Two returns at different angles may still use the same piece of wall.
We leave an open arc inside $I$ untouched by the deformation and missed by every impact of the compact return levels.
Working inside this arc in a thinner collar preserves the earlier returns exactly.
Summable bounds in successively higher norms give a single smooth limiting table (\secref{assembly}).

An analytic correction supported on a proper subarc vanishes identically, and our estimates give no common strip of analyticity for successive returns.
For Theorem~\ref{thm:analytic} we therefore fix one smooth return.
To keep its eight connections from splitting under analytic approximation, we solve the chord equations simultaneously for the radius and the collision paths.
The linearized problem requires us to prescribe eight periodic functions of mean zero, one for each connection, by a single radial displacement.
A periodic Cauchy integral corrects the failure of holomorphicity introduced by local cutoffs.
The two speeds control secondary visits, even by other circles.
This gives a right inverse on thin complex domains and allows a quadratic iteration to restore the eight connections (Sections~\mbox{\ref{sec:analytic}--\ref{sec:iteration}}).
\section{Optical potentials and specular reflection}\label{sec:optics}

To change one reflection while keeping the coordinates of the rest of the orbit, we measure rays at the wall before displacement, the \emph{nominal mirror}.
The label of a ray consists of its intersection $x$ with this mirror and its tangential momentum $y$ in suitable units.
Reflection in the nominal mirror pairs incoming and outgoing rays with the same label.

We use maximum norms for derivatives through a given order on compact sets.
Smooth convergence means convergence in every fixed order.
All intervals and boxes on which we make estimates have slightly larger domains of definition.

\subsection{Transport to the displaced mirror}
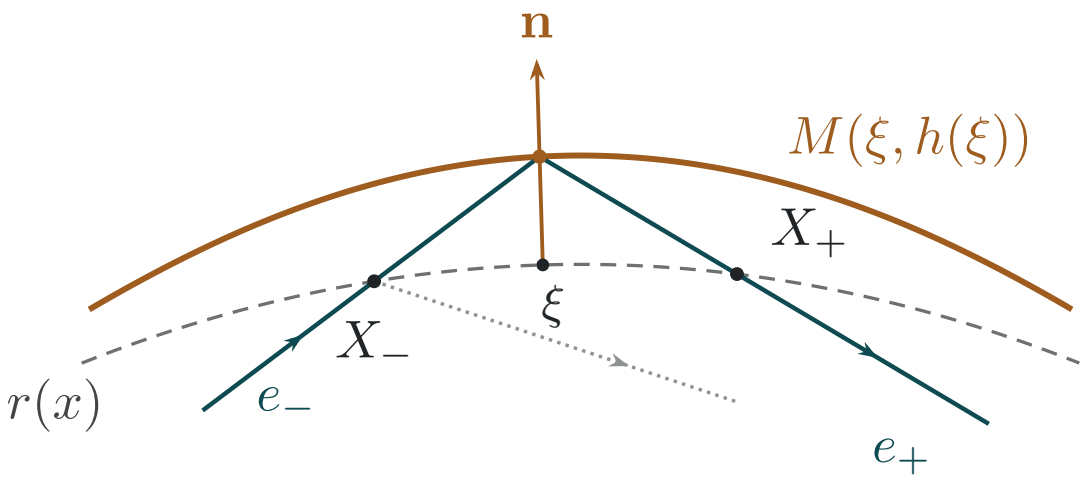
\begin{figure}[!htbp]
\centering
\begin{tikzpicture}[x=1cm,y=1cm, font=\small, text=mathInk]

  \draw[mathInk!65, densely dashed, line width=0.62pt, domain=-3.30:3.30, samples=90]
    plot (\x, {0.20 - 0.06*\x*\x});
  \node[below left, mathInk!85] at (-3.02, -0.42) {$r(x)$};
  \def\lift{0.72*pow(1-\x*\x/49,4)}
  \draw[mathAccB, line width=1.12pt, domain=-3.14:3.14, samples=120]
    plot ({\x+0.12*\x*\lift}, {0.20-0.06*\x*\x+\lift});

  \coordinate (Pnom) at (-0.25, 0.19625);
  \coordinate (Phit) at (-0.271490007, 0.912583553);

  \draw[-{Stealth[length=4.0pt,width=2.8pt]}, mathAccB, line width=0.72pt]
    (Pnom) -- (-0.2909125, 1.56) node[above] {$\mathbf{n}$};
  \fill[mathInk] (Pnom) circle (1.2pt);
  \node[below] at (-0.18, 0.20) {\footnotesize $\xi$};

  \coordinate (Xminus) at (-1.365607356,0.088106993);
  \coordinate (Pin)    at (-2.50,-0.766719178);
  \draw[mathAccA, line width=0.84pt, rayarrow=0.30] (Pin) -- (Phit);

  \draw[mathMuted, densely dotted, line width=0.65pt, rayarrow=0.70]
    (Xminus) -- ({-1.365607356+2.54*cos(-18.3869875)}, {0.088106993+2.54*sin(-18.3869875)});

  \coordinate (Xplus) at (1.034341075,0.135808312);
  \coordinate (Pout)  at (2.70,-0.855010967);

  \draw[mathAccA, line width=0.84pt] (Phit) -- (Xplus);
  \draw[mathAccA, line width=0.84pt, rayarrow=0.56] (Xplus) -- (Pout);

  \fill[mathInk]  (Xminus) circle (1.3pt);
  \fill[mathInk]  (Xplus)  circle (1.3pt);
  \fill[mathAccB] (Phit)   circle (1.35pt);

  \node[below] at (-1.36,-0.04) {$X_-$};
  \node[above right] at (1.12, 0.112) {$X_+$};
  \node[mathAccA, below right] at (-2.28, -0.48) {$e_-$};
  \node[mathAccA, below left]  at ( 2.46, -0.82) {$e_+$};
  \node[mathAccB, above right] at (1.23, 0.71) {$M(\xi,h(\xi))$};

\end{tikzpicture}
\caption{Signed lengths at a displaced mirror.
The incoming ray $e_-$ at $X_-$ reaches the new wall at parameter $\xi$.
The outgoing ray $e_+$ reaches $X_+$ on the nominal wall, so $\ell_+<0$ in this configuration.
The dotted ray shows the nominal reflection.
The displacement $z=h(\xi)$ along $\mathbf n$ is exaggerated.}
\label{fig:optical}
\end{figure}

At a point $r(x)$ of the nominal mirror let $e_-(x,y),e_+(x,y)$ be the incoming and outgoing unit vectors.
With momentum origin $C'(x)$ and action unit $\sigma>0$, the label $y$ satisfies
\[
 e_\pm(x,y)\cdot r'(x)=C'(x)+\sigma y.
\]
Let $M(\xi,z)$ be the point of parameter $\xi$ displaced by height $z$ in scaled units, with $M(\xi,0)=r(\xi)$.
For each sign define a base $X_\pm$, a signed length $\ell_\pm$ and an adjusted length $E_\pm$ by
\begin{equation}\label{eq:optical-length}
 r(X_\pm)+\ell_\pm e_\pm(X_\pm,y)=M(\xi,z),\qquad
 E_\pm=\frac{\ell_\pm+C(X_\pm)-C(\xi)}{\sigma}.
\end{equation}
All three depend on $(\xi,y,z)$.
We use the local solution with $X_\pm=\xi$, $\ell_\pm=0$ at $z=0$ (\figref{optical}).

Taking the scalar product of the differentiated line equation with $e_\pm$ gives
\begin{equation}\label{eq:optical-differential}
 dE_\pm+y\,dX_\pm
   =\frac{e_\pm\cdot dM-C'(\xi)\,d\xi}{\sigma}.
\end{equation}
At both scales used below, those of~\eqref{eq:band-mirror} and~\eqref{eq:word-mirror}, we will establish the smooth limits in
\begin{equation}\label{eq:optical-limit}
 X_\pm(\xi,y,0)=\xi,\quad E_\pm(\xi,y,0)=0,\quad
 (E_\pm)_y=-y(X_\pm)_y,\qquad
 X_\pm\longrightarrow \xi,\quad E_\pm\longrightarrow \mp z/2 .
\end{equation}
The first three identities already follow from~\eqref{eq:optical-length} and~\eqref{eq:optical-differential}.

For $x_{\rm old}=c+\ell x$, $y_{\rm old}=y/\ell$, with $\ell\ne0$, express the old base in the new coordinate and keep the same adjusted length.
For $y_{\rm old}=y+a$ use $E_\pm+a(X_\pm-\xi)$, evaluating the old data at $y+a$.
This subtracts the same $a\xi$ from the two potentials at the displaced point.
Both changes preserve~\eqref{eq:optical-limit} for fixed constants.

\subsection{Reflection of a graph}
A graph $y=U'(x)$ has potential $U$ for the form $\alpha=y\,dx$.
Its potential at the displaced point is
\[
 \mathcal E_\pm U(\xi,z)=U(X_\pm)+E_\pm(\xi,y,z),
 \qquad y=U'(X_\pm(\xi,y,z)).
\]
For $U$ bounded in $C^2$, the derivative of the right side in $y$ tends uniformly to zero.
Thus the scalar equation has a unique solution near $U'(\xi)$ once the data are sufficiently close to their limits.
When differentiating the transported potential, the factor of the implicit derivative is
$U'(X_\pm)(X_\pm)_y+(E_\pm)_y=0$.
Thus for $i=\xi,z$ we have
\[
 \partial_i\mathcal E_\pm U=y(X_\pm)_i+(E_\pm)_i .
\]

For a profile $h(\xi)$ the identity
\begin{equation}\label{eq:optical-join}
 \mathcal E_- W(\xi,h(\xi))=\mathcal E_+ Z(\xi,h(\xi))
\end{equation}
reflects the incoming graph $W'$ to the outgoing graph $Z'$.
Differentiating along the profile and using~\eqref{eq:optical-differential} gives equality of the tangential components along the displaced wall.
Let $n,\widetilde n$ be the exterior unit normals of the nominal and displaced walls at $\xi$.
In our applications $n\cdot\widetilde n>0$ and $e_-\cdot n>0>e_+\cdot n$.
Thus $e_- -e_+=b\widetilde n$ with $b>0$ by projection onto $n$.
Since $e_-+e_+$ is orthogonal to $e_--e_+$, the normal components at the displaced wall are $b/2$ and $-b/2$.

\subsection{The change of reflection}
The map $K_h:(X_-,y_-)\mapsto(X_+,y_+)$ of matched rays is determined by two scalar equations.
The incoming label $(x,y)$ fixes the contact through $X_-(\xi,y,h(\xi))=x$.
At this contact we equate the adjusted tangential momenta
\[
 \tau_\pm=y_\pm\big((X_\pm)_\xi+h'(\xi)(X_\pm)_z\big)
                 +(E_\pm)_\xi+h'(\xi)(E_\pm)_z ,
 \qquad y_-=y ,
\]
with all data evaluated at $(\xi,y_\pm,h(\xi))$.
By~\eqref{eq:optical-limit}, both $dX_-(\xi,y,h(\xi))/d\xi$ and $\partial_{y_+}\tau_+=(X_+)_\xi+h'(\xi)(X_+)_z$ tend to one.
Both limits are uniform for bounded heights and slopes.
Both inversions are therefore unique on boxes containing the limiting solutions $\xi=x$, $y_+=y+h'(x)$ in their interiors.
For each fixed smooth $h$ this gives smooth convergence
\[
 K_h(x,y)\longrightarrow (x,y+h'(x)).
\]

At matched rays $dE_\pm=\tau_\pm\,d\xi-y_\pm\,dX_\pm$ and $\tau_-=\tau_+$.
It follows that
\begin{equation}\label{eq:optical-action}
 K_h^*\alpha-\alpha=dS_{K_h},\qquad S_{K_h}=E_--E_+ .
\end{equation}
If $h(x)=h'(x)=0$, the unchanged rays solve both equations exactly, so $K_h(x,y)=(x,y)$ and $S_{K_h}(x,y)=0$.
For finitely many profiles supported in intervals with disjoint closures, their sum gives the composition of the changes on the working compact set.
By~\eqref{eq:optical-limit} the displaced foot and the outgoing base stay arbitrarily close to the incoming base, so an active reflection stays in its own interval when the support lies in the interior.
\section{An exact connection near grazing}\label{sec:band}

Near a resonance of order $q$, a change at one vertex acts once in $q$ collisions.
We use two such changes to create the saddles in \figref{resonance} and join their invariant manifolds.
A third arc remains free for the return.

\begin{proposition}\label{prop:band}
Let $R$ be a positively oriented smooth planar oval of positive curvature.
Fix an open parameter arc $I$, a mark $\theta_*\in I$, a collar width $\eta>0$ and an integer $r\ge2$.
For every sufficiently large integer $q$ there is a smooth normal displacement supported in $I$, tending to zero in $C^r$ as $q\to\infty$, with the following properties.

The new billiard map $B$ has a hyperbolic orbit $\mathcal O$ of least period $q$ with positive multipliers.
A smooth closed $B^q$-invariant arc joins consecutive phases $P,Q=BP$.
Its interior lies in $W^u_{B^q}(P)\cap W^s_{B^q}(Q)$, and $B^q$ advances strictly toward $Q$ there.

There are intervals $J\Subset U\Subset I$ about the mark, $J$ closed and nondegenerate, such that the wall is unchanged near $\overline U$ and the interior of the arc contains a smooth graph $\gamma$ over $J$ extending slightly beyond both ends.
For the boundary projection $\pi$ we have
\[
 \mathcal C:=\overline{\mathcal O\ \cup\
        \bigcup_{i\in\mathbb Z\setminus\{0\}}B^i\gamma},\qquad
 \pi\mathcal C\cap\overline U=\varnothing,\qquad
 \mathcal C\cup\gamma\subset\{0<\varphi<\eta\}.
\]
Both exclusions have positive margins for each fixed $q$.
\end{proposition}

\subsection{A saddle parametrization}
The saddles constructed below have multipliers approaching one.
Factoring out $1-\rho$ in the nonlinear part gives uniform control of their local invariant curves.
We use the same parametrizations in Sections~\ref{sec:transit}, \ref{sec:restoration} and~\ref{sec:iteration}.
For the general theory of local invariant manifolds see Hirsch and Pugh~\cite{HP}.

\begin{lemma}\label{lem:axis}
Let a smooth planar map $T$ fix zero with diagonal derivative $L$ having entries $\rho^{-1},\rho$ in either order, $0<\rho<1$.
Let $e$ be the expanding coordinate vector.
Write
\[
 T(z)=Lz+(1-\rho)E(z),\qquad E(0)=DE(0)=0.
\]
There is a smooth local curve $c$ with $c(0)=0$, $c'(0)=e$ and
\[
 T(c(\rho x))=c(x).
\]
If $E\to0$ smoothly on a fixed square, the curves exist on a common interval and converge smoothly to $xe$, even for $\rho\to1$.
For fixed $L$, convergence of the maps to $T$ in $C^4$ gives convergence of the parametrizations to $c$ in $C^2$ on a common interval.
\end{lemma}

\begin{proof}
Taylor's formula gives $E(ru)=r^2H(u,r)$ for $0\le r\le1$, with $H(0,r)=D_uH(0,r)=0$.
We can therefore choose $d>0$ so that $|H|\le d/2$ and $\|D_uH\|\le1/2$ on $|u|\le2d$ in the maximum norm.
When $E\to0$, so does $H$ smoothly, and any fixed $d$ with this square inside the domain works eventually.

For $r_i=\rho^i$ seek $z_i=r_i(xe+r_iw_i)$ satisfying $Tz_{i+1}=z_i$ for $i\ge0$.
Equivalently,
\[
 w_i=\rho^2\big[Lw_{i+1}+(1-\rho)H(xe+r_{i+1}w_{i+1},r_{i+1})\big].
\]
For $|x|\le d$ these right sides map the closed radius-$d$ ball of $\ell^\infty$ into its interior and contract by at most $\rho+(1-\rho)/2$.
Uniform Taylor bounds on the compact square give smoothness of the operator on a neighborhood of this ball.
The implicit function theorem gives a smooth solution $w(x)$ with $w(0)=w'(0)=0$.
Shifting the $z_i$ and using uniqueness gives $w_i(\rho x)=\rho^2w_{i+1}(x)$, so $c(x)=xe+w_0(x)$ has the required invariance.

For fixed $L$, a $C^4$ perturbation preserving the fixed point and derivative changes $H$ by a small amount in $C^2$, by the integral Taylor formula.
Taking $d$ smaller if needed, one contraction bound works for all nearby maps.
The equations for the first two derivatives of $w$ have the same invertible linear part, with inverse norm at most $2/(1-\rho)$.
This gives $C^2$ convergence, first for $w$ and then for $c$.

When $H\to0$, the equation gives $(1-\rho)\|w\|\le(1-\rho)\|H\|_\infty$.
For derivative order $m\ge1$, assuming lower derivatives bounded, the chain rule gives
\[
 \|w^{(m)}\|\le \rho\|w^{(m)}\|+
(1-\rho)\left(\tfrac12\|w^{(m)}\|+o(1)\right).
\]
The $o(1)$ term collects products of bounded lower derivatives with derivatives of $H$ tending uniformly to zero.
Cancellation of $1-\rho$ proves the claimed convergence by induction.
\end{proof}

\noindent\emph{Proof of Proposition~\ref{prop:band}.}
We keep the required derivative order $r\ge2$ fixed and let $\delta=1/q$ tend to zero through reciprocal integers.
Marvizi and Melrose~\cite{MM} constructed a first integral up to a remainder flat at grazing (see also~\cite[\S2.1]{Glut}).
Here we use a graph depending on $q$ whose defect of invariance is smaller than every power of $\delta$.
One periodic orbit supplies all the zeros needed for a direct proof of this estimate.
Two changes of the wall will then give the saddles and the exact connection.

All estimates in rescaled coordinates hold with each fixed number of derivatives, with constants allowed to depend on that number.
We use compact boxes with open margins.
Write $O(\delta^\infty)$ for $O(\delta^N)$ in every such norm for every fixed $N$.

\subsection{A graph of nearly periodic orbits}

On the original wall $R$ we measure arclength $s$ from the mark $\theta_*$.
Let $B_0$ be the billiard map, $\kappa>0$ the curvature and $p=\cos\varphi$ the tangential momentum.
In Lazutkin coordinates~\cite{Laz} set
\[
 c^{-1}=\oint\kappa^{2/3}\,ds,\qquad
 x=c\int_0^s\kappa^{2/3}\,ds,\qquad
 y=4c\kappa^{-1/3}\sin(\varphi/2),\qquad J_0=\frac{y^2}{2\delta^2}.
\]
The coordinate $x$ has period one and $J_0\,dx=4c^3\delta^{-2}(1-p)\,ds$.
Since the chord length $L$ satisfies $dL=p'\,ds'-p\,ds$, the map $B_0$ is exact for $J_0\,dx$, with periodic primitive $4c^3\delta^{-2}(s'-s-L)$ on the forward lift.

We need only the first term of the expansion at grazing.
For an arclength increment $d$, the chord vector divided by $d$ has components $1+O(d^2)$ and $\kappa d/2+O(d^2)$ in the positive tangent and inward normal frame, with smooth remainders.
The inward normal component divided by the tangent component is $\tan\varphi$, giving a smooth solution $d=2\varphi/\kappa+O(\varphi^2)$ by implicit inversion.
For small $\varphi>0$ strict convexity gives the true next hit.
Since $\varphi'=\int_s^{s+d}\kappa-\varphi$, we get
\[
 x'=x+y+O(y^2),\qquad y'=y+a(x)y^2+O(y^3).
\]
Comparing the $y^2$ coefficients in $y'\det D_{x,y} B_0=y$ gives $3a=0$.
These Taylor remainders are smooth after division by the indicated powers, by the integral remainder formula.

On a fixed strip about $J_0=1/2$ separated from zero, $B_0(x,J_0)=(x+\delta\sqrt{2J_0},J_0)+O(\delta^2)$.
On a slightly smaller strip we have, uniformly for $0\le i\le q$,
\begin{equation}\label{eq:iterates}
 B_0^i=(X_i,Y_i)=(x+i\delta\sqrt{2J_0},J_0)+O(\delta).
\end{equation}
The vertical drift over $q$ steps is at most $Cq\delta^2$, which keeps the iterates in the larger strip.
The bound $(1+C\delta)^q$ for the first derivatives starts an induction on the order of differentiation.
At each higher order the chain rule gives a factor of at most $1+C\delta$ per step, with an additional $O(\delta)$ term involving only lower derivatives.
As $q\delta=1$, the resulting bounds are uniform in $i$.
Summing the vertical errors now gives $Y_i-J_0=O(\delta)$ with derivatives, and substituting this estimate into the horizontal increments yields~\eqref{eq:iterates}.

To obtain a graph on which the horizontal increment over one circuit is exactly one, we solve $X_q(x,J_*(x))=x+1$.
Near $J_0=1/2$ the derivative $\partial_{J_0}X_q=(2J_0)^{-1/2}+O(\delta)$ is bounded away from zero.
The solution is therefore unique and periodic, with $J_*=1/2+O(\delta)$ by implicit differentiation.
We measure the displacement from this graph by writing
\[
 G_i(x)=X_i(x,J_*(x)),\qquad
 D_i(x)=Y_i(x,J_*(x))-J_*(G_i(x)).
\]
Exactness of $B_0^q$ and $G_q(x)=x+1$ give $\int_0^1D_q(x)\,dx=0$ by integration along the graph.
At a zero we obtain a periodic point of winding number one.
Commutation with $B_0$ and equivariance under integer translations give the same $q$-step horizontal increment at every phase.
Since all phases remain in the strip of uniqueness by~\eqref{eq:iterates}, they lie on the same graph.
The successive horizontal gaps are $\delta+O(\delta^2)$, positive and summing to one.

Each of the $q$ phases is mapped to the next point of the graph, so $D_1$ vanishes at $q$ points in a period with mesh at most $2\delta$.
Rolle's theorem gives a zero of the derivative in each cyclic gap, at most doubling the mesh.
Repeating and integrating from these zeros gives, for any fixed $m,N$,
\[
 \|D_1^{(m)}\|_\infty
 \le \prod_{j=m}^{m+N-1}(2^{j+1}\delta)\,\|D_1^{(m+N)}\|_\infty.
\]
The uniform bound on the last norm in~\eqref{eq:iterates} gives $D_1=O(\delta^\infty)$.

\subsection{Rescaling a resonance}

To make the horizontal step constant up to the same error, we average the phase along one circuit, using the degree-one lift
\[
 A_q(x)=\frac1q\sum_{i=0}^{q-1}(G_i(x)-i\delta).
\]
By~\eqref{eq:iterates}, $A_q=x+O(\delta)$ with derivatives, so $A_q'>0$.
In the identity
\[
 G_{i+1}(x)=X_i\big(G_1(x),J_*(G_1(x))+D_1(x)\big)
\]
deleting $D_1$ costs $O(\delta^\infty)$ uniformly in $i<q$ by~\eqref{eq:iterates}.
Telescoping now gives
\[
 A_q(G_1(x))-A_q(x)=q^{-1}(G_q(x)-G_0(x))+O(\delta^\infty)
 =\delta+O(\delta^\infty).
\]
To straighten the graph without changing area, we introduce
\[
 \chi=A_q(x),\qquad \rho=(J_0-J_*(x))/A_q'(x).
\]
The coordinate change and its inverse have uniformly bounded derivatives, so $B_0$ in these coordinates, denoted by $(U_0,R_0)$, differs from the identity by $O(\delta)$ on a fixed strip about $\rho=0$.
On $\rho=0$,
\[
 U_0=\chi+\delta+O(\delta^\infty),\qquad R_0=O(\delta^\infty),\qquad
 \partial_\rho U_0=A_q'(G_1)\,\partial_{J_0}X_1(x,J_*)\,A_q'(x)=\delta+O(\delta^2).
\]
Differentiating the first two identities in $\chi$ and using the unit determinant gives $\partial_\rho R_0=1+O(\delta^\infty)$ there.
Both second $\rho$ derivatives are $O(\delta)$ on the strip.

Set $t=\delta^{r+2}$ and use
\[
 u=\tfrac35+q(\chi-A_q(0)),\qquad v=\rho/(t\delta).
\]
Thus the mark is at $u=3/5$ and $u$ depends only on position on the wall.
For bounded $v$, on the whole cylinder of period $q$, we obtain
\begin{equation}\label{eq:band-step}
 B_0(u,v)=(u+1+t\delta v,v)+O(t\delta^2).
\end{equation}
The quadratic Taylor terms in the two components are $O(t^2\delta^2)$ and $O(t\delta^2)$, while division by $\delta$ or $t\delta$ preserves $O(\delta^\infty)$.
The same estimates hold with derivatives by the integral remainder formula and $\partial_u=\delta\partial_\chi$ at fixed $v$.

\subsection{The reflection at this scale}

Let $g_0=x_s,\ g=\chi_s=A_q'(x)g_0$ and put
\[
 p_*=1-\frac{\delta^2g_0J_*(x)}{4c^3},\qquad
 \nu_*=\sqrt{1-p_*^2}=\delta\lambda_*,\qquad
 \sigma=\frac{t\delta^4}{4c^3}.
\]
The functions $g,\lambda_*$ and their reciprocals are uniformly smooth in $s$.
In particular $\lambda_*\to\sqrt{g_0/(4c^3)}$.
The physical momentum satisfies
\begin{equation}\label{eq:band-physical}
 p=p_*-\frac{t\delta^3g}{4c^3}\,v,\qquad
 p\,ds=dC-\sigma v\,du,\qquad dC=p_*\,ds .
\end{equation}
Hence on the full cylinder, for bounded $v$,
\begin{equation}\label{eq:band-angle}
 q\sin\varphi=\frac{\kappa(s)^{1/3}}{2c}+o(1).
\end{equation}
In particular $\varphi$ is bounded above and below by positive multiples of $\delta$.
We take $C$ on the lift, so its increment over a period is constant.
In this calculation use $y=-v$ for the optical momentum of \secref{optics}.

Write $\mathbf r(u)=R(s(u))$ and let $\mathbf T,\mathbf n$ be the positive tangent and exterior normal.
At wall parameter $a$ with scaled height $z$ use the point
\begin{equation}\label{eq:band-mirror}
 M(a,z)=\mathbf r(a)+\frac{\sigma z}{2\nu_*(a)}\mathbf n(a).
\end{equation}
With $\epsilon=1$ for incidence (index $-$) and $\epsilon=-1$ for departure (index $+$), the nominal base $X$ and signed length $\ell$ satisfy
\[
 \mathbf r(X)+\ell e(X,y)=M(a,z),\qquad
 e=p\mathbf T+\epsilon\sqrt{1-p^2}\,\mathbf n .
\]
For bounded $a,y,z$ we claim
\[
 X-a=t\delta z\,O(1),\qquad \ell=t\delta^2 z\,O(1)
\]
with smooth bounded coefficients in every fixed order.
Writing $X=a+t\delta X_\Delta,\ \ell=t\delta^2 L_1$, we resolve the equation in the frame at $a$.
Dividing the tangent component by $t\delta^2$ and the normal component by $t\delta^3$ gives
\[
 X_\Delta/g(a)+L_1=o(1),\qquad
 \epsilon\lambda_*(a)L_1-z/(8c^3\lambda_*(a))=o(1)
\]
with smooth errors on bounded boxes of all variables.
Here $\mathbf r'=\delta\mathbf T/g$ makes the linear part of the chord at $a$ tangential, with remainder $O(t^2\delta^4)$.
The frame change is $O(t\delta^2)$ and $\sqrt{1-p^2}/\delta=\lambda_*+O(t\delta)$.
The integral forms of these estimates give the derivative bounds.
The displayed linear systems have uniformly bounded inverses.
Thus the equations have unique nearby smooth solutions by implicit inversion on a box containing the linear solutions with a margin.
The two solutions vanish for $z=0$, proving the claim.

The momentum identity~\eqref{eq:band-physical} gives $e\cdot\mathbf r'=C'+\sigma y$ in the $u$ coordinate.
For the adjusted length $E$ of~\eqref{eq:optical-length}, the $z$ component of~\eqref{eq:optical-differential} yields
\[
 E_z=\frac{e\cdot\mathbf n(a)}{2\nu_*(a)}-yX_z
     =\epsilon/2+O(t\delta).
\]
Integration from zero proves~\eqref{eq:optical-limit}. All the formulas apply also to periodic copies of these boxes.

The factor $t$ in $\sigma$ comes from writing $\rho=t\delta v$.
We take $h=tf$ at a single reflection to match the leading shear $q\,t\delta v=tv$ accumulated over $q$ steps of~\eqref{eq:band-step}.
For fixed $f\in C_c^\infty(\R)$ the two inversions of \secref{optics} with $h=\tau f$ converge smoothly in all variables, including $\tau$ near zero.
Integrating from the identity at $\tau=0$ gives, in $(u,v)$,
\begin{equation}\label{eq:band-kick}
 K_{tf}(u,v)=(u,v)+t(0,-f'(u))+o(t).
\end{equation}
More generally a profile $h=O(t)$ moves both nominal bases from $a$ by $O(t^2\delta)$.
Its physical displacement in~\eqref{eq:band-mirror} has $C^j$ norm at most
\begin{equation}\label{eq:band-cost}
 C_j t^2\delta^{3-j}\qquad (0\le j\le r)
\end{equation}
in a fixed boundary parameter, since $u_s=g/\delta$.
These bounds tend to zero, preserving embeddedness and positive curvature.
The new normal differs from each nominal normal at the corresponding base by $O(t^2\delta^2)=o(\delta)$.
The rays retain their opposite normal signs and reflection is specular.

We describe actual collisions by their incoming oriented lines at the nominal wall.
This is a smooth coordinate change for each fixed $q$.
Both intersections are transverse and unique at the end with positive exterior normal component.
A nominal flight has length comparable to $\delta$ by the chord expansion.
Each endpoint correction on the same oriented line is $O(t^2\delta^2)$.
The resulting flight has positive length, and the open chord lies inside the perturbed table by strict convexity.
Thus the map in these coordinates is exactly $B_0K_h$ on the boxes used here.

\subsection{Two saddles with equal action}

With an even smooth cutoff $0\le\psi\le1$ equal to one for $|u|\le1/10$ and zero for $|u|\ge1/6$, define
\[
 f(u)=(1/32-u^2/2)\psi(u),\qquad V(u)=\sum_{k\in\mathbb Z} f(u-k).
\]
The physical wall carries a single copy of the displacement per circuit, with profile $tf_q$ for $f_q(u)=\sum_{\ell\in\mathbb Z}f(u-\ell q)$.
Writing $K_{tf}$ for the corresponding change of reflection, we set $B_1=B_0K_{tf}$ and $F=B_1^q-(q,0)$ on the lift.
On a fixed rectangle containing $[-1,2]\times[-1,1]$ the return involves the potential $V$ of period one through the expansion
\begin{equation}\label{eq:band-limit}
 F=\mathrm{id}+t(v,-V'(u))+o(t).
\end{equation}

To compute the effect of the displacement, first sum~\eqref{eq:band-step} for the unperturbed iterates $\Phi_i=B_0^i$. This gives
\[
 \Phi_i=(u+i+i t\delta v,v)+O(t\delta),\qquad 0\le i\le q .
\]
The derivative bounds follow as for~\eqref{eq:iterates} with derivative factor $1+Ct\delta$.
On each base interval of width less than $1/4$ there is at most one $0\le i<q$ for which $u+i$ can lie within $1/4$ of $q\mathbb Z$.
All other indices miss the support, also after a change of size $O(t)$ at this index, by the partial iterate estimates.
Thus $B_1^q=\Phi_{q-i} K_{tf}\Phi_i$ if the index exists, and $B_1^q=\Phi_q$ otherwise.
Writing each integer uniquely as $\ell q-i$ gives $\sum_{i=0}^{q-1} f_q'(u+i)=V'(u)$, with at most one nonzero term.
Integrating $D\Phi_{q-i}=I+O(t)$ along the change~\eqref{eq:band-kick} now proves~\eqref{eq:band-limit}.
The same argument gives positions $u+i+O(t)$ and velocities $v+O(t)$ at every intermediate step.

The upper separatrix of $H_0=v^2/2+V(u)$ joins $(0,0)$ to $(1,0)$ in \figref{resonance}.
At both endpoints the linearized field has eigenvalues $1,-1$, so $(F-\mathrm{id})/t$ has unique nearby zeros $P,Q$ for large $q$.
Their multipliers for $F$ are $1+t(1+o(1))$ and $1+t(-1+o(1))$.
Commutation with $B_1$ and the limit $B_1P\to(1,0)$ identify $Q$ with $B_1P$.
The intermediate position estimates exclude any smaller positive period modulo $q$.

To compute the actions put $\alpha=v\,du$.
By~\eqref{eq:optical-action} the reflection has primitive $E_+-E_-$ since the optical momentum is $-v$.
By~\eqref{eq:band-physical} and the chord differential, the nominal flight from $u_+$ to $u'$ has primitive
\[
 \big(C(u')-C(u_+)-L_0\big)/\sigma
\]
where $L_0$ is its chord length.
Take lifts with the small forward chord, so that simultaneous period shifts cancel in the difference of the two $C$ values.
Writing $\ell_\pm$ for the signed lengths of the matched rays at the current impact, put $C_-(u,v)=C(u)+\ell_-(u,v)$.
Composition gives a periodic primitive $G$ of $B_1^*\alpha-\alpha$ with
\[
 \sigma G=C_-\circ B_1-C_- -L_{\rm true},\qquad
 L_{\rm true}=L_0+\ell_- \circ B_1-\ell_+ .
\]
The reflection contributes $\ell_++C(u_+)-\ell_- -C(u)$ in length units.
Summing over a period-$q$ orbit of winding one, the $C_-$ terms telescope to the increment of $C$ over one circuit.
Consequently
\begin{equation}\label{eq:band-action}
 S_F=\sum_{i=0}^{q-1}G\circ B_1^i,\qquad
 dS_F=F^*\alpha-\alpha,\qquad S_F(P)=S_F(Q).
\end{equation}
The equality at $P,Q$ follows by cyclic permutation of the same $q$ values.
Moreover $S_F-S_F(P)=O(t)$ on our rectangle by~\eqref{eq:band-limit} and integration.

\subsection{Uniform branches as the multipliers approach one}

We give the details to control all fixed derivative orders in the join.
At the left saddle use $x=u$ and $T=F$.
At the right take $x=1-u$ and let $T$ be $F^{-1}$ in these reflected coordinates, keeping $v$.
On compact subsets of $|x|<3/4,\ |v|<1$, both satisfy
\[
 T(x,v)=(x,v)+t(v,-f'(x))+o(t).
\]
This follows by inversion of~\eqref{eq:band-limit} and evenness of $f$.
For $|x|\le1/10$ the field is $(v,x)$.
In $s=(x+v)/2,\ w=(v-x)/2$ on the square $|s|,|w|\le 1/40$ we have
\[
 T(s,w)=((1+t)s,(1-t)w)+t e(s,w),\qquad e=o(1).
\]

Translate to the actual saddle and take an eigenbasis tending to the coordinate basis.
Such bases exist since $(DT-I)/t$ there tends to $\operatorname{diag}(1,-1)$.
The multipliers are reciprocal by area preservation, and $1-\rho\sim t$ for the smaller one $\rho$.
After subtracting the linear part in the centered coordinates, the remainder is $o(t)$ smoothly on a slightly smaller fixed square, since the limiting field was linear there.
Hence $E\to0$ in Lemma~\ref{lem:axis}.
We may use that lemma with radius $0.012$ since $2(0.012)<1/40$.

Back in $(x,v)$ the resulting curve tends smoothly to the parametrized line $(a,a)$ for $|a|\le0.012$.
It is therefore a graph $v=\ell_q(x)\to x$ near $[0,d]$, $d=1/100$.
Let $L_q$ be the segment from the saddle to $x=d$.
By the lemma, $T^{-1}$ acts on it by $a\mapsto\rho a$.
In particular $T^{-1}L_q\subset L_q$ and inverse iterates move strictly toward the saddle on the positive side.

To continue the local graph, we compare it with the limiting separatrix $b_0(x)=\operatorname{sgn}(x)\sqrt{2(f(0)-f(x))}$.
This function equals $x$ near zero and satisfies $b_0 b_0'=-f'$, so the limiting flow $\Phi^\tau$ on its graph reduces to $\dot x=b_0(x)$.
We follow this flow for the fixed finite time
\[
 \tau=\int_d^{0.72}\frac{dx}{b_0(x)},\qquad n_q=\lfloor\tau/t\rfloor .
\]
The segment $[0,d]$ then projects to $[0,0.72]$.
The scalar flow derivative is $\exp(\int b_0'(x(\theta))\,d\theta)$ and is bounded away from zero on this compact time interval.
A slightly enlarged initial segment and time interval still give trajectories compactly inside the working box.

Uniformly for $0\le k\le n_q+1$, the curves $T^k(x,\ell_q(x))$ differ from $\Phi^{kt}(x,b_0(x))$ by $o(1)$ smoothly on this enlarged initial segment.
Since $T-\Phi^t=o(t)$, the error satisfies $E_{k+1}\le(1+Ct)E_k+o(t)$ with $E_0=o(1)$, keeping the iterates inside the box by the fixed margin.
The same estimate holds at each derivative order by induction, since the highest derivative is multiplied by $I+O(t)$ and all higher step derivatives are $O(t)$.
Summation for bounded $kt$ proves the assertion.

Thus $T^{n_q}L_q$ is a graph extending past $x=0.70$, converging smoothly to $b_0$.
Its inverse dynamics is conjugate to that on $L_q$, with increasing projections.
Its image under $T$ contains it and is also a graph by the estimate at $n_q+1$.
Returning to $u$ gives two graphs
\[
 v_-\ \text{on }[P_u,1/2],\qquad v_+\ \text{on }[3/10,Q_u],
\]
with extensions across the endpoints.
On each, $A_i(u)=F_1(u,v_i(u))$ has positive derivative and advances strictly except at the saddle.
The branch is invariant wherever both bases lie in its interval.
On the overlap both graphs converge smoothly to $v_0=\sqrt{2(f(0)-V)}=1/4$.

\subsection{An exact join by a second reflection}

We normalize the two primitives $S_i'=v_i$, $i=-,+$, by $S_i(2/5)=0$.
Writing $P_-=P,\ P_+=Q$, we have on the part of each branch whose image stays in its interval
\begin{equation}\label{eq:band-graph}
 S_i(A_i(u))-S_i(u)=S_F(u,v_i(u))-S_F(P_i).
\end{equation}
The derivatives agree by invariance and~\eqref{eq:band-action}.
The domain is an interval reaching the saddle by monotonicity, so evaluation there gives the constant.

Interpolate the potentials by $W=(1-\zeta)S_-+\zeta S_+$ with a smooth cutoff $\zeta$ equal to zero up to $0.37$ and one from $0.43$ onwards.
Extend by the corresponding branch potentials.
Their common normalization gives $W'\to1/4$ smoothly on $[0.30,0.50]$.
On $[0.31,0.49]$ solve
\[
 F_2(u,z_*(u))=W'(F_1(u,z_*(u))),\qquad A_*(u)=F_1(u,z_*(u)).
\]
The difference has derivative $1+O(t)$ in the unknown on $[-1,1]$ and opposite signs at the endpoints.
Hence $z_*=W'+O(t)$ smoothly by implicit differentiation.
Define
\[
 Z(u)=W(A_*(u))-S_F(u,z_*(u))+S_F(P).
\]
We have $Z'=z_*$ by~\eqref{eq:band-action}, and $Z-W=O(t)$.
For $u\le0.35$ or $u\ge0.45$ in this interval, both the input and its image see the same branch potential since the step is $O(t)$.
Then $z_*=v_i$ by uniqueness, and $Z=W$ by~\eqref{eq:band-graph} and the exact equality $S_F(P)=S_F(Q)$.
This equality fixes the additive constant also on the right.

For $0.32\le a\le0.48$ and $|z|\le1$ put
\[
 H(a,z)=\mathcal E_-(-W)(a,z)-\mathcal E_+(-Z)(a,z).
\]
The signs reflect the convention $y=-v$.
The estimates of \secref{optics} keep both bases in the preceding interval and give $H(a,0)=Z(a)-W(a)$ and $H_z\to1$ smoothly.
Thus $H(a,h(a))=0$ has a unique solution $|h|<1$ which vanishes on both end intervals.
Implicit differentiation bounds all its derivatives, and
\[
 h(a)=-\frac{Z(a)-W(a)}{\int_0^1 H_z(a,\theta h(a))\,d\theta}=O(t)
\]
in every fixed order.
Extend by zero, with support in $[0.35,0.45]$.
At this solution the incident and departing bases $i(a),o(a)$ equal $a+O(t^2\delta)$ with derivatives.
They are increasing diffeomorphisms of the interval, equal to the identity near its ends.
Equation~\eqref{eq:optical-join} gives
\[
 K_h(i(a),W'(i(a)))=(o(a),Z'(o(a))).
\]

Use $tf+h$ on the wall, with disjoint supports modulo $q$.
The size satisfies~\eqref{eq:band-cost}.
Starting on the graph of $W'$, first apply the possible change $K_h$ and then follow $B_1$.
At times $1\le j<q$ this candidate trajectory has positions $u+j+O(t)$ modulo $q$.
As $-o(1)\le u\le 1+o(1)$, those intermediate bases miss $[0.30,0.70]$ by a fixed margin, including the wrapped part at $j=q-1$.
Induction on the steps now identifies the full trajectory with this candidate up to the last arrival, since $K_h$ is exactly the identity at each intermediate base.
The terminal incoming ray is recorded before reflection.
The actual $q$-step return on this graph, with the period subtracted, is $F K_h$.
The orbit of $P$ also misses the new support by a margin, so its period, multipliers and phase relation are unchanged.

On the joining interval the projected return is $i(a)\mapsto A_*(o(a))$.
It has positive derivative and advances by $t/4+o(t)$ by~\eqref{eq:band-limit}.
The image is on the graph of $W'$ by the equation for $z_*$.
Elsewhere the unmodified branches apply since a step of size $O(t)$ cannot reach the interpolation there.
The resulting interval map is increasing, fixes both endpoints and advances strictly in the interior.
This gives the claimed smooth closed arc in the actual collision coordinates, using transversality of the two walls with the incoming lines.

\subsection{An isolated arc of the wall}

Put $a_0=3/5$ and $a_\pm=a_0\pm t/25$.
On $[0.55,0.65]$ the graph height tends to $1/4$ and the projected advance is $t/4+o(t)$.
In particular the return sends $a_-$ beyond $a_+$.
Take $U$ open of radius $3t/100$ about $a_0$ and $J$ closed of radius $t/50$.
There the wall is unchanged, so the graph over $J$ is an actual collision graph $\gamma$.
By monotonicity all nonzero multiples of $q$ applied to $\gamma$ lie in the two closed tails cut at $a_\pm$.
Their actual wall projections avoid $\overline U$ by uniqueness of the incoming intersection on the unchanged interval.
The union of the tails and the $q-1$ intermediate images of the entire closed arc is compact.
It contains the orbit and all nonzero iterates of $\gamma$, and its projection misses $\overline U$.

All intermediate velocities remain bounded in the scaled coordinates.
By~\eqref{eq:band-angle} and the $o(\delta)$ change of the normals, the actual angles stay between two positive multiples of $\delta$.
Thus the entire compact set and $\gamma$ lie in the prescribed collar for large $q$.
The displacements and $\overline U$ lie within $O(\delta)$ of the mark in arclength and hence inside $I$.
Finally~\eqref{eq:band-cost} gives convergence to zero through order $r$ in the original parameter.
This proves Proposition~\ref{prop:band}.\qed
\section{The return along a common branch}\label{sec:transit}

We fix $q$ and work on the perturbed table $R$ of Proposition~\ref{prop:band}.
In any positively oriented regular boundary parameter $s$, reflection preserves the momentum $p=e\cdot R_s(s)$ of a unit ray $e$, and the chord differential gives invariance of $ds\wedge dp$.
Over $J$ the common branch has the form $\gamma(s)=(s,p_0(s))$.
In the original arclength parameter, for instance, the wall is unchanged there and~\eqref{eq:band-physical} gives
$p_0(s)=p_*(s)-t\delta^3g(s)W'(u(s))/(4c^3)$.
Under $B^q$ this branch has backward limit $P$ and forward limit $Q=BP$.

A long excursion enters a neighborhood of $Q$ near the stable axis, leaves near the unstable axis and returns to the same part of the wall.
We want its limiting return to fix an interval pointwise and act there to first order by a nonzero shear.
The two ends must use the same displacement of the wall.
When we carry the rays back to $R$ and measure momenta relative to $p_0$, this displacement contributes opposite first-order terms on arrival and departure.
A shift of the momentum origin contributes equally at both ends, giving the other parameter needed to center the return.

\Needspace{18\baselineskip}
\begin{lemma}\label{lem:transit}
Let $\varrho\in(0,1)$ be the contracting multiplier of $B^q$ at $Q$ and put $\varepsilon_N=\varrho^N$.
Fix a compact interval $K$ and an open interval $V$ with
$K\Subset V\Subset\operatorname{int}J$.
There are an integer $l\ge1$, smooth functions $a,b$ with $a'b'\ne0$ on $V$, and smooth nominal boundaries $R_N$ with collision maps $B_N$ such that
\[
 R_N\longrightarrow R,\qquad
 \operatorname{supp}(R_N-R)\subset V .
\]
There are momentum origins $p_N^0\to p_0$ such that, in the coordinates
\[
 u=\frac{p-p_N^0(s)}{\varepsilon_N},\qquad
 ds\wedge dp=\varepsilon_N\,ds\wedge du ,
\]
the branches of $B_N^{\tau_N}$, $\tau_N=q(N+2l)-1$, converge smoothly on a fixed neighborhood of $K\times\{0\}$ to the map $(s,u)\mapsto(t,u')$ given by
\begin{equation}\label{eq:transit}
 u=a'(s)\big(b(t)-b(s)\big),\qquad
 u'=\big(a(t)-a(s)\big)b'(t).
\end{equation}
The limit fixes $u=0$ pointwise and has derivative there
\begin{equation}\label{eq:transit-shear}
 \begin{pmatrix}1&1/(a'(s)b'(s))\\0&1\end{pmatrix}.
\end{equation}
For all sufficiently large $N$, both endpoints lie over $V$ and the return error is $O_j((N+1)\varepsilon_N)$ in each fixed $C^j$ norm.
The entire itinerary stays in $0<\varphi<\eta$, with all intermediate impacts missing $\overline U$ by a positive margin.
\end{lemma}

\begin{proof}
We separate the passage near $Q$ from the two outer segments so that the displacement of the mirror enters only through the endpoint equations.

\smallskip
\noindent\textit{Coordinates at the saddle.}
We first construct smooth area coordinates $(X,Y)$ at $Q$ in which the stable and unstable curves are the respective coordinate axes and
\begin{equation}\label{eq:transit-local}
 B^q(X,Y)=\big(\varrho X(1+XY f(X,Y)),\
                  \varrho^{-1}Y(1+XY g(X,Y))\big).
\end{equation}
Writing $F=B^q$ in a determinant-one eigenbasis centered at $Q$, we apply Lemma~\ref{lem:axis} to $F^{-1}$ with $e=(1,0)$ and to $F$ with $e=(0,1)$.
In the resulting parametrizations $F$ acts on the stable and unstable curves by $x\mapsto\varrho x$ and $y\mapsto\varrho^{-1}y$, respectively, wherever these expressions stay in the chart.

Adding the two parametrizations gives a chart with area density $w_*(X,Y)$ equal to one at the origin.
We first replace $X$ by $X'=Xw_*(0,Y)$, so that the new density $\widetilde w$ is one along $X'=0$.
The vertical coordinate $\int_0^Y\widetilde w(X',y)\,dy$ then gives an area chart.
Both changes fix the axes pointwise, preserving the linear restrictions of $F$.

On each axis $DF$ is triangular, so its determinant determines the transverse multiplier.
In particular the second component minus $\varrho^{-1}Y$ vanishes together with its $Y$ derivative on $Y=0$.
After smooth division by $Y^2$ the quotient still vanishes on $X=0$, first for $Y\ne0$ and then by continuity at zero.
Dividing by $X$ and treating the first component in the same way gives~\eqref{eq:transit-local}.
In a smaller box, nonzero $|Y|$ grows by a factor bounded away from one in forward time, as does nonzero $|X|$ in backward time.
An orbit staying in the box in either direction must therefore lie on the corresponding axis.

\smallskip
\noindent\textit{The outer segments.}
We shrink the chart so that its first $q$ phases lie in the prescribed collar and miss $\overline U$.
For sufficiently large $l$ we then have
\[
 B^{ql}\gamma(s)=(a(s),0),\qquad
 B^{1-ql}\gamma(s)=(0,b(s)),\qquad s\in\overline V .
\]
For the second identity, $B^{1-ql}$ sends the backward tail approaching $P$ into the corresponding tail at $BP=Q$.
More precisely, $B^{-qk}B^{1-ql}\gamma=B(B^q)^{-(k+l)}\gamma$ approaches $Q$ as $k+l\to\infty$.
On the connecting interval of Proposition~\ref{prop:band} the forward and backward iterates move monotonically to the respective endpoints.
In a smooth interval parameter the distances to these endpoints decrease to zero uniformly on the compact set $\overline V$.
Thus one choice of $l$ brings both tails into the local saddle arcs.
The functions $a,b$ are regular parameters on their axes, and increasing $l$ makes their values as small as required.

The two maps to the saddle chart, denoted by $E$ and $L$, take the graph tangent $(1,p_0'(s))$ to $(a'(s),0)$ and $(0,b'(s))$ at $(s,p_0(s))$.
As both maps preserve area, taking determinants against this tangent gives, for any vector $(h,k)$,
\begin{equation}\label{eq:transit-transverse}
 (DE(h,k))_2=\frac{k-p_0'(s)h}{a'(s)},\qquad
 (DL(h,k))_1=-\frac{k-p_0'(s)h}{b'(s)}.
\end{equation}

\smallskip
\noindent\textit{Centering by a normal displacement.}
Let $G$ be the product of $ab$ with a smooth cutoff supported in $V$ and equal to one near $K$.
With $\mathbf n$ the exterior unit normal and $\nu(s)=e_{\rm in}(s,p_0(s))\cdot\mathbf n(s)>0$, we set
\begin{equation}\label{eq:transit-mirror}
 \mathbf d=\frac{G}{2\nu}\mathbf n,\qquad R_N=R+\varepsilon_N \mathbf d,\qquad
 C=\frac{a'b-ab'}2,\qquad p_N^0=p_0+\varepsilon_N C .
\end{equation}
The changes tend smoothly to zero and $R_N$ retains positive curvature.

To compute the first variation we temporarily allow $\varepsilon$ to vary on both sides of zero.
For either the outgoing or the incoming unit ray $e_\varepsilon$ at $R(s)+\varepsilon\mathbf d(s)$ with momentum $p_0(s)+\varepsilon(C(s)+u)$, we recover its coordinates on the original curve from
\[
 R(S)-R(s)-\varepsilon \mathbf d(s)=\lambda e_\varepsilon,\qquad
 P=e_\varepsilon\cdot R'(S).
\]
At $\varepsilon=0$ the solution is $S=s$, $\lambda=0$, with $e=e_0$ depending only on $s$.
Independence of the columns $R'(s),-e$ gives a smooth solution near $K\times\{0\}\times\{0\}$ in $(s,u,\varepsilon)$, with the same normal sign on the two curves.
Write $M_{\rm out}$ and $M_{\rm in}$ for the two maps to $(S,P)$.

Dots denote derivatives at $\varepsilon=0$.
We have $R'(s)\dot S=\mathbf d(s)+\dot\lambda e$ and
$\dot e\cdot R'(s)=C(s)+u-e\cdot \mathbf d'(s)$ by the momentum condition.
Since $p_0=e\cdot R'$ and $e'\cdot e=0$,
\[
 \dot P-p_0'\dot S
 =\dot e\cdot R'-e'\cdot R'\dot S
 =C+u-(e\cdot \mathbf d)' .
\]
The scalar product $e\cdot \mathbf d$ equals $-G/2$ on departure and $G/2$ on arrival.
In particular the same displacement supplies both corrections.

Define the scaled maps $\mathcal A_\varepsilon,\mathcal B_\varepsilon$ by
\[
 E M_{\rm out}=(\mathcal A_{\varepsilon,1},\varepsilon\mathcal A_{\varepsilon,2}),\qquad
 L M_{\rm in}=(\varepsilon\mathcal B_{\varepsilon,1},\mathcal B_{\varepsilon,2}).
\]
The components divided by $\varepsilon$ vanish at zero before division, so the maps extend smoothly.
Using~\eqref{eq:transit-transverse} and $G=ab$ near $K$ gives
\[
 \begin{aligned}
 \mathcal A_0(s,u)
   &=\left(a(s),\frac{u+C(s)+G'(s)/2}{a'(s)}\right)
     =\left(a(s),b(s)+\frac{u}{a'(s)}\right),\\
 \mathcal B_0(t,u')
   &=\left(-\frac{u'+C(t)-G'(t)/2}{b'(t)},b(t)\right)
     =\left(a(t)-\frac{u'}{b'(t)},b(t)\right).
 \end{aligned}
\]
The choice of $G$ and $C$ in~\eqref{eq:transit-mirror} thus makes the two maps agree on the diagonal $s=t$, $u=u'=0$.

\smallskip
\noindent\textit{Matching through the saddle.}
With $\varepsilon=\varepsilon_N$, we remove the linear contraction and expansion from the $N$ iterates of~\eqref{eq:transit-local} by setting
$A_i=\varrho^{-i}X_i$ and $C_i=\varrho^{i-N}Y_i$.
As $X_iY_i=\varepsilon A_i C_i$, each step in $(A,C)$ differs from the identity by $\varepsilon$ times a smooth function of $A,C,\varrho^i,\varrho^{N-i}$.
On a fixed small box the error in every fixed order $j$ is at most $C_j\varepsilon$.
Choose $l$ above so that $(a(s),b(s))$ lies in the concentric half box for $s\in K$.
All iterates starting in the half box remain in the larger one for large $N$ by summing the order-zero bound.
Their composition $P_N$ satisfies
\[
 \|P_N-\mathrm{id}\|_{C^j}=O_j(N\varepsilon).
\]
The first derivative products have norm at most $(1+C_1\varepsilon)^N$.
At each higher order the chain rule adds terms of size $O_j(\varepsilon)$ involving only lower derivatives of the partial composition.
Induction and the same derivative product bound give the estimate.

The exact matching equation is
$\mathcal B_\varepsilon(t,u')=P_N\mathcal A_\varepsilon(s,u)$.
The unit Jacobian of $\mathcal B_0$ allows us to solve, for an independent vector $h$ near zero,
\[
 \mathcal B_\varepsilon(t,u')=\mathcal A_\varepsilon(s,u)+h
 \quad\text{as}\quad
 (t,u')=\Phi(s,u,\varepsilon,h)
\]
smoothly near the compact diagonal.
Here $b$ is strictly monotone on $V$, so the inverse at zero is single valued.
The local inverses agree on a common neighborhood of the compact diagonal.
Otherwise two distinct solutions with the same image could persist arbitrarily close to it as $\varepsilon\to0$.
Compactness and injectivity at zero would give a common limit, contradicting local inversion there.
With $h=(P_N-\mathrm{id})\mathcal A_\varepsilon(s,u)$, integration along the segment from $(0,0)$ to $(\varepsilon,h)$ in the last two arguments of $\Phi$ gives an error of $O_j((N+1)\varepsilon)$ in each fixed order.
Equating $\mathcal B_0(t,u')$ and $\mathcal A_0(s,u)$ gives~\eqref{eq:transit}, whose derivative along $u=0$ is~\eqref{eq:transit-shear}.

The outer segments have $ql$ and $ql-1$ collisions.
Their strict intermediate impacts retain the collar and exclusion margins by Proposition~\ref{prop:band} and compactness.
Those of the middle block, including the two junctions, satisfy the same requirements by the choice of chart.
Only the initial and final endpoints change when the oriented lines are cut at $R_N$.
On every resulting chord the directed ray has negative normal component at departure and positive normal component at arrival.
Strict convexity therefore gives a positive length and puts the open chord inside the table.
The endpoint angles retain their margins by continuity.
Shrinking the fixed neighborhood keeps both ends inside the interval where $G=ab$.
Thus the matched paths give the asserted branches of $B_N^{q(N+2l)-1}$.
\end{proof}
\section{Approximating the return with one reflection reserved}\label{sec:words}
We keep the table of Proposition~\ref{prop:band} fixed, together with $q$, the common branch, the boundary parameter and the collar $0<\varphi<\eta$.
In this section $\delta$ denotes the width of a window, which we can now choose independently of $q$.

\begin{lemma}\label{lem:words}
Let $G$ be a smooth diffeomorphism of the plane preserving $dx\wedge dy$.
Fix a closed round disk $\Delta$ centered at zero, an open interval $V\Subset\operatorname{int}J$ and a point $s_*\in V$.
There is a sequence of smooth normal displacements supported in $V$ and tending to zero in $C^\infty$ such that rescaled iterates $F$ of the perturbed billiard maps converge to $G$ in $C^\infty$ on $\Delta$.
The iteration counts tend to infinity.
The source and image lie with a buffer in one coordinate window shrinking to $\gamma(s_*)$.
The chart has constant positive area ratio.
The boundary projection of this window with its buffer is disjoint from the projections of all intermediate impacts.
All impacts stay in $0<\varphi<\eta$.

In this window a further displacement with a smooth profile $h$ compactly supported in the enlarged initial interval and small in $C^2$ changes the return $F$ to $F K_h$ in nominal incoming coordinates.
The data converge as in~\eqref{eq:optical-limit}.
The operator from profiles to physical displacements tends to zero in every fixed $C^r\to C^r$ norm.
For a fixed bounded support interval the admissible $C^2$ size is uniform for all sufficiently late members of the sequence.
For these profiles the intermediate impacts still avoid the window, also in boundary projection.
The boundary stays unchanged in $\operatorname{int}J\setminus\overline V$, and all impacts of these passages miss this set.
\end{lemma}

\noindent\emph{Proof.}
We first approximate $G$ by shears and then assign each step a distinct part of the mirror.
Turaev~\cite{Tur} proved approximation on compact sets by iterates of polynomial symplectic maps.
For approximation by horizontal and vertical shears see Berger and Turaev~\cite[Corollaries~1.1 and~1.2]{Generators}.
We give a direct argument for the plane with the first step prescribed.

\subsection{Shear products}
Write $H_\beta(x,y)=(x+\beta y,y)$ with $\beta\in\{-1,1\}$ and $V_f(x,y)=(x,y+f(x))$.
We explain why finite products of steps $H_\beta V_f$ with first step $H_\beta$ approximate $G$ on a slightly larger closed disk $\Delta^+$.

Join the identity to the linear part $DG(0)$ by a smooth path in $\mathrm{SL}(2,\R)$.
Continue the isotopy by $(G(tz)-G(0))/t$ from $t=0$ to $1$, then translate by $G(0)$.
The quotient extends smoothly to $t=0$ by integration along the segment.
Smooth the time joins by flat reparametrization.
The velocity field of this area-preserving isotopy is Hamiltonian since the plane is simply connected.
One can take a smooth time-dependent primitive of its contraction with area by radial integration.
Multiply it by a cutoff equal to one on a neighborhood of all trajectories from $\Delta^+$.
The new Hamiltonian flow agrees with the isotopy on these trajectories.

The quarter turn $R_*=H_\beta V_{-\beta x}H_\beta$ satisfies $R_*^4=1$.
Consequently $H_\beta^{-1}=R_*^{-1}H_\beta V_{-\beta x}$ is a forward word, as are $V_f=H_\beta^{-1}(H_\beta V_f)$ and horizontal shears by rotation.
In particular, the flow of a function of $x+\alpha y$ is a vertical shear in the coordinates $(x+\alpha y,y)$.
Both changes of coordinates are horizontal shears.

For a prescribed derivative order $j$, we approximate the Hamiltonian in $C^{j+2}$ on the time interval and a compact box containing the trajectories from $\Delta^+$ with a margin.
A polynomial approximation follows by smooth extension with a cutoff, convolution with a narrow Gaussian and truncation of the resulting entire Taylor series.
For each degree $d$, the $d+1$ forms $(x+\alpha_i y)^d$ with distinct fixed $\alpha_i$ span the homogeneous polynomials of degree $d$ by the Vandermonde determinant.
Thus the approximating field is a sum of fields of single linear forms with coefficients depending smoothly on time.

At the start of each time step of length $h$ we freeze these coefficients and compose the time-$h$ flows of the summands in a fixed order.
To prove convergence through order $j$, consider the finite system obtained by differentiating the flow equation up to that order.
On a compact neighborhood of the trajectories and their derivatives, a $C^{j+1}$ Hamiltonian error changes this system by at most a constant times that error.
Gronwall's inequality controls the solution error, keeping it in the neighborhood for sufficiently close approximations.
For the fixed polynomial, both freezing and splitting have one-step error $O(h^2)$ on this same finite system by Taylor expansion.
Its propagation factor is at most $1+Ch$, giving total error $O(h)$.
All linear changes used to realize the summands may be fixed independently of their coefficients, including at zero coefficients.

Starting the composition with the identity word $R_*^4$ leaves the initial reflection free.
Reading the rightmost factor first, we obtain a product
\begin{equation}\label{eq:word}
 (H_\beta V_{f_{L-1}})\cdots(H_\beta V_{f_1})(H_\beta V_{f_0}),\qquad f_0=0,\quad L\ge3 .
\end{equation}
Each $f_i$ is smooth in the horizontal variable, and the product approximates $G$ on $\Delta^+$ to the prescribed finite order.

\subsection{Positioning the windows}

With $K\Subset V$ a compact interval containing $s_*$ in its interior, Lemma~\ref{lem:transit} supplies the functions $a,b$ that determine the scale and sign
\[
 c=|a'(s_*)b'(s_*)|,\qquad
 \beta=\operatorname{sgn}(a'(s_*)b'(s_*)).
\]
Since neither derivative vanishes, $c>0$ and the sign $\beta$ fixes the horizontal shear in~\eqref{eq:word}.

We choose a bounded open disk $W$ containing $\Delta^+$ and $G(\Delta^+)$ with a positive margin, so that sufficiently good approximations keep the terminal images strictly inside $W$.
Just before step $i$ the images of $\Delta^+$ project into a bounded horizontal interval.
At step zero we include the entire projection of $\overline W$, and at every step we enlarge the interval to allow for cutoffs and small shifts between nominal and actual impacts.

\begin{figure}[!htbp]
\centering
\begin{tikzpicture}[x=1cm,y=1cm,font=\small,text=mathInk]
  \begin{scope}[shift={(-5.12,1.58)},x=.302cm,y=.31cm]
    \draw[mathInk,line width=.52pt,-{Stealth[length=4pt,width=3pt]}]
      (-8.15,0) -- (15.4,0) node[right] {$\bar x$};
    \draw[mathInk,line width=.52pt,-{Stealth[length=4pt,width=3pt]}]
      (-7.7,-9.9) -- (-7.7,1.05) node[above] {$\bar y$};
    \foreach \x/\lab in {-5/{-1},0/0,5/1,13/2}{
      \draw[mathInk,line width=.54pt] (\x,-.17) -- (\x,.17) node[above=1.2pt] {$d_{\lab}$};
      \draw[mathMuted,densely dotted,line width=.45pt] (\x,-.20) -- (\x,-9.55);
    }
    \draw[mathMuted,densely dotted,line width=.47pt] (-7.7,-5) -- (5,-5);
    \node[left] at (-7.7,-5) {$\omega_0$};
    \draw[mathInk!85,line width=.60pt] (-6.17,-1.07) rectangle (-3.83,-5.96);
    \draw[mathAccA,line width=.91pt,fill=mathWash] (-1.17,-4.04) rectangle (1.17,-5.96);
    \draw[mathInk!85,line width=.6pt] (3.83,-4.04) rectangle (6.17,-8.96);
    \draw[mathInk!85,line width=.6pt] (11.83,-7.04) rectangle (14.17,-8.96);
    \foreach \x/\a/\b in {-5/-2/-5,5/-5/-8}{
      \draw[mathAccB,line width=.86pt,-{Stealth[length=4.4pt,width=3.4pt]},shorten >=2.2pt]
                 (\x,\a) -- (\x,\b);
      \draw[mathInk,fill=white,line width=.61pt] (\x,\a) circle[radius=1.9pt];
      \fill[mathAccA] (\x,\b) circle[radius=1.9pt];
    }
    \foreach \x/\xx/\y in {-5/0/-5,0/5/-5,5/13/-8}{
      \draw[mathAccA,line width=.79pt,rayarrow=.58,shorten >=2pt,shorten <=2pt]
            (\x,\y) -- (\xx,\y);
    }
    \fill[mathAccA] (0,-5) circle[radius=2pt];
    \draw[mathInk,fill=white,line width=.61pt] (13,-8) circle[radius=1.9pt];
    \node[mathAccA,fill=white,inner sep=1.5pt] at (0,-3) {$h_0=0$};
    \node[fill=white,inner sep=1.5pt] at (9.8,-2.28) {$\omega_{-1}=\omega_0$};
  \end{scope}
  \node at (-4.02,-2.13) {(a)};
  \begin{scope}[shift={(3.18,-.93)},x=1.33cm,y=1.33cm]
    \draw[mathMuted!80,line width=.48pt,-{Stealth[length=3.7pt,width=2.5pt]}]
      (-1.45,0) -- (2.29,0) node[below,mathInk] {$x$};
    \draw[mathMuted!80,line width=.48pt,-{Stealth[length=3.7pt,width=2.5pt]}]
      (0,-.51) -- (0,2.18) node[left,mathInk] {$y$};
    \draw[mathInk!77,densely dotted,line width=.8pt] (1.2,0) circle[radius=.42];
    \draw[mathAccB,line width=.78pt,densely dashed]
      plot[domain=0:360,samples=97] ({1.2+.42*cos(\x)},{1.2+.42*(sin(\x)+cos(\x))}) -- cycle;
    \draw[mathAccA,line width=.98pt]
      plot[domain=0:360,samples=97] ({-.42*sin(\x)},{1.2+.42*(sin(\x)+cos(\x))}) -- cycle;
    \draw[mathAccB,line width=.72pt,rayarrow=.62] (1.2,0) -- (1.2,1.2);
    \draw[mathAccA,line width=.72pt,rayarrow=.57] (1.2,1.2) -- (0,1.2);
    \fill[mathInk] (1.2,0) circle[radius=1.25pt];
    \fill[mathAccB] (1.2,1.2) circle[radius=1.25pt];
    \fill[mathAccA] (0,1.2) circle[radius=1.25pt];
    \node[right] at (1.62,.22) {$E$};
    \node[right,mathAccB] at (1.63,1.20) {$V_{f_i} E$};
    \node[left,mathAccA] at (-.45,1.20) {$H_\beta V_{f_i} E$};
  \end{scope}
  \node at (3.84,-2.13) {(b)};
\end{tikzpicture}
\caption{A limiting passage with $\beta=-1$.
(a) Four successive centers in the common chart, with $d_{-1}=d_{L-1}$ and $f_i(0)=0$.
Open dots mark arrivals, filled dots departures.
At $d_0$ the two coincide.
(b) In local coordinates, $f_i(x)=x$ gives $H_\beta V_{f_i}(x,y)=(-y,y+x)$.
The two shears act successively on $E$.}
\label{fig:shears}
\end{figure}
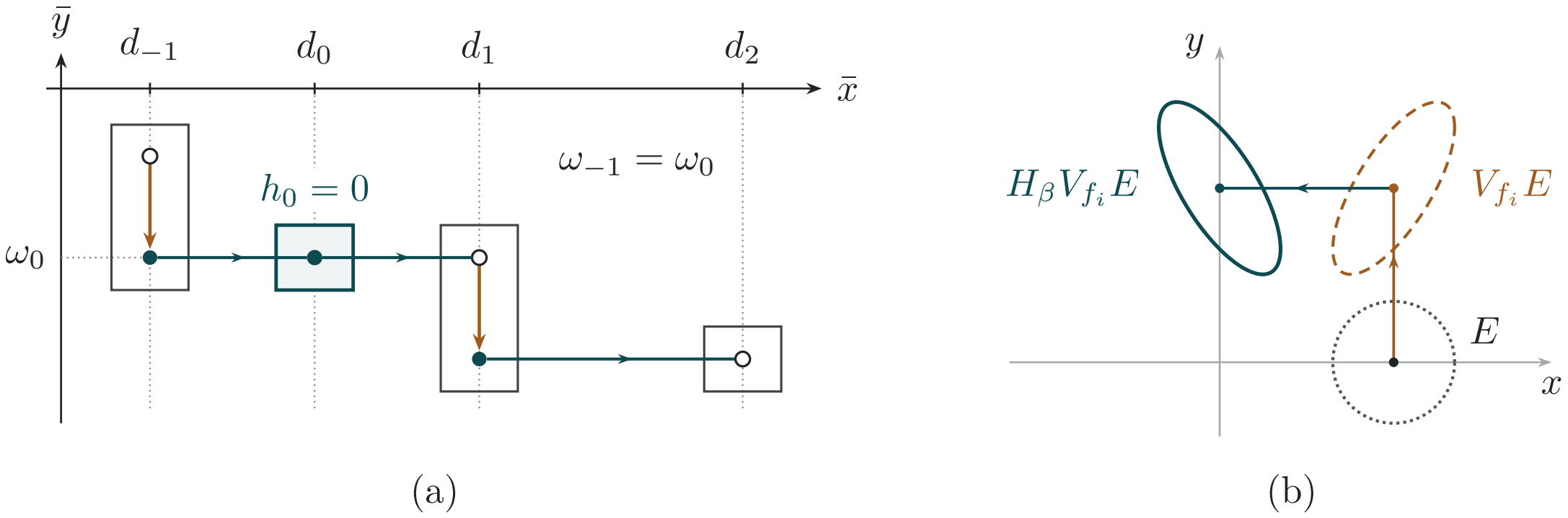

We separate the windows by translating the enlarged intervals by distinct constants $d_i$, with indices taken cyclically.
With $d_0=0$ and $d_{L-1}=-d_1$, a sufficiently large $|d_1|$ separates the closures of these three intervals.
We then place the remaining windows so that all closures are pairwise disjoint.
For small $\delta>0$ the centers and momentum offsets are
\[
 s_i=s_*+\delta d_i,\qquad \omega_i=(d_{i+1}-d_i)/\beta.
\]
All windows use a single chart $(\bar x,\bar y)$ on $R_N$ given by
$s=s_*+\delta\bar x$, $u=\delta c\bar y$, with $u$ as in Lemma~\ref{lem:transit}.
The local coordinates $(\bar x,\bar y)=(x+d_i,y+\omega_{i-1})$ in window $i$ give
\begin{equation}\label{eq:word-window}
 s=s_i+\delta x,\qquad
 u=\delta c(y+\omega_{i-1}),\qquad
 ds\wedge dp=\sigma\,dx\wedge dy,\qquad
 \sigma=\varepsilon_N\delta^2 c .
\end{equation}
The physical windows, including their buffers, lie in $K$ for sufficiently small $\delta$.
Cutting off a primitive inside the enlarged interval gives a smooth profile $h_i$ supported there with
\begin{equation}\label{eq:word-kick}
 h_i'(x)=f_i(x)+\omega_i-\omega_{i-1}
\end{equation}
on the working interval.
The symmetry of the neighboring centers gives $\omega_{L-1}=\omega_0$, so $f_0=0$ allows us to take $h_0=0$.
The offsets in~\eqref{eq:word-kick} only change the departure momentum.
In the next window the choice of $\omega_i$ cancels the horizontal translation by $d_i-d_{i+1}$ (\figref{shears}).

For the fixed product we may now choose bounded momentum boxes covering the assigned inputs and outputs of each reflection with a margin.

\subsection{Optical coordinates on the nominal mirror}\label{sec:coordinates}

We measure the displacement from $R_N$ along the exterior normal $\mathbf n$ of the fixed table $R$.
With $\nu$ as in~\eqref{eq:transit-mirror}, a profile $h$ in window $i$ gives the displacement
\begin{equation}\label{eq:word-mirror}
 \mathcal A_{i,N,\delta}h(s)
 =\frac{\sigma}{2\nu(s)}
 h\left(\frac{s-s_i}{\delta}\right)\mathbf n(s).
\end{equation}
In the common chart these displacements add up to the profile
$H(\bar x)=\sum_{i=0}^{L-1}h_i(\bar x-d_i)$, which vanishes near the edges of every enlarged interval and throughout the initial window.
The chosen direction is transverse to $R_N$ for large $N$, since $R_N\to R$ smoothly.

With the product, offsets and buffers fixed, we verify~\eqref{eq:optical-limit} as $N\to\infty$, uniformly for $0<\delta\le\delta_0$ small.
In the local coordinates the nominal mirror and the momentum origin are
\[
 r(x)=R_N(s_i+\delta x),\qquad
 C'(x)=\delta\left[p_N^0(s_i+\delta x)
                    +\varepsilon_N\delta c\,\omega_{i-1}\right].
\]
For either nominal unit ray $e_\pm(x,y)$ its scalar product with $r'(x)$ equals $C'(x)+\sigma y$.
The same arrival offset $\omega_{i-1}$ enters both primitives, as in the momentum change in \secref{optics}.
At $s_\xi=s_i+\delta\xi$ solve the signed propagation equations
\[
 \begin{aligned}
 r(X_\pm)+\sigma t_\pm e_\pm(X_\pm,y)
 &=r(\xi)+\frac{\sigma z}{2\nu(s_\xi)}\mathbf n(s_\xi),\\
 E_\pm&=t_\pm+[C(X_\pm)-C(\xi)]/\sigma .
 \end{aligned}
\]
Substitute $X_\pm=\xi+(\sigma/\delta)w_\pm$ and divide the first equation, after subtraction, by $\sigma$.
The quotient involving $r$ is
\[
 w_\pm\int_0^1 \partial_s R_N(s_\xi+t\sigma w_\pm)\,dt .
\]
The quotient involving $C$ has the same integral form with $C'/\delta$, so both expressions converge smoothly on bounded boxes without any remaining division by $\sigma$.
The limiting system for $w_\pm,t_\pm$ has columns $R_s$ and the corresponding ray on $\gamma$.
Their uniform transversality gives $X_\pm\to\xi$ by smooth implicit inversion.
Taking the scalar product with the limiting ray gives $E_\pm\to\mp z/2$, since its scalar product with the exterior normal is $\mp\nu$.
At zero displacement $X_\pm=\xi$ and $E_\pm=0$ exactly.
The exact differential is~\eqref{eq:optical-differential} with the point on the right of the line equation as $M(\xi,z)$.
After the substitution, $\sigma/\delta=\varepsilon_N\delta c$ and $C'/\delta$ both extend smoothly to $\delta=0$, treating $\varepsilon_N$ as an independent variable.
The nominal ray and $R_N$ do too.
At $\varepsilon_N=0$ we have $X_\pm=\xi$ and $E_\pm=\mp z/2$ for every $\delta$.
Thus the errors in~\eqref{eq:optical-limit} are $O_j(\varepsilon_N)$ in each fixed order.
The base shifts are $O_j(\varepsilon_N\delta)$.

The two inversions of \secref{optics} now give $K_h\to V_{h'}$ smoothly for each fixed smooth profile.
On the fixed initial box the inverse matrices stay uniformly bounded for small $C^2$ profiles and large $N$.
On that box the same inversions express the change by smooth functions of the inputs, $h(\xi)$ and $h'(\xi)$, with the incident base equation solved for $\xi$.
The identity at $h=0$ and the chain rule give
$\|K_h-\mathrm{id}\|_{C^r}\le C_r\|h\|_{C^{r+1}}$
for profiles small in $C^2$ and $C^{r+1}$.
The shifts vanish at zero height and slope, so each is a smooth linear combination of the height and slope.
The derivatives of the inverse base are bounded, and the slope term costs one extra derivative of the displacement.
The normal signs persist by transversality and convergence of the boundary tangents.
In particular equality of the transported potentials in~\eqref{eq:optical-join} imposes the physical reflection law.

\subsection{Composition and the order of the choices}

For each step first let $N\to\infty$ at fixed $\delta$.
The incoming ray changes by $V_{h_i'}$ in the limit, followed by the transit~\eqref{eq:transit}.
In its variables the departure momentum is
\[
 u=\delta c\big(y+f_i(x)+\omega_i\big).
\]
Now let $\delta\to0$.
Since the transit fixes $u=0$ with derivative~\eqref{eq:transit-shear}, the next coordinates satisfy
\begin{align*}
 x_{\rm next}
 &=\frac{t-s_{i+1}}{\delta}
   =x+d_i-d_{i+1}+\beta\big(y+f_i(x)+\omega_i\big)+O(\delta)\\
 &=x+\beta\big(y+f_i(x)\big)+O(\delta),\\
 y_{\rm next}
 &=\frac{u'}{\delta c}-\omega_i=y+f_i(x)+O(\delta).
\end{align*}
The errors hold in every fixed order by Taylor expansion with smooth remainder at $(s_*,0)$.
In particular no constant offset enlarges the prescribed limiting horizontal projections.
Write $\mathcal W$ for the fixed product~\eqref{eq:word}, and $F$ for the actual return with $h_0=0$.
For each $r$,
\begin{equation}\label{eq:word-error}
 \|F-\mathcal W\|_{C^r(\Delta^+)}
 \le C_{r,\mathcal W}\left(\delta+\frac{(N+1)\varepsilon_N}{\delta}\right).
\end{equation}
In the transit estimate the affine input changes have bounded derivatives, whereas the output is divided by $\delta$.
The limiting transit in window coordinates has bounded derivatives through order $r+1$ on the fixed boxes by the same Taylor formula.
It therefore propagates the reflection error $O_{r,\mathcal W}(\varepsilon_N)$ by a bounded factor.
Induction through the finitely many steps gives~\eqref{eq:word-error} for each prefix, once the parenthesis is small enough that all evaluations stay in the buffers.

Exterior differentiation of the signed-length formula shows that extending incoming rays to the nominal mirror preserves ray area.
After the reflection $K_{h_i}$ the outgoing ray follows the nominal excursion.
Only the endpoints shift, since all intermediate impacts miss $\overline U$ by Lemma~\ref{lem:transit}.
The shifts tend to zero, whereas the first and last chord lengths are bounded away from zero on the fixed boxes.
Strict convexity keeps the open chords inside the table, so these are actual collisions in the given collar.
Every impact over $U$ lies in its assigned window in $K$, leaving $\operatorname{int}J\setminus\overline V$ unchanged and unvisited.

Let $B_h$ denote the billiard map with the additional profile $h$ in window zero.
Define $i_h$ on $W$ by following the nominal incoming ray of~\eqref{eq:word-window} to the actual boundary.
This is a smooth embedding since the reverse identification uses the unique outward intersection with the nominal oval.
The disks $\Delta,\Delta^+,W$ are fixed throughout the approximation.
A uniform small $C^2$ bound on $h$ gives $K_h(\Delta)\subset\operatorname{int}\Delta^+$ by~\eqref{eq:optical-limit}, and $F(\Delta^+)\subset W$ with a margin.
Recording the terminal arrival before reflection gives, for $m=L\tau_N$,
\begin{equation}\label{eq:word-return}
 B_h^m i_h=i_h F K_h\quad\text{on }\Delta,\qquad
 i_h^*(ds\wedge dp)=\sigma\,dx\wedge dy .
\end{equation}
For $0<d<m$ the sets $B_h^d i_h(\Delta)$ and $i_h(W)$ are disjoint even in boundary projection.
The only intermediate impacts in $U$ occur at times $i\tau_N$, $1\le i<L$, in windows with disjoint closures.
The shifts of the feet in window coordinates tend to zero, so these impacts stay clear of the initial window.
Invertibility gives pairwise disjointness of the $B_h^d i_h(\Delta)$ for $0\le d<m$.
The rescaled returns preserve area and are exact by simple connectivity of the disk.

By~\eqref{eq:word-mirror} and the chain rule we have
\[
 \begin{aligned}
 \|\mathcal A_{0,N,\delta} h\|_{C^r}
   &\le C_r\varepsilon_N\delta^{2-r}\|h\|_{C^r},\\
 \|R^{\rm word}-R\|_{C^r}
   &\le C_{r,\mathcal W}\varepsilon_N(1+\delta^{2-r}).
 \end{aligned}
\]
Here $R^{\rm word}$ includes the preliminary change~\eqref{eq:transit-mirror} and all fixed profiles.
Each derivative on $h((s-s_i)/\delta)$ costs $1/\delta$, and $\mathbf n$ and $1/\nu$ have bounded derivatives on the fixed interval.
The estimates hold also in the original parameter by a fixed smooth change of variable.
For sufficiently large $N$ the boundary stays embedded with positive curvature.

For each $j$ we first approximate $G$ on $\Delta^+$ within $1/(2j)$ in order $j$, enlarging the initial interval to contain $[-j,j]$ in its interior before placing the offsets.
With this product fixed, $\delta=1/(N+1)$ makes both the right side of~\eqref{eq:word-error} and all fixed-order wall bounds tend to zero.
We can therefore take $N\ge j$ so that the error in~\eqref{eq:word-error} is below $1/(2j)$ in order $j$ and each prefix on $\Delta^+$ stays in its assigned intervals.

Increasing $N$ further puts every window in $K$ within $1/j$ of $s_*$ and the chart on $W$ within $1/j$ of $\gamma(s_*)$.
At the same time we can make $\varepsilon_N\delta c(1+|\omega_{L-1}|)$, the deformation and the operator norms through order $j$ smaller than $1/j$.
The same bound holds for the optical data errors through order $j$ in window zero, both on the required buffered boxes and on $|\xi|,|y|,|z|\le j$.
Letting $j$ increase proves the lemma.\qed
\section{The model map and its entropy}\label{sec:model}

In the model of Berger and Turaev~\cite{BT}, a punctured torus covers the region between four invariant circles twice.
The cover allows us to estimate the area of points with a given finite itinerary even for nearby maps preserving the four boundary components.

\Needspace{9\baselineskip}
\begin{lemma}[Entropy between four circles]\label{lem:model}
For every sufficiently large integer $k$ there is a smooth area-preserving diffeomorphism $M$ of the plane, equal to the identity off a compact set, with four invariant smooth circles.
Three bound disjoint holes inside the fourth.
On each circle the restriction has a source $P$ and a sink $Q$, both hyperbolic saddles in the plane, and two open arcs from $P$ to $Q$.
The circles have the geometry and crossing speeds of \secref{crossings}.

Let $N$ be a smooth area-preserving embedding sufficiently $C^2$ close to $M$ on a large closed disk.
Suppose $N$ maps each of four $C^2$-close circles onto itself.
Then the intervening region is invariant.
For normalized area there, and for its restriction normalized on any invariant measurable subset of positive area, the metric entropy of $N$ is at least $\log 16$.
\end{lemma}

\noindent\emph{Proof.}
Write $\Omega_M$ for the region between the model circles.
Throughout the section area is $dx\wedge dy$.

\subsection{Construction of the model}

On $\mathbb R^2/\mathbb Z^2$ take the matrix
\[
A=\begin{pmatrix}13&8\\8&5\end{pmatrix}.
\]
It commutes with negation and fixes all four half-lattice points modulo the lattice.
Divide by negation and replace each of the four special points by its circle of unoriented directions, using coordinates $(\theta\bmod\pi,r=|z|^2/2)$ in oriented orthonormal eigenframes.
Removing four small disks upstairs gives a surface of Euler characteristic $-4$ on which negation acts freely.
The orientable quotient has characteristic $-2$ and four boundary components, so it is a sphere with four open disks removed.
Area extends smoothly as $dr\wedge d\theta$.
At each boundary the map is exactly
\[
(\theta,r)\longmapsto (f(\theta),r/f'(\theta)),
 \qquad f(\theta)=\arg A e_\theta
\]
in the corresponding frame, by linearity and determinant one.
Taking determinants of the image vectors gives $f'(\theta)=|Ae_\theta|^{-2}$, so the map is the cotangent lift of the projective action.
On the circle the contracting eigenline is the source and the expanding one the sink, with normal multipliers reciprocal to the tangential ones.
Since $A$ is symmetric and positive definite, the one-parameter subgroup $\exp(s\log A)$ induces a projective flow whose cotangent lift has the displayed time-one map.
Measure $\theta$ from the expanding axis and denote the eigenvalues by $\mu_s<1<\mu_u$.
On either open arc the coordinate $t=\log|\tan\theta|/\log(\mu_s/\mu_u)$ runs from $-\infty$ to $+\infty$.
The lifted flow translates $t$ by $s$ and fixes the conjugate momentum $p=-r\,d\theta/dt$ wherever the chart applies.

Realize this surface as a planar region of the same area with three holes.
One may prescribe orientation-compatible smooth parametrizations on all four boundaries.
The boundary orientation for $dr\wedge d\theta$ at $r=0$ is $-\partial_\theta$.
The two components between the projective fixed points both run from the source to the sink in forward time.
We assign them to the two planar arcs in the order required by the boundary orientation, which is opposite on the outer and inner circles.
In each planar collar choose $\tilde\theta$ with the same orientation convention and integrate the area density along transverse fibers to obtain $\tilde r$ with area form $d\tilde r\wedge d\tilde\theta$.
On a smaller collar the parametrization $\tilde\theta=\psi(\theta)$ of \secref{crossings} extends by the cotangent lift $(\theta,r)\mapsto(\psi(\theta),r/\psi'(\theta))$.
It preserves area since $\tilde r\,d\tilde\theta=r\,d\theta$.
The classification of compact surfaces and the collar theorem give an orientation-preserving extension.
We interpolate increasing lifts with the identity only outside the smaller collars.

Let $\omega_0$ and $\omega_1$ be the original and pulled-back area forms.
They agree in the collars and have the same integral, so $\omega_1-\omega_0=d\beta$ for a compactly supported one-form $\beta$ in the interior.
To see this, split the difference into coordinate boxes with a partition of unity and move the integrals along a finite connected chain of overlapping boxes using unit-integral bumps on overlaps.
On each rectangle, subtract from the resulting zero-integral density the product of its $x$-integral and a unit-integral bump in $x$.
Integrate the remainder in $x$ and the product in $y$ to obtain compactly supported primitives.

Set $\omega_s=(1-s)\omega_0+s\omega_1$ and solve $\iota_{V_s}\omega_s=-\beta$.
The flow $\Phi_s$ fixes the collars and satisfies $\frac{d}{ds}\Phi_s^*\omega_s=\Phi_s^*(d\beta-d\beta)=0$.
Thus $\Phi_1^*\omega_1=\omega_0$.
Across each boundary extend the lifted flow by cutting off its Hamiltonian on the added side, keeping it unchanged near zero.
For $\iota_X\omega=dH$ the Hamiltonian there is $-r v(\theta)$ near zero, with $v$ generating the projective flow.
The radial factor for times in $[0,1]$ is uniformly bounded, so on a smaller collar the time-one maps agree smoothly.
This gives the global $M$.

\subsection{Persistence of positive entropy}
Let $N$ be the nearby embedding.
Map the reference circles to the new circles by a $C^2$-small change $C$ of the identity, using normal graphs and cutoffs.
Consider the map
\[
 G=C^{-1}NC M^{-1}
\]
near $\overline{\Omega_M}$.
It tends to the identity in $C^2$ and takes each reference boundary onto itself.
By compactness and injectivity the image under $N$ of the interior of each new circle is a bounded open set with that same circle as boundary.
The Jordan curve theorem therefore gives invariance of each closed disk.

Write $\mathcal L$ for the lattice in orthonormal eigen-coordinates, $\mathcal L_{1/2}=\tfrac12\mathcal L$, and $\pi:\R^2\setminus \mathcal L_{1/2}\to \Omega_M$ for the projection.
Use the maximum norm in these coordinates.
For $z\notin \mathcal L_{1/2}$ seek $e(z)$ satisfying
\[
 \pi(z+e(z))=G(\pi z),\qquad
 \|e(z)\|\le\min\{1/16,\operatorname{dist}(z,\mathcal L_{1/2})/8\}.
\]
For uniqueness, observe that either the difference or the sum of two candidate endpoints is a lattice vector.
In the first case the difference has norm at most $1/8$, so it vanishes since every nonzero lattice vector has maximum norm at least $1/\sqrt2$.
In the second case their midpoint belongs to $\mathcal L_{1/2}$, contrary to the distance bound.

Away from $\mathcal L_{1/2}$ the local inverses of $\pi$ give such vectors with $C^1$ norm tending to zero on compact sets.
Near $o\in \mathcal L_{1/2}$ we write $z=o+R e_\theta$ and $r=R^2/2$, so that in each angular chart $G$ takes the form
\[
 (\theta,r)\longmapsto(\theta+a(\theta,r),r(1+b(\theta,r))),
 \qquad \|a\|_{C^2}+\|b\|_{C^1}=o(1).
\]
Integration of the radial derivative from zero gives the bound on $b$, hence positivity of the new radial coordinate for $r>0$.
Choosing the nearby angle modulo $\pi$ gives the displacement
\[
 R\left(\sqrt{1+b}\,e_{\theta+a}-e_\theta\right).
\]
As the perturbed data approach the model, the displacement divided by $R$ tends uniformly to zero for $R>0$ in the collar.
Its Cartesian derivative does too, since the prefactor $R$ cancels the angular factor $1/R$ and $|Dr|=R$ in Euclidean coordinates.
Compactness of the angular circle and of a closed fundamental domain gives the required bounds everywhere.
Uniqueness identifies overlapping choices and makes $e$ periodic and odd.

Extend $e$ by zero on $\mathcal L_{1/2}$.
It is continuous and, by integrating along segments split at the finitely many exceptional points, has Lipschitz constant at most $1/40$ for sufficiently close data.
The map $z\mapsto z+e(z)$ is a homeomorphism since $z\mapsto w-e(z)$ is a contraction for every target $w$.
It follows that $C^{-1}NC$ on $\Omega_M$ has the lift
\[
 z\longmapsto Az+\psi(z),\qquad \psi(z)=e(Az).
\]
We equip $\Omega_N=C(\Omega_M)$ with normalized area $\nu$.
The map $Tz=Az+\psi(z)$ then covers $N$ via $\Pi=C\pi$, so $\Pi T=N\Pi$.
The lift $T$ takes $\mathcal L_{1/2}$ onto itself and $T(z+\ell)=T(z)+A\ell$ for $\ell\in\mathcal L$.
On the punctured torus give the two points in each fiber of $\Pi$ equal conditional weights.
This lifts $\nu$ to a probability with flat area density
\[
 \frac{|\det DC(\pi z)|}{2\area(\Omega_N)}\le K
\]
since $\pi$ locally preserves area.
The lift is invariant as $T$ maps each fiber bijectively to the next.

The expanding eigenvalue $\Lambda=9+4\sqrt5$ satisfies $\Lambda-1/2>16$.
The Lipschitz constant of $\psi$ is at most $\Lambda/40<1/2$ in the maximum norm and less than one in the Euclidean norm.
For any plane difference $(v_u,v_s)$ in the cone $|v_s|\le |v_u|$, the image difference satisfies
\[
 |v'_u|\ge(\Lambda-1/2)|v_u|\ge16|v_u|,\qquad
 |v'_s|\le(\Lambda^{-1}+1/2)|v_u|\le |v'_u|.
\]
The estimates hold even across punctures.
For differences initially parallel to the expanding axis, iteration and passage to the limit give
\begin{equation}\label{eq:cone}
 \|DT^n_z\|\ge 16^n\qquad(z\notin \mathcal L_{1/2},\ n\ge1).
\end{equation}

In the original lattice coordinates we partition the punctured torus by a finite grid of half-open squares of Euclidean diameter $\eta$, with $(\Lambda+2)\eta<1/2$.
Refining by the negative grid makes negation permute the atoms.
For a fixed itinerary of length $n$, lift its initial set to one copy of the initial cell and iterate under $T$ without changing lifts.
We claim that all pairwise distances stay at most $\eta$ at times $0,\ldots,n-1$.
If two points are within $\eta$, the difference of their images has length at most $(\Lambda+1)\eta$.
The next common cell provides a representative of this difference of length at most $\eta$.
The two representatives differ by a lattice vector of length at most $(\Lambda+2)\eta$, hence coincide.

Two points in a section of the lifted initial set parallel to the expanding axis are still within $\eta$ after $n-1$ iterates.
The cone estimate therefore bounds the diameter of each section by $\eta\,16^{1-n}$.
Since the projection on the contracting axis has diameter at most $\eta$, Fubini's theorem bounds the probability of the itinerary by $K\eta^2\,16^{1-n}$.

We pass to the quotient only after recording a block of $r\ge1$ consecutive iterates.
For a grid itinerary $w$ of length $r$, write $[w]$ for its cylinder on the punctured torus and $-w$ for the itinerary of opposite atoms.
Oddness of $T$ gives $[-w]=-[w]$, so $[w]\cup[-w]$ is a union of whole fibers of $\Pi$.
The images of these unions, one per pair, partition $\Omega_N$ and are Borel in every evenly covered neighborhood.
As each atom records an entire block up to one sign, a length-$n$ name for $N^r$ lifts to at most $2^n$ grid itineraries of length $rn$.
On any $N$-invariant set $E$ of positive measure, each such name has probability at most
\[
 \frac{2^n K\eta^2\,16^{1-rn}}{\nu(E)}
 \qquad\text{under }\nu_E=\nu(\,\cdot\mid E).
\]
The entropy of the names is at least the negative logarithm of this bound.
Dividing by $n$ and letting $n\to\infty$, we obtain by the iteration formula~\cite{KH}
\[
 r\,h_{\nu_E}(N)=h_{\nu_E}(N^r)\ge r\log 16-\log 2 .
\]
The loss per iterate is at most $(\log 2)/r$, which tends to zero as $r\to\infty$.
This proves the assertion, including $E=\Omega_N$.

\subsection{Geometry of the two crossings}\label{sec:crossings}

We adapt the two strips of Berger and Turaev~\cite[Definition~4.4]{BT} to a large integer speed ratio $k\ge4$.
Each circle is a rounded rectangle with horizontal top and bottom edges.
With $Q$ to the left of $P$ on top, denote the short arc between them by $a$ and the other arc by $b$.
We choose two disjoint vertical strips for each circle.

\begin{enumerate}
\item Between $Q$ and $P$, the strip $\Sigma_1$ meets $a$ on top and $b$ on the bottom.
\item To the right of $P$, the strip $\Sigma_2$ meets only $b$ on this circle, first on top and then on the bottom.
\end{enumerate}

Use strip coordinates $x,y$ related to the original plane coordinates by $X=c+\ell x,\ Y=y/\ell$, with $\ell<0$ in $\Sigma_1$ and $\ell>0$ in $\Sigma_2$.
Each strip has width 2 in these coordinates.
The top crossings of $\Sigma_1$ by $a$ and of $\Sigma_2$ by $b$ are the fast passages.
On each we set $x=t$ for $0\le t\le2$, choosing the time origin separately on each arc.
The second crossing of $\Sigma_2$ has
\[
x=2-(t-T)/k,\qquad T\le t\le T+2k
\]
for a sufficiently large integer $T$.
We extend the affine prescriptions at least to $[-2,5]$ on the fast piece and to $[T-10,T+2k+10]$ on the slow piece.
Increasing $T$ leaves as much time between the pieces as needed.
Across each saddle we use one smooth regular arclength parametrization in the angular variable on a neighborhood small enough to miss all prescribed pieces.
It remains to interpolate positive arclength speeds with prescribed integrals in the oriented angular variable.
On each gap we first use short endpoint intervals and a small positive middle speed, then add an interior bump to attain the required integral.

\begin{figure}[!htbp]
\centering
\begin{tikzpicture}[x=1cm,y=1cm, font=\small, text=mathInk]

  \begin{scope}[shift={(-3.55, 0)}]
    \fill[mathWash, rounded corners=7pt] (-2.55, -1.35) rectangle (2.68, 1.50);
    \fill[white, rounded corners=3.8pt] (-2.30,  0.56) rectangle (-1.52,  1.12);
    \fill[white, rounded corners=3.8pt] (-1.34, -0.22) rectangle (-0.56,  0.34);
    \fill[white, rounded corners=3.8pt] (-0.38, -1.00) rectangle ( 0.40, -0.44);

    \fill[mathStrip] (0.82, -1.55) rectangle (1.18, 1.72);
    \fill[mathStrip] (1.92, -1.55) rectangle (2.42, 1.72);

    \foreach \xp in {-1.82, -0.86, 0.10, 1.55} {
      \draw[mathInk!70, densely dotted, line width=0.50pt] ({\xp-0.07}, -1.55) -- ({\xp-0.07}, 1.72);
      \draw[mathInk!70, densely dotted, line width=0.50pt] ({\xp+0.07}, -1.55) -- ({\xp+0.07}, 1.72);
    }
    \draw[mathAccB, densely dashed, line width=0.62pt] (0.82, -1.55) -- (0.82, 1.72);
    \draw[mathAccB, densely dashed, line width=0.62pt] (1.18, -1.55) -- (1.18, 1.72);
    \draw[mathAccA, dash pattern=on 3.8pt off 1.8pt, line width=0.65pt] (1.92, -1.55) -- (1.92, 1.72);
    \draw[mathAccA, dash pattern=on 3.8pt off 1.8pt, line width=0.65pt] (2.42, -1.55) -- (2.42, 1.72);

    \draw[mathInk, line width=0.88pt, rounded corners=7pt] (-2.55, -1.35) rectangle (2.68, 1.50);
    \draw[mathInk, line width=0.82pt, rounded corners=3.8pt] (-2.30,  0.56) rectangle (-1.52,  1.12);
    \draw[mathInk, line width=0.82pt, rounded corners=3.8pt] (-1.34, -0.22) rectangle (-0.56,  0.34);
    \draw[mathInk, line width=0.82pt, rounded corners=3.8pt] (-0.38, -1.00) rectangle ( 0.40, -0.44);

    \foreach \xq/\xp/\yt in {-2.12/-1.82/1.12, -1.16/-0.86/0.34, -0.20/0.10/-0.44} {
      \fill[mathInk] (\xq, \yt) circle (1.2pt);
      \fill[mathInk] (\xp, \yt) circle (1.2pt);
      \draw[-{Stealth[length=3.5pt,width=2.5pt]}, mathInk, line width=0.62pt] (\xq, \yt) -- (\xq, {\yt+0.25});
      \draw[-{Stealth[length=3.5pt,width=2.5pt]}, mathInk, line width=0.62pt] (\xp, {\yt+0.25}) -- (\xp, {\yt+0.03});
    }

    \fill[mathInk] (0.56, 1.50) circle (1.25pt);
    \fill[mathInk] (1.55, 1.50) circle (1.25pt);
    \draw[-{Stealth[length=3.6pt,width=2.6pt]}, mathInk, line width=0.65pt] (0.56, 1.50) -- (0.56, 1.22);
    \draw[-{Stealth[length=3.6pt,width=2.6pt]}, mathInk, line width=0.65pt] (1.55, 1.22) -- (1.55, 1.46);

    \node[above] at (0.46, 1.72) {$Q_0$};
    \node[above, mathAccB] at (1.02, 1.72) {$\Sigma_1$};
    \node[above] at (1.55, 1.72) {$P_0$};
    \node[above, mathAccA] at (2.17, 1.72) {$\Sigma_2$};
    \node at (0.49, 0.12) {$\Omega_M$};

    \foreach \xa/\xb/\lbl in {-2.30/-1.52/I_1, -1.34/-0.56/I_2, -0.38/0.40/I_3} {
      \draw[mathInk!80, line width=0.55pt] (\xa, -1.78) -- (\xb, -1.78);
      \draw[mathInk!80, line width=0.55pt] (\xa, -1.71) -- (\xa, -1.85);
      \draw[mathInk!80, line width=0.55pt] (\xb, -1.71) -- (\xb, -1.85);
      \node[below] at ({0.5*(\xa+\xb)}, -1.80) {\footnotesize $\lbl$};
    }

    \node at (0.06, -2.42) {(a)};
  \end{scope}

  \begin{scope}[shift={(2.95, 0)}]
    \fill[mathStrip] (-1.28, -0.02) rectangle (-0.72, 1.72);
    \fill[mathStrip] ( 0.45, -0.02) rectangle ( 1.95, 1.72);

    \draw[mathAccB, densely dashed, line width=0.62pt] (-1.28, -0.02) -- (-1.28, 1.72);
    \draw[mathAccB, densely dashed, line width=0.62pt] (-0.72, -0.02) -- (-0.72, 1.72);

    \draw[mathInk!70, densely dotted, line width=0.50pt] (-0.17, -0.02) -- (-0.17, 1.72);
    \draw[mathInk!70, densely dotted, line width=0.50pt] (-0.03, -0.02) -- (-0.03, 1.72);

    \draw[mathAccA, dash pattern=on 3.8pt off 1.8pt, line width=0.65pt] (0.45, -0.02) -- (0.45, 1.72);
    \draw[mathAccA, dash pattern=on 3.8pt off 1.8pt, line width=0.65pt] (1.95, -0.02) -- (1.95, 1.72);

    \draw[mathInk, line width=0.88pt, rounded corners=7pt] (-2.10, 0.16) rectangle (2.42, 1.50);

    \fill[mathInk] (-1.62, 1.50) circle (1.25pt);
    \fill[mathInk] (-0.10, 1.50) circle (1.25pt);
    \draw[-{Stealth[length=3.3pt,width=2.3pt]}, mathInk, line width=0.62pt] (-1.85, 1.50) -- (-1.67, 1.50);
    \draw[-{Stealth[length=3.3pt,width=2.3pt]}, mathInk, line width=0.62pt] (-1.39, 1.50) -- (-1.57, 1.50);
    \draw[-{Stealth[length=3.5pt,width=2.5pt]}, mathInk, line width=0.62pt] (-1.62, 1.50) -- (-1.62, 1.23);

    \draw[-{Stealth[length=3.3pt,width=2.3pt]}, mathInk, line width=0.62pt] (-0.10, 1.50) -- (-0.32, 1.50);
    \draw[-{Stealth[length=3.3pt,width=2.3pt]}, mathInk, line width=0.62pt] (-0.10, 1.50) -- ( 0.12, 1.50);
    \draw[-{Stealth[length=3.5pt,width=2.5pt]}, mathInk, line width=0.62pt] (-0.10, 1.23) -- (-0.10, 1.46);

    \foreach \ix in {0, 1, 2} {
      \fill[mathAccA] ({0.45 + 0.75*\ix}, 1.50) circle (1.35pt);
    }
    \draw[-{Stealth[length=3.5pt,width=2.5pt]}, mathAccA, line width=0.65pt] (0.75, 1.28) -- (1.65, 1.28);
    \node[mathAccA] at (1.20, 1.04) {\scriptsize speed $1$};

    \foreach \ik in {0,1,...,10} {
      \fill[mathAccA] ({0.45 + 0.15*\ik}, 0.16) circle (1.15pt);
    }
    \draw[-{Stealth[length=3.5pt,width=2.5pt]}, mathAccA, line width=0.65pt] (1.65, 0.38) -- (0.75, 0.38);
    \node[mathAccA] at (1.20, 0.61) {\scriptsize speed $1/k$};

    \node[above] at (-1.68, 1.72) {$Q$};
    \node[above, mathAccB] at (-1.00, 1.72) {$\Sigma_1$};
    \node[above] at (-0.10, 1.72) {$P$};
    \node[above, mathAccA] at ( 1.20, 1.72) {$\Sigma_2$};
    \node at (-1.00, 1.22) {\footnotesize $a$};
    \node at (-1.86, 0.80) {\footnotesize $b$};

    \foreach \ix in {0, 1, 2} {
      \draw[mathMuted!60, densely dashed, line width=0.42pt] ({0.45 + 0.75*\ix}, 0.10) -- ({0.45 + 0.75*\ix}, -1.78);
    }

    \draw[-{Stealth[length=3.6pt,width=2.5pt]}, mathInk!85, line width=0.52pt] (0.20, -1.78) -- (2.30, -1.78) node[right] {\footnotesize $x$};
    \draw[-{Stealth[length=3.6pt,width=2.5pt]}, mathInk!85, line width=0.52pt] (0.45, -1.88) -- (0.45, -0.34);
    \foreach \ix/\xlbl in {0/0, 1/1, 2/2} {
      \draw[mathInk!85, line width=0.50pt] ({0.45 + 0.75*\ix}, -1.74) -- ({0.45 + 0.75*\ix}, -1.82)
        node[below] {\footnotesize $\xlbl$};
    }

    \def\potU{-1.36 + 0.13*\x + 0.04*sin(\x*90)}
    \def\potV{-1.019546799878 + 0.28*cos((\x-0.15)*150)}
    \def\leftWeight{exp(-0.25/(\x-1.25))}
    \def\rightWeight{exp(-0.25/(1.75-\x))}
    \def\cutoff{\leftWeight/(\leftWeight+\rightWeight)}
    \draw[mathMuted, densely dashed, line width=0.62pt, domain=-0.12:2.18, samples=55]
      plot ({0.45 + 0.75*\x}, {\potU});
    \draw[mathAccA, dash pattern=on 2.6pt off 1.8pt, line width=0.68pt, domain=-0.12:2.18, samples=65]
      plot ({0.45 + 0.75*\x}, {\potV});
    \draw[mathAccB, line width=1.08pt]
      plot[domain=-0.12:1.25,samples=30] ({0.45 + 0.75*\x}, {\potU})
      -- plot[domain=1.26:1.74,samples=49]
        ({0.45 + 0.75*\x}, {(\potU) + \cutoff*((\potV)-(\potU))})
      -- plot[domain=1.75:2.18,samples=20] ({0.45 + 0.75*\x}, {\potV});

    \node[left, mathInk!80]   at (0.28, -1.40) {\footnotesize $U$};
    \node[right, mathAccA]    at (2.10, -0.74) {\footnotesize $V$};
    \node[left, mathAccB]     at (0.30, -0.96) {\footnotesize $W = U + \chi(V - U)$};

    \node at (0.16, -2.42) {(b)};
  \end{scope}

\end{tikzpicture}
\caption{(a) The holes in $\Omega_M$ have disjoint projections $I_1,I_2,I_3$.
The outer saddles are $P_0,Q_0$.
Dotted lines mark the strips used to adjust saddle actions.
(b) Successive dots on $b$ in $\Sigma_2$ are one time unit apart.
The strips are enlarged and $k=5$ for illustration.
The lower graph illustrates the joining of the potentials $U,V$ normalized by $V(1)=U(1)$.}
\label{fig:two-speeds}
\end{figure}
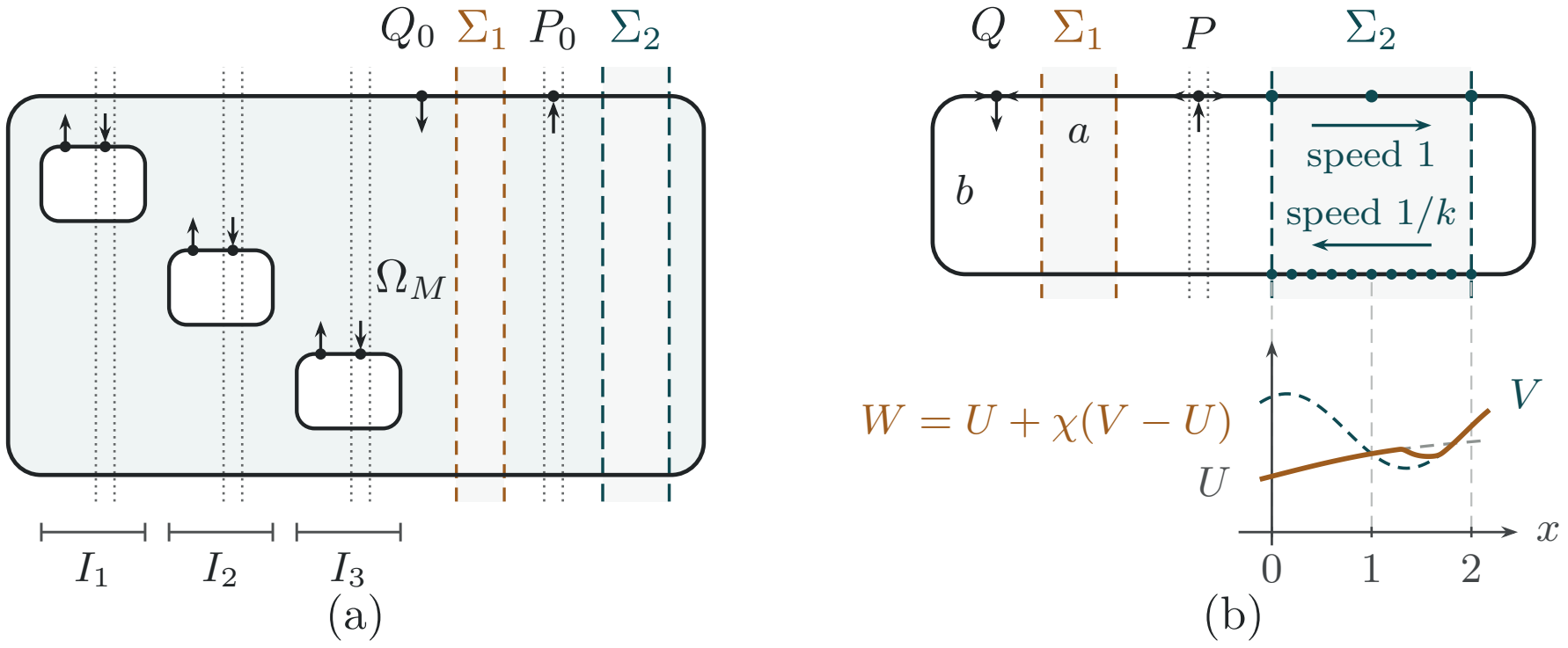

On the horizontal pieces we choose the fibers of the area collar to be vertical.
With $p=-r\,d\theta/dt$ we have $dt\wedge dp=dr\wedge d\theta$.
In the area coordinates of a strip this gives $y=y_0+p/x'(t)$ at a horizontal piece of height $y_0$.
Thus $M$ acts by translation on the fast pieces, while on the slow piece the horizontal position is affine in time with slope $-1/k$.
In particular iterates between the pieces act by the corresponding affine base maps and their cotangent lifts, up to constant vertical offsets.
Widths and buffers can be taken as small as needed in physical coordinates.
The two speeds in \figref{two-speeds} enter the derivative estimate in \secref{restoration}.

We place the three inner rectangles in the left half with disjoint horizontal projections, keeping both strips and both saddles of the outer rectangle well inside the right half.
To adjust the saddle actions, we reserve a narrow vertical strip about the abscissa of each $P$, disjoint from the designated strips and all other saddle abscissae.
A common dilation gives the prescribed area.

The analytic approximation requires this speed separation even for visits by different circles.
In each strip we designate the fast passage as principal and give every other passage speed $1/k$ in absolute value in the same horizontal units, also on slightly larger intervals.
These slower visits include the bottom passage through $\Sigma_1$ and both outer passages over each inner strip.
We take the strips narrow enough that their extended horizontal projections are pairwise disjoint and avoid bends and saddle abscissae.
The prescribed pieces are then disjoint on each boundary, so the same interpolation of speeds applies, increasing $T$ if necessary.
The number of passages is independent of $k$.
These choices allow corrections first on the inner circles and last on the outer circle.
Later corrections miss the earlier circles with a positive margin. This proves Lemma~\ref{lem:model}.\qed
\section{Restoration of the connecting arcs}\label{sec:restoration}

The entropy bound in \secref{model} requires four invariant circles.
We now show how to recover them by changing a single reflection, even when two parts of the same circle meet the same strip.
The two speeds in \figref{two-speeds} determine the derivative estimates below.

\Needspace{10\baselineskip}
\begin{proposition}[Smooth optical restoration]\label{prop:restoration}
Fix the model $M$ of \secref{model} with $k$ sufficiently large.
Let $F_j$ be smooth exact area-preserving embeddings on a sufficiently large disk, converging to $M$ in $C^\infty$.
Suppose the input reflections $K_{j,h}$ of \secref{optics} satisfy~\eqref{eq:optical-limit} with smooth convergence.
We use a smaller concentric disk containing the model region and all the graph charts in its interior.
For small profiles the reflections map this disk inside the original disk.
For all sufficiently large $j$ there are smooth profiles $h_j(x)$ tending to zero in $C^\infty$ such that
\[
 F_j K_{j,h_j}
\]
maps each of four smooth circles onto itself.
Each circle consists of two connections and their endpoints.
The circles are normal graphs over the model circles with graph functions tending to zero in $C^\infty$.
\end{proposition}

\noindent\emph{Proof.} We suppress $j$ and work on one circle at a time.
For the twelve successive corrections, insert finitely many nested disks between the two given disks and restrict to the next smaller one after each correction.
Each selected reflection tends to the identity and hence sends the smaller disk into the preceding one.
For trial profiles the same inclusion follows from a sufficiently small $C^2$ bound.
Choose the working disk to contain the support of $M$ and all the required reference orbit segments in its interior.
On the boundary of this disk the nearby embeddings are close to the identity.
Its image therefore has winding number one around fixed neighborhoods of the compact segments, where the local inverses exist and converge smoothly.
After matching the saddle actions, we restore the short arc in a single passage.
For the long arc, a trial displacement at the slow crossing determines the displacement needed at the fast crossing.
The same mirror must realize both, so we seek a fixed point of this assignment.

\subsection{Matching the two saddle actions}

With $\alpha=y\,dx$, write $dS_G=G^*\alpha-\alpha$ for the action of a map $G$, defined up to an additive constant.
On an invariant arc joining the continued saddles, a primitive of $\alpha$ changes under $G$ by $S_G$ plus a constant.
Evaluating at the two fixed endpoints yields the necessary condition $S_G(P)=S_G(Q)$.
For $M$ we may take a primitive separately on each arc, so the condition holds.
To equalize the two actions, choose a profile $h=c\eta$, where $\eta=1$ near the abscissa of $P$ and is supported in the strip marked by dotted lines in \figref{two-speeds}.

For $G_c=F K_{c\eta}$ we have $S_{G_c}=S_F\circ K_{c\eta}+S_{K_{c\eta}}$.
After normalizing $S_F$ and $S_M$ at the same interior point, integration along segments gives $S_F\to S_M$ smoothly.
Near $P$ and $Q$, respectively, the optical equations give
\[
 (K_{c\eta},S_{K_{c\eta}})\ \longrightarrow\ (\mathrm{id},c),\quad
 (\mathrm{id},0)
\]
smoothly also in $c$ on a fixed small interval, since the slope vanishes there and the action difference in~\eqref{eq:optical-limit} tends to the height.
We seek a solution of the five scalar equations
\[
 G_c(p)-p=0,\qquad G_c(q)-q=0,\qquad S_{G_c}(p)-S_{G_c}(q)=0 .
\]
The limiting system vanishes at $(P,Q,0)$, where the Jacobian is block lower triangular with diagonal blocks $DM(P)-I,DM(Q)-I,1$.
Hyperbolicity and the implicit function theorem give a solution converging to $(P,Q,0)$.
We absorb this adjustment into $F$, since the later changes for this circle have zero displacement and action near both saddles.

We continue the saddle branches in fixed local charts.
The slope of a line in the eigenframe, or its reciprocal, and the corresponding cotangent variable put $M$ in the form $(x,y)\mapsto(\rho x,y/\rho)$ at $Q$ and its inverse at $P$, with $0<\rho<1$.
Using the forward map at $P$ and its inverse at $Q$ makes the limiting expanding direction tangent to the model circle at both ends.
In an eigenbasis centered at the continued saddle and tending to the coordinate basis, the smaller eigenvalue stays bounded away from one and the nonlinear part tends smoothly to zero on a fixed neighborhood.
Lemma~\ref{lem:axis} gives local unstable and stable arcs converging smoothly to the corresponding model arcs.
At each saddle we use both sides of the same parametrization, which the later changes in the two crossing strips leave undisturbed near the saddle.

We describe both arcs in the time coordinate of \secref{model}.
On a compact part of either open arc write the plane primitive as
\[
 \alpha=p\,dt+dA
\]
in the time and cotangent coordinates $(t,p)$.
Such an $A$ exists on a thin rectangular neighborhood of the part in question.
We use one primitive on a connected rectangle covering all visits on this compact part.
On a horizontal piece at height $y_0$ we have
$x=x(t)$, $y=y_0+p/x'(t)$ and may take $A=y_0x$ up to a constant.
At each height the momentum correction of \secref{optics} adds $y_0(X_- - X_+)$ to the optical action, exactly subtracting $A\circ K_h-A$.
The horizontal momentum relative to $y_0$ is $p$ on the fast piece and $-kp$ on the slow piece.

In time coordinates we normalize the action of $F$ by subtracting both the common saddle value and $A\circ F-A$.
We denote this action by $S$ and add it along successive steps.
For the reference map the time translation preserves $p\,dt$, so $S$ is constant near the zero section.
Since $A$ is a primitive of $\alpha$ along the arc, integration from the source gives $S=0$ there.
For nearby data, a potential $B$ on either continued branch changes by
\begin{equation}\label{eq:branch-action}
 B(F_1 z)=B(z_1)+S(z),\qquad F_2 z=B'(F_1 z),\qquad
 z=(z_1,B'(z_1)),
\end{equation}
where the branch is a graph and both points are on this continuation.
The constant in the first equality follows by integration from the corresponding saddle, using equality of the saddle actions.
The integration uses the plane primitive before changing coordinates.
These formulas also apply when different graphs describe the source and target, with the potential transported by the first equality.

All branch continuations below are over compact time intervals with open margins.
A fixed number of inverse iterates carries a slightly longer reference segment of the unstable branch into the interior of its local arc at $P$.
Continue the local graph by the same number of forward steps and invert its time projection.
This gives smooth convergence to the zero section on the chosen interval.
For the stable branch reverse time and use $Q$.

\subsection{The short arc and the equation at a fast crossing}\label{sec:short-arc}

In the coordinates of either strip put $I_0=[1/8,15/8]$.
We seek a profile supported in $I_0$.
The fast crossing has $x=t$.
Fix a smooth nondecreasing function $\chi$ equal to zero up to $5/4$ and one from $7/4$ on, independently of $k$.
For arc $a$ in $\Sigma_1$ take the unstable potential $U$ from $P$ and the stable potential $V$ from $Q$ on $[-1,4]$.
Normalize them by $V(1)=U(1)$ with $U(1)=0$, and put
\[
 W=U+\chi(V-U),\qquad Z(s)=(s,W'(s)).
\]
Both potentials tend smoothly to zero.

Given a fast contact of parameter $\xi\in[0,2]$, seek the height $z$ and the incoming and outgoing momenta $p_-,p_+$ relative to the height of this horizontal piece.
Write
\[
 u=X_-(\xi,p_-,z),\qquad v_+=X_+(\xi,p_+,z),\qquad
 q=(v_+,p_+),\qquad w=F_1 q.
\]
To send $Z(u)$ to $Z(w)$ by the reflection followed by $F$, solve
\begin{equation}\label{eq:fast}
 \begin{aligned}
 p_-&=W'(u),\qquad F_2 q=W'(w),\\
 W(u)+E_-&=W(w)-S(q)+E_+ .
 \end{aligned}
\end{equation}
The last line equates two potentials at the displaced point.
At the model $u=v_+=\xi$, $w=\xi+1$, $F_2 q=p_+$ and $E_--E_+=z$.
The equations reduce to $p_-=p_+=z=0$ with identity Jacobian.
They therefore have a smooth solution tending to zero in every fixed order.

For either crossing write
\[
 a_\pm=y_\pm X_{\pm,\xi}+E_{\pm,\xi},\qquad
 c_\pm=y_\pm X_{\pm,z}+E_{\pm,z}
\]
in the relative horizontal momenta $y_\pm$, which equal $p_\pm$ at the fast crossing.
The first line of~\eqref{eq:fast} and exactness give
$dW(u)=p_-\,du$ and $d(W(w)-S(q))=p_+\,dv_+$.
Differentiating the last line of~\eqref{eq:fast} and using~\eqref{eq:optical-limit} yields
\begin{equation}\label{eq:required-slope}
 (c_--c_+)\,dz=(a_+-a_-)\,d\xi .
\end{equation}
Here $c_--c_+\to1$.
This is precisely the reflection law for the graph of $z$.
The derivation applies to any smooth $W$ and any smooth solution of~\eqref{eq:fast}.

For $0\le\xi\le3/16$, both $\xi$ and the ordinary image of the unstable graph have times below $5/4$.
For $29/16\le\xi\le2$ the corresponding times on the stable graph exceed $7/4$.
In either range $z=0$, $p_-=p_+=W'(\xi)$ solve~\eqref{eq:fast} by~\eqref{eq:branch-action}.
Uniqueness gives a smooth extension by zero with support in the interior of $I_0$.

Use this height as the profile $h$.
For $G=F K_h$ we now have $GZ(u(\xi))=Z(w(\xi))$.
The two base maps are increasing, with $u(0)=0$, $u(2)=2$ and $w(\xi)=\xi+1+o(1)$.
Join the unstable arc up to time zero, the graph of $W'$ up to time two, and the stable arc from there to $Q$.
In the model both tails miss $I_0$ by at least $1/8$ in the strip coordinate.
The separation persists by smooth convergence, including in the saddle charts.
The tails agree with the joined graph near the cuts.
The images of the three pieces are the successive subarcs from $P$ to $Z(w(0))$, from there to $Z(w(2))$, and finally to $Q$.
This proves invariance of the short arc.
The profile also acts on the lower part of $b$.
For the rest of the construction on this circle, replace $F$ by $G$ and normalize its action at the saddles as before.
The next strip $\Sigma_2$ misses the restored arc $a$.

\subsection{Independent values at the slow crossing}

On arc $b$ the mirror used at the fast crossing is encountered again before the orbit reaches $Q$.
We will prescribe temporary values and slopes there, solve the fast equations, then require the two prescriptions to agree.
Use the unstable potential $U$ on $[-1,4]$ in the fast chart of $\Sigma_2$.
For the stable potential $V_{\rm end}$ use the same interval with time origin shifted to $T+2k+4$, just beyond the slow crossing.
Normalize both potentials to tend smoothly to zero.
The incoming tail up to time zero and the stable tail beyond the slow crossing miss the new support.

Start at $(s,p)$ on the fast piece, $-1\le s\le4$, with $p$ small.
Omit the new reflection throughout the fast passage.
Take $T-4$ ordinary steps and then $N=2k+8$ steps, ending in the chart of $V_{\rm end}$.
The last $N$ steps each include a slow reflection at the input.
The reference abscissae there are
\[
 \zeta_i^*(s)=2-(s+i-4)/k,\qquad 0\le i<N .
\]
By the time margins in \secref{model} this list includes every possible slow visit to $I_0$.
At the first step of the list the abscissa is at least $2$, and at the last it is at most $-2/k$.
All other parts of the trajectory except the fast passage stay clear of $I_0$ with a margin.

For now we allow independent values $\alpha_i,\gamma_i$ of the height and slope at each visit and collect them in $\beta=(\alpha_i,\gamma_i)_{i<N}$.
Given the incoming base $x$ and momentum $y_-$ in the horizontal chart, we find the mirror parameter $\xi$ and outgoing momentum $y_+$ from
\begin{equation}\label{eq:slow-reflection}
 X_-(\xi,y_-,\alpha_i)=x,\qquad
 a_-+\gamma_i c_-=a_++\gamma_i c_+ .
\end{equation}
Before applying $F$ to the new state $(X_+,y_+)$ we record $E_--E_+$, which for independent samples is simply a scalar assigned to the step.
At the limiting solution $\xi=x$, $y_+=y_-+\gamma_i$, the Jacobian in the two unknowns is invertible.
The recorded value is then $\alpha_i$ and the momentum increment in time coordinates is $-\gamma_i/k$.

Requiring the last state to lie on the graph of $V_{\rm end}'$ determines the starting momentum by a scalar equation, which at the reference data reads $p-\sum_i\gamma_i/k=0$.
The implicit function theorem thus gives three functions
\[
 Y(s,\beta),\qquad p(s,\beta),\qquad v(s,\beta).
\]
Here $Y$ lists the $N$ actual mirror parameters and $p$ is the starting momentum.
To obtain $v$ we subtract from $V_{\rm end}$ at the last base all recorded values and all normalized ordinary actions, including those of the initial $T-4$ steps.
These functions converge smoothly, on a common box about $\beta=0$, to
\begin{equation}\label{eq:slow-limit}
 Y^*(s,\beta)=(\zeta_i^*(s))_{i<N},\qquad
 p^*(s,\beta)=k^{-1}\sum_i\gamma_i,\qquad
 v^*(s,\beta)=-\sum_i\alpha_i .
\end{equation}
Here and below $k,T$ are fixed before taking limits.
All implicit solutions are the branches close to the displayed reference solutions.
One box works by compactness and local uniqueness, shrinking the box before taking the data close.
The limits hold in every fixed order by implicit differentiation.

To see how the height and slope must be related at a reflection, we differentiate the recorded value.
At the $i$th slow contact, substituting~\eqref{eq:slow-reflection} into
$dE_\pm=a_\pm\,dY_i+c_\pm\,d\alpha_i-y_\pm\,dX_\pm$ from~\eqref{eq:optical-limit} gives
\[
 d(E_--E_+)=y_+\,dX_+-y_-\,dX_-+(c_{-,i}-c_{+,i})(d\alpha_i-\gamma_i\,dY_i).
\]
In time coordinates the first two terms are the difference of the outgoing and incoming forms $p\,dt$.
Adding the differentials of the ordinary actions cancels the intermediate forms and leaves $dV_{\rm end}$ at the terminal point, so
\[
 dv=p\,ds-\sum_i (c_{-,i}-c_{+,i})(d\alpha_i-\gamma_i\,dY_i).
\]
When $\alpha_i=h(Y_i)$ and $\gamma_i=h'(Y_i)$ for a single fixed profile $h$, the identities $d\alpha_i=\gamma_i\,dY_i$ cancel every term in the sum.
We then have $dv=p\,ds$.

\subsection{Solving at the fast crossing}

We normalize the stable potential with a separate list $\beta^0$ at time $1$ and interpolate between the two potentials as follows.
\[
\begin{aligned}
 V(s,\beta)&=v(s,\beta)-v(1,\beta^0)+U(1),\\
 W(s,\beta)&=(1-\chi(s))U(s)+\chi(s)V(s,\beta),\\
 \mathcal P(s,\beta)&=(1-\chi(s))U'(s)+\chi(s)p(s,\beta)+\chi'(s)(V(s,\beta)-U(s)).
\end{aligned}
\]
We suppress $\beta^0$ in this notation.
Along compatible paths for both lists we have $dW=\mathcal P\,ds$, since the time of the normalizing list is constant.

At a fast mirror parameter $\xi\in[0,2]$ use three lists $\mathbf b=(\beta^-,\beta^+,\beta^0)$.
Use $u,v_+,q,w$ and the three unknowns of~\eqref{eq:fast}.
We now solve its finite-dimensional version
\begin{equation}\label{eq:fast-lists}
\begin{aligned}
 p_-&=\mathcal P(u,\beta^-),\qquad F_2 q=\mathcal P(w,\beta^+),\\
 W(u,\beta^-)+E_-&=W(w,\beta^+)-S(q)+E_+ .
\end{aligned}
\end{equation}
In the limit $u=v_+=\xi$, $w=\xi+1$, and these equations prescribe the two momenta and $z$ separately.
Thus they have a common smooth solution for small independent lists.
Record the displacement, the slope required by reflection, and all slow mirror parameters as
\[
 A_j=z,\quad B_j=\frac{a_+-a_-}{c_--c_+},\quad
 R_j=\big(Y(u,\beta^-),Y(w,\beta^+),Y(1,\beta^0)\big).
\]
These are functions of $(\xi,\mathbf b)$, with the data index restored.
The denominator tends to one.
With a star denoting the reference functions we have
\[
\begin{aligned}
 A_*&=W^*(\xi+1,\beta^+)-W^*(\xi,\beta^-),\\
 B_*&=\mathcal P^*(\xi+1,\beta^+)-\mathcal P^*(\xi,\beta^-),\\
 R_*&=(Y^*(\xi),Y^*(\xi+1),Y^*(1)).
\end{aligned}
\]
Here $W^*,\mathcal P^*$ use \eqref{eq:slow-limit} and $U=0$.
In particular $R_*$ is independent of $\mathbf b$.
All sequence norms in these finite products are maximum norms.

For a smooth trial profile $h$ supported in $I_0$, require each listed height and slope to be its actual values.
Writing $h(\mathbf y)$ for componentwise evaluation, solve
\[
 \mathbf y=R_j(\xi,\mathbf b),\qquad
 \mathbf b=(h(\mathbf y),h'(\mathbf y))
\]
with entries ordered in the three lists.
For $\|h\|_2\le r$ with $r$ small the right side is defined for every $\mathbf y$.
It is a contraction since $\partial_{\mathbf b}R_j\to0$ uniformly.
Thus the solution is unique and depends smoothly on $\xi$ by the finite-dimensional implicit function theorem.
The corresponding equations for one list at any $s\in[-1,4]$ also have a unique solution, since $\partial_\beta Y\to0$.
Consequently the three lists use the same functions of $s$, evaluated at $u,w,1$.
Coincident parameters therefore give identical heights and slopes, including coincidences between different lists.
Write $V(s)$ for the resulting normalized stable potential.
Its derivative is the selected $p(s)$ by the path identity above.
Thus, as in \figref{two-speeds}(b),
\[
 V(1)=U(1),\qquad W=U+\chi(V-U).
\]

With these compatible samples,~\eqref{eq:fast-lists} becomes~\eqref{eq:fast}.
By~\eqref{eq:required-slope} the derivative of $A_j(\xi,\mathbf b(\xi))$ is exactly $B_j(\xi,\mathbf b(\xi))$.
Thus the first derivative of the new displacement depends only on sampled values of $h$ and $h'$.

\subsection{Support of the new profile}

We prove the support assertion for every trial $h$ in this ball.
Write $n_0=T-4$ and $L=n_0+N=T+2k+4$.
A one-list path has states $Z_m=(t_m,p_m)$ before reflection, with $Z_0=(s,V'(s))$.
It follows $F$ at the first $n_0$ steps, omitting every fast use of the trial profile, and $F K_h$ at the next $N$ steps.
The sampled heights and slopes are those of $h$ at the actual slow contacts.
By the normalization at $1$,
\[
 V(s)=V_{\rm end}(t_L-L)-\sum_{m=0}^{L-1}\sigma_m+C_h,\qquad
 C_h=U(1)-v(1,\beta^0).
\]
Here $\sigma_m$ equals $S(Z_m)$ on an ordinary step and the optical action plus $S(K_h Z_m)$ on a reflected step.
The normalizing list is evaluated at the fixed time $1$ and hence $C_h$ is independent of $s$.

We detail the uniform margins for this comparison.
With $k,T$ and the time interval fixed, use a chart with a buffer around $[-3/2,L+11/2]\times[-4d,4d]$ for sufficiently small $d>0$.
This is possible since $|d\theta/dt|$ has a positive minimum on each such compact interval of the open arc.
On the reference orbit pieces the time-one map is translation, also at nearby momenta for which the step stays in this collar.
For $|p_0|\le d$ and independent lists bounded by $r$, intermediate reference momenta differ from $p_0$ by at most $Nr/k$.
The limiting shooting residual is $p_0-\sum_i\gamma_i/k$.
At the fast equations the three limiting unknowns in absolute value are bounded by
\[
 (4N+2N\|\chi'\|_\infty+N/k)r
\]
by~\eqref{eq:slow-limit}.
Take $r$ so small that these bounds on increments and solved values are below $d/8$.
At each slow contact use the local solution of~\eqref{eq:slow-reflection} near $(x,y_-+\gamma_i)$.
These solutions are uniform on compact boxes, which can include all relative horizontal momenta up to $3kd$ in modulus.
After these eliminations the cube estimates concern only the scalar shooting equation in $p_0$ and the fast equations in $(p_-,p_+,z)$.
Their limiting residuals in this order are the unknowns minus the prescribed values above.
Their Jacobians in the unknowns are the identity.
For large $j$ the maps obtained by subtracting the residuals from the unknowns contract the closed cubes of radius $d$ into those of radius $d/4$.
This gives uniqueness on those cubes.
All estimates are uniform by smooth convergence on the fixed boxes.
In particular $|p_1|<d/2$ and $t_m=s+m+o(1)$ uniformly for the sampled paths, also if we append one ordinary step.
Here the limiting time coordinates are independent of the samples.

For $0\le s\le2$ let $s'=t_1$ and append $Z_{L+1}=F Z_L$.
The two horizontal bases at indices $n_0$ and $L$ are
\[
 2+(4-s)/k+o(1),\qquad -(s+4)/k+o(1),
\]
respectively.
Both miss $I_0$ with a margin, so the corresponding reflection and primitive are exactly the identity and zero.
In the path starting at $Z_1$ the ordinary steps have old indices $1,\ldots,n_0$ and the slow inputs have old indices $n_0+1,\ldots,L$.
Thus the old first pair is dropped and a zero pair is added at the end.
All common states and actions agree.
Both terminal bases $t_L-L,t_{L+1}-L$ are inside $[-1,4]$ since their limits are $s,s+1$.
The last step stays on the terminal stable graph, so
\[
 V_{\rm end}(t_{L+1}-L)-V_{\rm end}(t_L-L)=S(Z_L).
\]
The shifted path solves the shooting and sampling equations at $s'$ inside the uniqueness boxes.
Uniqueness first for the fixed list and then for the sampling contraction identifies it with the path defining $V(s')$.
The shift removes $S(Z_0)$ from the action sum and adds $S(Z_L)$, which cancels the change in $V_{\rm end}$.
It follows that
\begin{equation}\label{eq:shifted}
 F_2 Z_0=V'(s'),\qquad V(s')-V(s)=S(Z_0).
\end{equation}

For $\xi\in[0,3/16]$, both $\xi$ and $F_1(\xi,U'(\xi))$ are below $5/4$ for large $j$.
For $\xi\in[29/16,2]$, both $\xi$ and $F_1(\xi,V'(\xi))$ are above $7/4$.
On these pieces $W$ equals $U$ or $V$, respectively.
Set $z=0$, $p_-=p_+=W'(\xi)$ and use the one-list solutions at $\xi$, its ordinary image base and $1$.
They solve~\eqref{eq:fast-lists} and the sampling equations by~\eqref{eq:optical-limit}, \eqref{eq:branch-action} and~\eqref{eq:shifted}.
Uniqueness for fixed lists and then for the sample contraction identifies these with the computed values.
Consequently
\[
 \mathcal T_j h(\xi)=A_j(\xi,\mathbf b(\xi))\quad(0\le\xi\le2)
\]
extends smoothly by zero, with support in $[3/16,29/16]\Subset I_0$.
Its derivative on the strip is $B_j(\xi,\mathbf b(\xi))$.

\subsection{Bounds in all orders}\label{sec:all-orders}

At the reference data the one-list sum is
\[
 \Sigma_h(s)=\sum_{\ell\in\mathbb Z} h\big(2-(s+\ell-4)/k\big).
\]
All terms with $\ell\notin[0,N-1]$ vanish on the time interval used.
This sum is one-periodic, and $\chi(\xi+1)-\chi(\xi)$ is supported in $[1/4,7/4]$.
Thus the reference update is exactly
\begin{equation}\label{eq:profile-limit}
 \mathcal L h(\xi)=(\chi(\xi+1)-\chi(\xi))\big(\Sigma_h(1)-\Sigma_h(\xi)\big).
\end{equation}
The constant $\Sigma_h(1)$ removes the part of the sum that can grow with $k$.
At most $2k+2$ terms contribute at once, so
$\|\Sigma_h''\|_\infty\le(2k+2)k^{-2}\|h''\|_\infty$.
The same bound holds for $\Sigma_h'$ by its zero mean, and then for $\Sigma_h-\Sigma_h(1)$ by integration over one period.
For $C_\chi=\|\chi(\cdot+1)-\chi\|_2$ the product rule gives
\[
 \|\mathcal L h\|_2\le 4C_\chi(2k+2)k^{-2}\|h\|_2 .
\]
Take $k\ge64$, $k>64 C_\chi$, so the coefficient is below $1/4$.

We next control every higher derivative on the same small $C^2$ ball.
Write $\mathbf c=h''(\mathbf y)$ and let $H(\mathbf b,\mathbf c)$ send a vector $e$ to
$(h'(\mathbf y)e,\mathbf c e)$, with componentwise products.
Only the slope slots of $\mathbf b$ are used here.
Differentiation gives
\[
\begin{aligned}
 \mathbf y'&=E_j=(I-\partial_{\mathbf b}R_j\,H)^{-1}\partial_\xi R_j,\\
 (\mathcal T_j h)''&=Q_{j,2}=\partial_\xi B_j+
              \partial_{\mathbf b} B_j\,H E_j .
\end{aligned}
\]
Both $E_j,Q_{j,2}$ are smooth functions of $(\xi,\mathbf b,\mathbf c)$ on a common compact box, converging in all orders there.
In the limit $E_*=R_*'$ has norm at most $1/k$ and is independent of the lists.
Only the slope slots in $\partial_{\mathbf b} B_*$ contribute to the derivative in $\mathbf c$.
Their operator norm is at most $2N/k$ by \eqref{eq:slow-limit}, since only the two terms $\chi p^*$ use these slots.
Hence $\|\partial_{\mathbf c}Q_{*,2}\|\le 2N/k^2$.
For a fixed $r>0$ small enough and all sufficiently large $j$ we have, throughout the box,
\[
 \|E_j\|\le1/2,\qquad \|\partial_{\mathbf c}Q_{j,2}\|\le1/2 .
\]

To isolate the highest derivative, write $q_a=h^{(a)}(\mathbf y)$, so $\mathbf b=(q_0,q_1)$ and $\mathbf c=q_2$.
For $m\ge2$ we define
\[
 Q_{j,m+1}=\partial_\xi Q_{j,m}
   +\sum_{a=0}^m\partial_{q_a}Q_{j,m}[E_j q_{a+1}]
\]
in independent variables $(\xi,q_0,\ldots,q_{m+1})$, with componentwise products.
Evaluating at the samples gives $(\mathcal T_jh)^{(m)}=Q_{j,m}$ because $q_a'=E_j q_{a+1}$.
The factor $E_j$ depends only on $\xi,q_0,q_1,q_2$, so the only occurrence of $q_{m+1}$ is in the last summand.
Consequently
\begin{equation}\label{eq:highest-derivative}
 \|\partial_{q_{m+1}}Q_{j,m+1}\|
 \le\tfrac12\|\partial_{q_m}Q_{j,m}\|\le 2^{-m}
\end{equation}
by induction from $\|\partial_{q_2}Q_{j,2}\|\le1/2$.

\subsection{One smooth fixed point}

Set $M_0=M_1=M_2=r$.
For each $m\ge3$ choose $M_m>0$ so that
\[
 |Q_{j,m}(\xi,q_0,\ldots,q_{m-1},0)|\le M_m/2
 \qquad(\|q_a\|\le M_a,\ a<m).
\]
For these bounds on functions of independent variables, the same lower bound on $j$ works in every order.
The recursion preserves smooth convergence on the initial box times any bounded closed boxes for the higher variables.
For $\|q_m\|\le M_m$, integration along the segment from zero to $q_m$ adds at most $M_m/4$ by~\eqref{eq:highest-derivative}.

Let $\mathcal C$ consist of the smooth profiles supported in $I_0$ with
$\|h^{(m)}\|_\infty\le M_m$ for every $m\ge0$.
This convex set contains zero and is compact in every finite $C^m$ norm.
In fact, each successive bound gives equicontinuity at the preceding order, so Arzel\`a--Ascoli and diagonal extraction give a limit satisfying all the bounds.

The point to check for continuity is that the sampling positions themselves depend on the profile.
When the profiles converge in $C^2$ and the data converge smoothly, the uniform contraction for $\mathbf y$ gives uniform convergence of these positions.
The bound $M_3$ makes all the second derivatives Lipschitz with the same constant, so the sampled values $q_0,q_1,q_2$ also converge uniformly.
The formulas for $A_j,B_j,Q_{j,2}$ now give joint $C^2$ continuity up to the reference data.
By compactness of $\mathcal C$ and~\eqref{eq:profile-limit},
\[
 \epsilon_j=\sup_{h\in\mathcal C}\|\mathcal T_j h-\mathcal L h\|_2\longrightarrow0 .
\]
For large $j$ we have $\|\mathcal T_jh\|_2\le r/4+\epsilon_j\le r$, so the support and higher derivative bounds make $\mathcal T_j$ a continuous self-map of $\mathcal C$ in $C^2$.
As in the corrigendum to~\cite{BT}, we apply Schauder's theorem in the Banach space of $C^2$ functions supported in $I_0$ to obtain a fixed point $h_j$.
Since $3\|h_j\|_2/4\le\epsilon_j$, compactness in every order yields smooth convergence to zero.

\subsection{From the fixed point to an invariant arc}

Since $h_j\to0$ smoothly, the sampling residual
$\mathbf y-Y(s,(h_j(\mathbf y),h_j'(\mathbf y)))$
converges smoothly to $\mathbf y-Y^*(s)$ on compact boxes.
Its limiting derivative in $\mathbf y$ is the identity.
Implicit differentiation for one and three lists gives $U,V,W\to0$ and $(u,v_+,w)\to(\xi,\xi,\xi+1)$ smoothly.

Set $G=F K_{h_j}$.
The fixed point identity and its derivative impose specular reflection at every fast contact by~\eqref{eq:slow-reflection} and the definition of $B_j$.
Consequently~\eqref{eq:fast-lists} gives, with $Z(s)=(s,W'(s))$,
\[
 G Z(u(\xi))=Z(w(\xi)).
\]
Both base maps increase by smooth convergence.
On the end pieces $u=\xi$, so $u$ covers $[0,2]$, with $0<w(0)<5/4$ and $2<w(2)<7/2$.

Up to time zero the unstable arc from $P$ misses the support of $h_j$, so $G=F$ there.
Its image follows the unstable graph up to $w(0)$ and agrees with the join since $W=U$ through $5/4$.

Let $\Gamma$ be the stable subarc from the terminal graph at time $L+3/2$ to $Q$.
The terminal buffer, separation on the compact middle part and the choice of saddle neighborhoods keep $\Gamma$ off the new support.
Hence $G=F$ on $\Gamma$ and $G(\Gamma)\subset \Gamma$.
The $L$ inverse steps persist on neighborhoods of the reference subarcs by convergence to the model.
Thus $\Gamma_0=G^{-L}\Gamma$ is a stable arc ending at $Q$, close to the reference arc starting at time $3/2$, with $G(\Gamma_0)\subset \Gamma_0$.

For $31/16\le s\le7/2$ the first $n_0$ inputs of the one-list path defining $V$ have reference times between $31/16$ and $T-3/2$, after the fast support and before the slow one.
Since all later inputs already use $G$, the whole path is a $G$-trajectory.
Its terminal time $L+s+o(1)$ exceeds $L+3/2$, so its last state belongs to $\Gamma$.
It follows that $Z(s)=(s,V'(s))\in \Gamma_0$ throughout this interval, giving an open overlap at time two.

Join the unstable arc up to $Z(0)$, the graph through $Z(2)$ and the subarc of $\Gamma_0$ from $Z(2)$ to $Q$.
Their respective images are
\[
 [P,Z(w(0))],\qquad Z([w(0),w(2)]),\qquad [Z(w(2)),Q],
\]
where brackets denote oriented subarcs.
The last equality uses injectivity, $G(\Gamma_0)\subset \Gamma_0$ and the fixed endpoint.
The three images cover the joined arc exactly.

\subsection{Completion of the four circles}
Restore $a$ before $b$ on each circle and the three inner circles before the outer one.
Every later correction misses the already restored arcs with a margin.
After each correction the maps still converge smoothly to $M$.
In the original window coordinate $x_o=c_i+\ell_i x$ on strip $i$, all twelve profiles, including those for the saddle actions, combine to give
\[
 h_j(x_o)=\sum_i h_{i,j}((x_o-c_i)/\ell_i).
\]
These affine changes preserve height units for either sign of $\ell_i$ (\secref{optics}).
The supports are separated and each horizontal shift is too small to reach another support.
Thus the composition of the reflections equals $K_{j,h_j}$ on our disk, with $h_j\to0$ smoothly.

At each saddle the two arcs lie on the same local stable or unstable curve.
Their intersections with fixed nearby cuts converge to points on opposite sides of the saddle.
The local curves and their finitely many continuations converge smoothly.
Thus normal projection from the resulting abstract circle to its reference circle is a local diffeomorphism and, by compactness, a finite covering.
At a fast crossing the graph meets a short normal fiber just once, while the remaining compact part stays clear of it.
The covering therefore has one sheet, so each circle is embedded and converges smoothly as a normal graph.
Disjoint tubular neighborhoods preserve the nesting.
Local uniqueness at the saddles and compact separation elsewhere exclude further fixed points, so both arcs run from source to sink.
This proves Proposition~\ref{prop:restoration}.\qed
\section{Positive entropy near grazing}\label{sec:assembly}

\noindent\emph{Proof of Theorem~\ref{thm:main}.}
We first reduce both theorems to tables of positive curvature.
With the origin inside $D$, let $\gamma_D$ be its Minkowski functional.
Every supporting line has the origin strictly on its inner side, so radial lines meet $\partial D$ transversely and $\gamma_D$ is smooth away from zero.
For $\epsilon>0$ the level curve
\[
 \gamma_D(x)+\epsilon |x|^2=1
\]
has positive curvature since the radial derivative is positive and convexity of $\gamma_D$ bounds the Hessian below by $2\epsilon\,\mathrm{Id}$.
The point on this level in the direction of $x\in\partial D$ is $tx$, where $t$ is the positive solution of $t+\epsilon |x|^2t^2=1$.
As $\epsilon\downarrow0$ these factors converge smoothly to one, giving a positively curved table in the prescribed neighborhood.
When a support arc is prescribed we start with $D$ itself.

\subsection{One smooth return}
Fix an open boundary arc $I$, a collar $0<\varphi<\eta<\pi$ and an arbitrary lower bound on the return time $m$.
In a fixed boundary parameter the given neighborhood contains a relative $C^r$ ball for some finite $r\ge2$.
We apply Proposition~\ref{prop:band} at this order with a mark in a relatively compact subarc of $I$.
For sufficiently large $q$ the construction lies in the collar and leaves room in the ball for further perturbations.
We now fix $q$ for the rest of this return.

Inside the interval $J$ of Proposition~\ref{prop:band} choose an open interval $V\Subset\operatorname{int}J$ containing the mark, leaving a gap for the next return.
In the model $M$ of Lemma~\ref{lem:model}, the speed ratio $k$ must be large enough for Proposition~\ref{prop:restoration} and, for the analytic approximation, Lemma~\ref{lem:inverse}.
Choose concentric closed disks $\Delta_0\Subset\operatorname{int}\Delta$ centered at zero.
The smaller disk contains in its interior the support of $M$, the four closed disks bounded by its invariant circles and the graph charts used for restoration.
With $G=M$ on $\Delta$ and $s_*$ at the mark, Lemma~\ref{lem:words} gives exact rescaled returns $F_j\to M$ in $C^\infty$ on $\Delta$.
The initial reflection $K_{j,h}$ is still free.
For large $j$ its window covers a fixed horizontal interval containing all the correction strips in its interior.
Proposition~\ref{prop:restoration} gives smooth profiles $h_j\to0$ for which
\[
 \widehat F_j=F_j K_{j,h_j}
\]
preserves four smooth circles approaching the model circles.
The estimate of \secref{coordinates} gives $K_{j,h_j}\to\mathrm{id}$ in $C^2$ on $\Delta_0$ since $h_j\to0$ in $C^3$.
Thus $\widehat F_j$ is defined on $\Delta_0$ and converges there to $M$ in $C^2$.
By~\eqref{eq:word-mirror} the entire physical deformation after the choice of $q$ is supported in $V$ and tends to zero in every fixed derivative order.
We fix $j$ large enough to meet both the size and the return time requirements.

Write $\widehat K$ for the closed disk bounded by the outer circle, and $\widehat\Omega$ for the open region between the four circles.
By Lemma~\ref{lem:model}, $\widehat K$ and $\widehat\Omega$ are invariant and the entropy bound holds on $\widehat\Omega$.

Let $i=i_{h_j}$ be the chart in~\eqref{eq:word-return} and put $K'=i(\widehat K)$, $\Omega=i(\widehat\Omega)$.
With $B$ the actual collision map, that identity gives
\[
 B^m(K')=K',\qquad B^m(\Omega)=\Omega,\qquad
 B^a(K')\cap B^b(K')=\varnothing\quad(0\le a<b<m).
\]
All these compact levels lie inside the given collar.
The return time $m$ is the first one even on the boundary of the disk.
In any positive boundary parameter the unsigned form satisfies
$|ds\wedge dp|=|R_s|\sin\varphi\,ds\,d\varphi$.
Consequently
\[
 \mu_{\widetilde D}(\Omega)
   =\frac{\sigma\,\area(\widehat\Omega)}{2|\partial\widetilde D|}>0 ,
\]
and the chart identifies normalized collision area on $\Omega$ with normalized planar area on $\widehat\Omega$.

\subsection{From the return to the collision map}
Set $S=\bigcup_{a=0}^{m-1}B^a\Omega$ and write $\mu$ for Liouville probability on the perturbed table.
This is an open $B$-invariant set of probability $m\mu(\Omega)>0$.
On the $m$ equal-mass levels, $B^m$ is a disjoint union of conjugate copies of the return.
Thus the iteration formula and affinity of entropy~\cite{KH} give
\begin{equation}\label{eq:entropy-transfer}
 \begin{aligned}
 m\,h_{\mu_S}(B)&=h_{\mu_S}(B^m)
      =h_{\mu_\Omega}(B^m)\ge \log 16,\\
 h_\mu(B)&\ge \mu(S)\,h_{\mu_S}(B)\ge\mu(\Omega)\log 16>0 .
 \end{aligned}
\end{equation}

To estimate the Lyapunov exponent we follow one lift of the entire orbit.
In the notation of \secref{model}, take $N=\widehat F_j$ and $\Omega_N=\widehat\Omega$.
Then $i\circ\Pi$ is a twofold covering of $\Omega$ which intertwines the punctured torus map $\widetilde H$ induced by $T$ with $H=B^m|_\Omega$.
The derivative $L_z$ of a local inverse at $z$ is defined up to sign, so for either lift $\tilde z$ of $z$,
\[
 L_{H^n z}DH_z^n=\pm D\widetilde H_{\tilde z}^n L_z .
\]
By~\eqref{eq:cone}, $\|D\widetilde H_{\tilde z}^n\|\ge 16^n$ in the maximum norm of the eigen-coordinates.
The norms of $L_z$ and $L_z^{-1}$ are bounded on each compact subset of $\Omega$.
Applying Poincar\'e recurrence to a compact exhaustion, we find for $\mu_\Omega$-almost every $z$ a compact set containing $z$ and infinitely many $H^n z$.
Along these returns,
\[
 \|DH_z^n\|\ \ge\ \frac{16^n}{\|L_{H^nz}\|\,\|L_z^{-1}\|}\ \ge\ c(z)16^n .
\]
Since $H$ and $H^{-1}$ have bounded derivatives on $\overline\Omega$, Oseledets' theorem gives the almost everywhere limit of $n^{-1}\log\|DH_z^n\|$.
The subsequence bound makes this limit at least $\log 16$.
On the finitely many compact levels the intermediate iterates and their inverses have bounded derivatives, so for $0\le a<m$ and $\mu_\Omega$-almost every $z$,
\[
 \lambda_{\max}(B,B^a z)=\frac1m\lambda_{\max}(H,z)\ge\frac{\log 16}{m}.
\]
Together with~\eqref{eq:entropy-transfer} this proves~\eqref{eq:main}.

\subsection{Repeating the construction closer to grazing}
Keep a common boundary parameter throughout, starting with an embedding $R_0$.
Choose an open arc $I_0\Subset I$, and fix $r\ge2$ and $\epsilon>0$ so that the closed $C^r$ ball of radius $\epsilon$ about $R_0$ lies in the given neighborhood and retains positive curvature and embeddedness.

At stage $n\ge0$ assume that $R_n$ agrees with $R_0$ on a nonempty open arc $I_n$ whose closure misses all previous compact levels in boundary projection.
We construct the next return in the interior of a nondegenerate closed subarc $H_n\Subset I_n$, taking $m_{n+1}$ larger than every previous return time.
The collar width is less than $1/(n+1)$ and, for $n>0$, less than the positive minimum of $\varphi$ on the previous compact levels.
We require
\begin{equation}\label{eq:repeat-cost}
 \|R_{n+1}-R_n\|_{C^{r+n}}<
 \frac{\epsilon}{n+1}-\frac{\epsilon}{n+2}.
\end{equation}

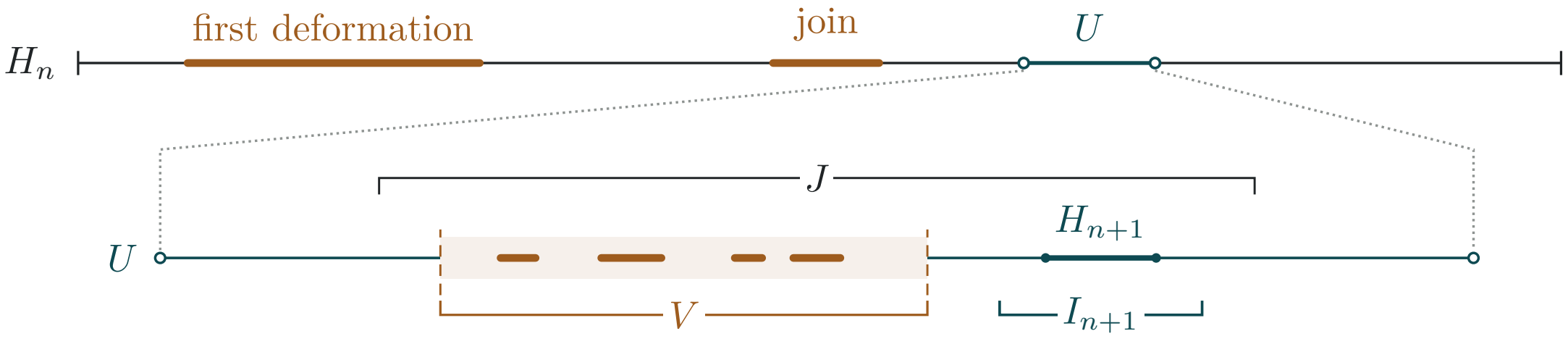
\begin{figure}[!htbp]
\centering
\begin{tikzpicture}[x=1cm,y=1cm,font=\small,text=mathInk]
  \draw[mathInk,line width=.63pt] (0,2.07) -- (13.55,2.07);
  \foreach \x in {0,13.55} \draw[mathInk,line width=.61pt] (\x,1.96) -- (\x,2.18);
  \node[left] at (-.06,2.07) {$H_n$};
  \draw[mathAccB,line width=2pt,line cap=round] (1.00,2.07) -- (3.67,2.07)
              (6.35,2.07) -- (7.32,2.07);
  \node[above=2pt,mathAccB] at (2.33,2.07) {first deformation};
  \node[above=2pt,mathAccB] at (6.84,2.07) {join};
  \draw[mathAccA,line width=1pt] (8.64,2.07) -- (9.84,2.07);
  \foreach \x in {8.64,9.84} \draw[mathAccA,fill=white,line width=.7pt] (\x,2.07) circle (1.3pt);
  \node[above=2pt,mathAccA] at (9.24,2.07) {$U$};
  \draw[mathMuted,densely dotted,line width=.64pt] (8.64,2.00) -- (.75,1.28) -- (.75,.36) (9.84,2.00) -- (12.75,1.28) -- (12.75,.36);
  \draw[mathAccA,line width=.68pt] (.75,.29) -- (12.75,.29);
  \foreach \x in {.75,12.75} \draw[mathAccA,line width=.65pt,fill=white] (\x,.29) circle(1.3pt);
  \node[left,mathAccA] at (.68,.29) {$U$};
  \draw[mathInk,line width=.55pt] (2.75,.87) -- (2.75,1.02) -- (10.75,1.02) -- (10.75,.87);
  \node[fill=white,inner sep=1pt] at (6.75,1.02) {$J$};
  \fill[mathAccB!9] (3.31,.10) rectangle (7.76,.48);
  \foreach \x in {3.31,7.76} \draw[mathAccB,densely dashed,line width=.55pt] (\x,-.05) -- (\x,.55);
  \foreach \x/\w in {3.86/.32,4.78/.55,6.00/.25,6.535/.43}
     \draw[mathAccB,line width=2pt,line cap=round] (\x,.29) -- ++(\w,0);
  \draw[mathAccB,line width=.61pt] (3.31,-.10) -- (3.31,-.23) -- (7.76,-.23) -- (7.76,-.10);
  \node[fill=white,inner sep=1.4pt,text=mathAccB] at (5.54,-.23) {$V$};
  \draw[mathAccA,line width=.69pt] (8.42,-.10) -- (8.42,-.23) -- (10.27,-.23) -- (10.27,-.10);
  \node[fill=white,inner sep=1.3pt,text=mathAccA] at (9.345,-.23) {$I_{n+1}$};
  \draw[mathAccA,line width=1.4pt] (8.84,.29) -- (9.85,.29);
  \foreach \x in {8.84,9.85} \fill[mathAccA] (\x,.29) circle(1.24pt);
  \node[above=.6pt,mathAccA] at (9.34,.29) {$H_{n+1}$};
\end{tikzpicture}
\caption{Successive supports in a common boundary parameter.
The first two displacements leave $U$ unchanged.
In the enlargement of $U$, every impact in $J$ of the compact levels at stage $n$ lies in a window in $V$.
All subsequent displacements are supported in $H_{n+1}$.}
\label{fig:intervals}
\end{figure}

For the first two displacements use Proposition~\ref{prop:band} in order $r+n$.
Since $R_n$ is fixed at this stage, the chain rule bounds the cost of converting arclength estimates to the common parameter.
Once $q$ is fixed the subsequent displacements tend smoothly to zero.

The first two displacements vanish near $\overline U$.
On $V\Subset\operatorname{int}J$ both~\eqref{eq:transit-mirror} and~\eqref{eq:word-mirror} use the normal of the table of Proposition~\ref{prop:band}, which there equals the normal of $R_0$.
Thus $R_{n+1}-R_n$ is normal to $R_0$ on its entire support.
Choose a nonempty open arc $I_{n+1}\Subset\operatorname{int}J\setminus\overline V$.
The boundary still agrees with $R_0$ there.
Lemma~\ref{lem:words} excludes the projections of the new compact levels from $\overline I_{n+1}$ (\figref{intervals}).
All earlier compact levels are unchanged, since the deformation misses their impacts and strict convexity keeps every open chord inside the table.
This completes the induction.

The bounds in~\eqref{eq:repeat-cost} are summable in each fixed derivative order from some index onward.
They give a smooth limit $R_\infty$ in the given ball, with normal displacement from $R_0$ supported in $H_0$.
After stage $n$ every change is supported in $H_{n+1}\Subset I_{n+1}$.
Thus $R_\infty$ agrees with $R_{n+1}$ on a neighborhood of the projected impacts of the compact levels at stage $n$.
Their return maps persist exactly, and normalization on a level cancels the change in perimeter.
By the choice of collar widths, the open invariant regions $S_{n+1}$ have pairwise disjoint closures and $\sup_{S_{n+1}}\varphi\to0$.
Applying~\eqref{eq:entropy-transfer} and the derivative argument at each stage proves~\eqref{eq:main} for every one of these regions.\qed
\section{Chord equations for the analytic approximation}\label{sec:analytic}

Consider one smooth return from \secref{assembly}.
Its periodic saddles persist under a small analytic approximation of the boundary, but their stable and unstable branches may separate.
Each of the eight connections requires the two branches to agree along an entire arc, and a change at one boundary point affects every path through it.
We therefore vary the collision states along all eight arcs together with a single radius function for the table.
With momenta among the unknowns, each equation involves just one chord and the values and first derivatives of the radius at its endpoints.

\begin{proposition}[Analytic approximation of a smooth return]\label{prop:analytic}
Fix the table and common branch of Proposition~\ref{prop:band}.
Take the model of Lemma~\ref{lem:model} with $k$ sufficiently large.
For every sufficiently late member of the sequence of smooth realizations in \secref{assembly}, the following holds.
Let $m$ be its return time.
For every integer $J\ge0$ there are positively curved real analytic tables arbitrarily close to that realization in real $C^J$.
Their $m$-step returns preserve four circles arbitrarily close in $C^2$ to the smooth ones.
The periodic saddle orbits and their linearizations in polar collision coordinates are unchanged.
The compact return levels remain disjoint and in the prescribed collar, and the return satisfies the entropy estimate of Lemma~\ref{lem:model}.
\end{proposition}

Linearizing the chord equations gives one periodic obstruction on each arc.
In \secref{inverse} we cancel all eight obstructions by one radial displacement, after which the paths can be corrected with a quadratic error (\secref{iteration}).
The constants in this last step may depend on the chosen smooth table, in particular on $m$ and the minimum angle of incidence along the return.

\subsection{The connecting arcs in collision coordinates}

With an interior point as origin, write the smooth table in polar coordinates,
\[
 e(\theta)=(\cos\theta,\sin\theta),\qquad
 R_*(\theta)=r_*(\theta)e(\theta),\qquad
 \theta\in\R/(2\pi\mathbb Z).
\]
Since $e(\theta)\cdot\mathbf n_*(\theta)>0$ for the exterior unit normal $\mathbf n_*$, polar angle is a regular parameter.
On every table we use $p=v\cdot\partial_\theta R$ for the momentum of a unit ray $v$, so that the area form is $d\theta\wedge dp$.

On each of the eight open connecting arcs, indexed by $a$, we choose a time parameter $t\in\R$ in which the return acts by translation by one.
The successive collision states are
\[
 z^*_{ai}(t)=(\theta^*_{ai}(t),p^*_{ai}(t)),\qquad
 0\le i<m,\qquad z^*_{am}(t)=z^*_{a0}(t+1).
\]
We start in the reserved window and lift the angle on each of the first $m$ paths independently to the real line.
The terminal path uses the shifted zeroth lift.
Since the chord lengths are periodic in both angles, on each connected visit to a chart we may translate a lift by a multiple of $2\pi$.
The limits $Z_{ai}^-$ and $Z_{ai}^+$ at the two ends form two periodic collision lists of length $m$.

Under normal projection to the model circle the restored circle map is $C^1$ close to the model restriction.
The two fixed points are simple, and off their neighborhoods the model displacement is bounded away from zero.
Thus on each side of the two fixed points the dynamics advances strictly from the source to the sink.
On a compact interval of model time containing all prescribed passages and their buffers, Proposition~\ref{prop:restoration} gives the actual return in the form $f(t)=t+1+o_{C^2}(1)$ as the realization approaches the model.
To parametrize a fundamental segment we interpolate on $[0,1]$ with a smooth cutoff between $t$ near 0 and $f(t-1)$ near 1.
For a sufficiently close realization the derivative stays positive, and the two endpoint formulas allow smooth continuation along the full arc by the return.
For fixed $k$ this requires only finitely many iterates on each compact interval, giving $C^2$ convergence there to the model parametrization.
Both end neighborhoods avoid the working strips, and the compact pieces outside the buffers stay a positive distance from the working intervals.
Within the buffers transversality preserves the number and order of the visits.

Suppress $a$ when dealing with one arc.
The multipliers $\exp(\tau_-)>1$ and $\exp(-\tau_+)<1$ along the arc at its two ends determine the weight
\[
 w(t)=
 \begin{cases}
 \exp(\tau_- t),&t\le0,\\
 \exp(-\tau_+t),&t\ge0.
 \end{cases}
\]
For complex $t$ use $w(\Re t)$.
A real translation of size at most one changes the weight by a bounded factor.
On the corresponding half-lines we have, for each fixed $j\ge1$,
\begin{equation}\label{an:weights}
 |z_i^*(t)-Z_i^\pm|\le Cw(t),\qquad
 |(z_i^*)'(t)|\ge c w(t),\qquad
 |(z_i^*)^{(j)}(t)|\le C_jw(t).
\end{equation}
For example, in a smooth local coordinate of the stable branch the contracting map is $\phi(x)=\lambda x+O(x^2)$ with $0<\lambda<1$.
Starting in a compact fundamental interval sufficiently far along the branch, the iterates $x_n$ decay geometrically.
The products of $\phi'(x_n)/\lambda$ and of $\phi(x_n)/(\lambda x_n)$ are bounded above and away from zero, since each factor is $1+O(|x_n|)$.
This gives the estimates through first order.
Upon differentiating the recurrence to higher order, the terms beyond the linear one contain at least two lower order derivatives.
Induction and summation of the resulting geometric bounds give~\eqref{an:weights} at the stable end, and the same argument applies to the inverse return at the other end.
The intervening collisions are diffeomorphisms on compact sets away from grazing, so the estimates extend to each $i$.

The two periodic lists at the ends of an arc have equal total lengths.
To see this, let $\ell_i^*(t)$ be the length of chord $i$ and put $H(t)=p_0^*(t)(\theta_0^*)'(t)$.
The endpoint formula telescopes to
\[
 \frac{d}{dt}\sum_{i=0}^{m-1}\ell_i^*(t)=H(t+1)-H(t).
\]
Since $H$ is integrable by~\eqref{an:weights}, the right side integrates to zero over the real line.

\subsection{Relative speeds at a common impact}\label{sec:speeds}
Each arc has a designated strip with a fast passage through it, called its principal passage.
In the model the horizontal coordinate on this strip equals $t$ on $[-2,5]$.
The working interval lies inside $(0,2)$.
Every other passage through this working interval, including a visit by a different circle, has horizontal speed $\pm1/k$ in the model.
We use fixed buffers in the normalized coordinate.
There are twenty secondary passages in all, three for each of the six inner strips and one for each of the two outer strips.
An inner strip meets its own circle once more and the outer circle twice, whereas an outer strip meets only the outer circle.
The principal intervals have disjoint projections in the window and avoid the abscissae of all saddles.
Lemma~\ref{lem:words} excludes every intermediate collision $0<i<m$ from the reserved window with a margin.

Write $Q_a^*(t)=\theta^*_{a0}(t)$ on the principal passage.
For a secondary passage on arc $b$ put
\[
 u(t)=(Q_a^*)^{-1}(\theta^*_{b0}(t)).
\]
The coefficient of a radial displacement in the sum of the two adjacent lengths is
\[
 A^*_{a0}(t)=e(\theta^*_{a0}(t))\cdot(v_{\rm in}-v_{\rm out})
 =2(v_{\rm in}\cdot\mathbf n_*)(e(\theta^*_{a0}(t))\cdot\mathbf n_*),
\]
where the directions and normal are taken at that collision.
It is positive on the working interval.
At the common impact the relative weight of the secondary passage is $\gamma(t)=A^*_{b0}(t)/A^*_{a0}(u(t))$.
For fixed $k$ and arbitrarily small $\zeta>0$, take the smooth realization sufficiently close that, on all buffered secondary passages,
\begin{equation}\label{an:speeds}
 (2k)^{-1}<|u'|<2/k,\qquad |\gamma|<2,\qquad
 |u''|+|\gamma'|+|\gamma''|<\zeta .
\end{equation}
To verify the bounds on $u$, we compare the two visits in the same scaled window, where the change to polar angle cancels.
By \secref{coordinates} the incoming nominal abscissa $x$ and the actual abscissa $\xi$ satisfy
\[
 x=\xi+(\sigma/\delta)w_-,\qquad \sigma/\delta=\varepsilon_N\delta c
\]
in the notation of~\eqref{eq:word-window}.
The divided line equations of \secref{coordinates} bound $w_-$ with two derivatives on fixed boxes for each product and sufficiently large $N$.
In window zero the bounds along the diagonal sequence follow from the same equations, since $\varepsilon_N\delta c\,\omega_{L-1}\to0$ by the placement of the windows.
The profiles tend to zero smoothly by Proposition~\ref{prop:restoration}.
The actual abscissa is therefore arbitrarily close to the nominal one in $C^2$.
More explicitly, let $\xi_a,\xi_b$ be the actual abscissae in the common scaled window.
Then $\xi_a(u(t))=\xi_b(t)$.
For fixed $k$ their derivatives approach $\ell_a$ and $\pm\ell_a/k$, respectively, for a fixed nonzero signed strip scale $\ell_a$, and their second derivatives approach zero.
Differentiating this equality twice gives the bounds on $u$ without dividing an error by the shrinking physical width.
For $\gamma$ the common factor $e\cdot\mathbf n_*$ cancels, leaving the ratio of the incident normal components.
Once the band in Lemma~\ref{lem:words} is fixed, the angle of incidence stays away from grazing on the compact window box.
By~\eqref{eq:word-window} the incident momentum on the nominal mirror is $p_N^0(s)+\varepsilon_N\delta c(y+\omega_{L-1})$, where $L$ is the number of steps in~\eqref{eq:word}.
When choosing $N$ we require $\varepsilon_N\delta c(1+|\omega_{L-1}|)$ and the physical $C^3$ change of the mirror to tend to zero, as allowed by the last estimates of \secref{words}.
In the window variables the difference of the momentum from $p_0(s)$ tends to zero with two derivatives as $N$ increases.
The actual and nominal normals approach one another with these derivatives by~\eqref{eq:word-mirror}.
As the width shrinks, the graph over $s=s_*+\delta x$ approaches its value at the center, so the two normal components converge in $C^2$ to the same positive constant.
Restriction to the parametrized curves and composition with the inverse principal coordinate give $\gamma\to1$ in $C^2$.
Thus, once $k$ and $\zeta$ have been chosen in \secref{inverse}, all sufficiently late smooth realizations satisfy~\eqref{an:speeds} with strict margins.

\subsection{Chord equations and their periodic obstruction}

Let $R(\theta)=r(\theta)e(\theta)$.
Denote its chord length by $L(\theta,\vartheta)$ and its second partial derivatives by $L_{11},L_{12},L_{22}$.
For an analytic radius extend $L$ to complex arguments by taking the square root of the bilinear squared distance, with the branch positive on the real chords.
The chords of the smooth realization, including those of the two limiting orbits on each arc, have lengths bounded below and angles of incidence bounded away from tangency.
On real chords $|L_{12}|$ is the product of the lengths of the two endpoint derivatives projected onto the chord normal, divided by the chord length.
Thus $|L_{12}|$ is bounded away from zero.
These bounds persist for sufficiently close real data with bounded derivatives on thin complex neighborhoods.
Along a vertical segment in time, the squared chord changes by $O(|\Im t|)$ under the bounds below.
It therefore stays in the right half-plane, selecting a common square-root branch without needing a convex domain in the angular variable.

For the variable paths $z_i=(\theta_i,p_i)$ on one arc we retain the convention $z_m(t)=z_0(t+1)$ and require real values on the real axis.
The $i$th chord has length $\ell_i=L(\theta_i,\theta_{i+1})$ and endpoint errors
\begin{equation}\label{an:edges}
 E_i^0=-\partial_1 L(\theta_i,\theta_{i+1})-p_i,\qquad
 E_i^1=\partial_2 L(\theta_i,\theta_{i+1})-p_{i+1}.
\end{equation}
For nearby real data, vanishing of both errors gives the billiard step by the fixed normal signs and strict convexity.
For complex arguments we need only the chord and its derivatives at the stated pair.

To preserve the periodic orbits, their linearizations and their total lengths, we fix the limits $Z_i^\pm$ and match $r$ to $r_*$ through order two at each distinct limiting impact angle $\theta_\ell$.
All subsequent radial corrections contain the factor
\begin{equation}\label{an:factor}
 P(\theta)=\prod_\ell \sin^4((\theta-\theta_\ell)/2).
\end{equation}
It has no zeros on the buffered working intervals, by the exclusions above.

Let $S_\rho=\{t\in\mathbb C:|\Im t|<\rho\}$.
Below, a holomorphic function of time or angle is taken to be real on the real axis unless stated otherwise.
We use the maximum of the suprema of derivatives through order $j$ as the $C^j$ norm, also for holomorphic functions.
During the iteration the paths are holomorphic on $S_\rho$ and the radius on the angular domain $\Omega_\rho(z)$ defined in~\eqref{an:domains}, with the endpoint limits and jets fixed.
For $J\ge6$ we impose uniform bounds on the $C^J$ norm of the radius and on the constants in the upper estimates of~\eqref{an:weights} through order $J$ on these domains.
On the real axis we keep $r$ close to $r_*$ in $C^J$ and the paths close to $z^*$ in the norm
\[
 \|u\|_{J,w}=\max_{0\le j\le J}\sup_t
            \frac{|\partial_t^j u(t)|}{w(\Re t)}.
\]
Call such data \emph{admissible}.
The real neighborhoods are chosen small enough to preserve all strict geometric inequalities.
For admissible data and small $\rho$ we have
\begin{equation}\label{an:tangent}
 |z_i'(t)\cdot z_i'(t)|\ge c w(t)^2 .
\end{equation}
Here the dot product is bilinear, and the inequality follows by comparison with the real axis using the weighted second derivative bound.

Assume
\[
 |E_i(t)|\le\varepsilon w(t)^2\qquad(t\in S_\rho).
\]
The scalar error
\begin{equation}\label{an:scalar}
 b_i=\theta'_{i+1}E_i^1-\theta'_i E_i^0
    =\ell_i'+p_i\theta'_i-p_{i+1}\theta'_{i+1}
\end{equation}
is $O(\varepsilon w^3)$.
For each arc its sum
\[
 \mathcal B_a(t)=\sum_{j\in\mathbb Z}\sum_{i=0}^{m-1} b_{ai}(t+j)
\]
converges normally and is one-periodic.
Its integral over one period is the sum of the real-line integrals in~\eqref{an:scalar}.
The momentum terms cancel, and the remaining difference of total lengths vanishes by the fixed endpoint data.
Let $g_a$ be the periodic primitive of $-\mathcal B_a$ with mean zero.
For $0<d<\rho/4$ we have
\begin{equation}\label{an:primitive}
 \|g_a\|_{C^2(S_{\rho-d})}\le C\varepsilon/d.
\end{equation}
This follows by integration over a period and Cauchy's estimate on $\mathcal B_a'$.

We now vary the radius in direction $h$ with the paths fixed, denoting this variation by a dot.
In terms of the unit chord vector $v_i=(R(\theta_{i+1})-R(\theta_i))/\ell_i$ we have
\[
 \dot \ell_i=v_i\cdot
 \big(e(\theta_{i+1})h(\theta_{i+1})-e(\theta_i)h(\theta_i)\big),
 \qquad \dot b_i=(\dot\ell_i)' .
\]
For functions $h$ divisible by $P$ define the linear operator
\begin{equation}\label{an:operator}
 (\mathcal L h)_a(t)=\mathcal C\sum_{j\in\mathbb Z}\sum_{i=0}^{m-1}\dot\ell_{ai}(t+j),
 \qquad \mathcal C f=f-\int_0^1 f(x)\,dx .
\end{equation}
Vanishing at the ends gives normal convergence, so we can group the two contributions at each impact.
Before centering, the coefficient of $h(\theta_i(t))$ is
\[
 A_i(t)=e(\theta_i(t))\cdot(v_{i-1}(t)-v_i(t)),\qquad
 v_{-1}(t)=v_{m-1}(t-1).
\]
This formula holds for approximate collision lists and reduces on the original paths to the radial coefficient in~\eqref{an:speeds}.
For a solution of $\mathcal L h=g$ we set
\begin{equation}\label{an:beta}
 f_i=E_i+\dot E_i,\qquad
 \beta_i=\theta'_{i+1} f_i^1-\theta'_i f_i^0.
\end{equation}
Differentiating~\eqref{an:operator} gives the exact cancellation
\begin{equation}\label{an:period}
 \sum_{j\in\mathbb Z}\sum_{i=0}^{m-1}\beta_{ai}(t+j)=0
 \qquad\text{for each }a.
\end{equation}
This identity permits the normal correction of each path to vanish at both ends.
The tangential correction will allow a change of parametrization.
\section{A right inverse for the period equations}\label{sec:inverse}

Each of the eight period equations has a principal passage through its own strip.
We localize the prescribed periodic function in the corresponding time coordinate and correct the loss of holomorphicity by a Cauchy integral.
A secondary passage samples the same function more slowly.
Although the number of samples grows with $k$, two time derivatives give a factor of order $k^{-2}$ in the leading term.

\subsection{Complex neighborhoods of the impacts}

Each principal passage determines a chart on the complex angular cylinder.
For $0<s\le\rho$ write
\[
 \mathcal T_s=\{t:-1<\Re t<3,\ |\Im t|<s\},\qquad Q_a(t)=\theta_{a0}(t)\quad(t\in \mathcal T_s).
\]
For close data on sufficiently thin strips, the real part of $Q_a'$ is bounded away from zero with constant sign, even on a slightly wider real interval.
Integration along line segments gives univalence on $\mathcal T_s$ and upper and lower Lipschitz bounds independent of $s$.
We use an angular lift with real range of length less than $\pi$ on each such chart, possible since all the intervals lie in the shrinking window of Lemma~\ref{lem:words}.

Choose a smooth real $\chi_0$ supported in $(0,2)$ such that
\[
 \sum_{j\in\mathbb Z}\chi_0(x+j)=1\qquad(x\in\R).
\]
Dividing a nonnegative bump positive on an interval longer than one by its periodization gives such a function independently of $k$.
Using the original paths, we fix disjoint closed angular intervals $I_a=[l_a,r_a]$ containing $Q_a(\supp\chi_0)$ with a margin and lying strictly inside $Q_a((0,2))$.
Slightly larger intervals avoid every limiting impact angle, encounter only the prescribed passages and retain the bounds~\eqref{an:speeds}.
The margins persist for nearby paths.
We keep the inverse principal times of each buffer in $(-1,3)$.
By the lower bound on $|u'|$ in~\eqref{an:speeds}, a secondary passage through the buffer lasts at most $8k$ time units.
It therefore contains at most $8k+2$ integer translates of any given real time.

Let $L_\theta$ bound all $|\theta_{ai}'|$ in the admissible class.
To allow for the path corrections of \secref{iteration}, we choose $C_0>2L_\theta+2$ and define the following subsets of the complex angular cylinder.
\begin{equation}\label{an:domains}
 \begin{aligned}
 I_a(s)&=[l_a+s,r_a-s],\\
 \Omega_s^a(z)&=Q_a(\mathcal T_s)\ \cup\
   \{\theta:|\Im\theta|<C_0 s,\ \Re\theta\notin I_a(s)\},\\
 \Omega_s(z)&=\bigcap_a\Omega_s^a(z).
 \end{aligned}
\end{equation}
Take $\rho$ small compared with the fixed margins and use $\Omega_\rho(z)$ for the current radius.
The domains grow with $s$ since $\mathcal T_s$ grows and $I_a(s)$ shrinks.
Let $c_Q>0$ be a common lower Lipschitz bound for the $Q_a$.
At the real preimage of any point of $I_a$, the disk of radius $s'<s$ lies in $\mathcal T_s$.
The image of its boundary stays at distance at least $c_Q s'$ from that point, so univalence gives the disk of radius $c_Q s'$ in the image.
Letting $s'\uparrow s$ yields $\{|\Im\theta|<c_0s\}\subset\Omega_s(z)$ for $0<c_0<\min(c_Q,C_0)$.

Every hit $\theta_{bi}(S_s)$ lies in $\Omega_s(z)$.
For the part over $I_a(s)$ it suffices to treat a principal or a secondary visit by the real exclusions and a small vertical displacement.
The principal visit is already in the chart.
For a secondary visit, lift the vertical segment from real time using $u=Q_a^{-1}\circ\theta_{b0}$.
As long as the lift stays in $\mathcal T_s$ its derivative is $\theta_{b0}'(t)/Q_a'(u(t))$.
The real bound in~\eqref{an:speeds} has a strict margin and the second derivatives are bounded.
While $|u'|<2/k$, the lift moves by at most $2s/k$ from its real initial point.
It stays away from the lateral ends and the derivative ratio changes by $O(s)$.
For small $\rho$ the strict bound thus persists along the segment and $|\Im u|<2s/k$.
For the second derivative we have
\[
 u''(t)=\frac{\theta_{b0}''(t)-Q_a''(u(t))u'(t)^2}{Q_a'(u(t))}.
\]
The fixed third derivative bounds and the lower bound on $|Q_a'|$ give a variation of $O(s)$ from the real axis.
With the inclusion proved, the radius can be evaluated along the whole vertical segment.
The given derivative bounds show that $A_i$ and $\gamma=A_{b0}/(A_{a0}\circ u)$ vary from their real values by $O(s)$ through two derivatives.
The strict margins in~\eqref{an:speeds} give the same upper bounds on the complex strip.
The buffers cover complex hits over $I_a(s)$ whose real-time hits fall just outside.

\begin{figure}[!htbp]
\centering
\begin{tikzpicture}[x=1cm,y=1cm,font=\small,text=mathInk]
 \begin{scope}[shift={(-5.60,0)},x=1.36cm]
  \fill[mathWash] (-1,-.96) rectangle (3,.96);
  \fill[mathAccB!17] (0,-.16) rectangle (2,.16);
  \draw[mathInk!70,line width=.46pt,-{Stealth[length=3.8pt,width=2.6pt]}]
      (-1.12,0) -- (3.21,0) node[below=1pt,mathInk] {$\Re t$};
  \draw[mathAccA,line width=.77pt] (-1,-.96) rectangle (3,.96);
  \foreach \x in {0,2} \draw[mathMuted,densely dotted,line width=.55pt] (\x,-.96) -- (\x,.96);
  \draw[mathAccB,densely dashed,line width=.58pt] (0,.16) -- (2,.16) (0,-.16) -- (2,-.16);
  \node[mathAccA] at (1,.61) {$\mathcal T_s$};
  \node[mathAccB] at (1,-.56) {$|\Im u|<2s/k$};
  \node[left] at (-1,.96) {$s$};
  \node[left] at (-1,-.96) {$-s$};
  \foreach \x in {-1,0,2,3}
    \node[below=1pt] at (\x,-.96) {\footnotesize $\x$};
  \node at (1,-2.22) {(a)};
 \end{scope}
 \begin{scope}[shift={(1.04,0)}]
  \fill[mathWash] (0,1.50) -- (1.88,1.50) -- (1.88,.51) -- (4.48,.51)
    -- (4.48,1.50) -- (6.36,1.50) -- (6.36,-1.50) -- (4.48,-1.50)
    -- (4.48,-.51) -- (1.88,-.51) -- (1.88,-1.50) -- (0,-1.50) -- cycle;
  \foreach \sgn in {-1,1}{
    \begin{scope}[yscale=\sgn]
      \draw[mathAccA,line width=.82pt] (0,1.50) -- (1.88,1.50) -- (1.88,.51) -- (4.48,.51)
        -- (4.48,1.50) -- (6.36,1.50);
      \draw[mathAccB,line width=.72pt,dashed] (0,1.00) -- (1.64,1.00) -- (1.64,.34) -- (4.72,.34)
         -- (4.72,1.00) -- (6.36,1.00);
    \end{scope}
  }
  \draw[mathMuted,line width=.43pt] (0,0) -- (6.36,0);
  \draw[mathInk,line width=.5pt] (1.88,1.03) -- (1.88,1.16) -- (4.48,1.16) -- (4.48,1.03);
  \node[fill=white,inner sep=1.5pt] at (3.18,1.16) {$I_a(s)$};
  \draw[mathInk,line width=.5pt] (1.64,-1.53) -- (1.64,-1.65) -- (4.72,-1.65) -- (4.72,-1.53);
  \node[fill=white,inner sep=1.5pt] at (3.18,-1.65) {$I_a(s-d)$};
  \node[fill=mathWash,text=mathAccA,inner sep=1.3pt] at (3.18,0) {$Q_a(\mathcal T_s)$};
  \node[mathAccA] at (.82,1.24) {$\Omega_s^a$};
  \node[mathAccB] at (5.53,.61) {$\Omega_{s-d}^a$};
  \node at (3.18,-2.22) {(b)};
 \end{scope}
\end{tikzpicture}
\caption{(a) In the principal time coordinate, a secondary visit over the working interval lies in $|\Im u|<2s/k$.
(b) One factor of~\eqref{an:domains} for an affine chart $Q_a$.
When the width decreases from $s$ (solid) to $s-d$ (dashed), $I_a(s)$ expands to $I_a(s-d)$.
The radius is defined on the intersection of all eight factors.}
\label{fig:domains}
\end{figure}
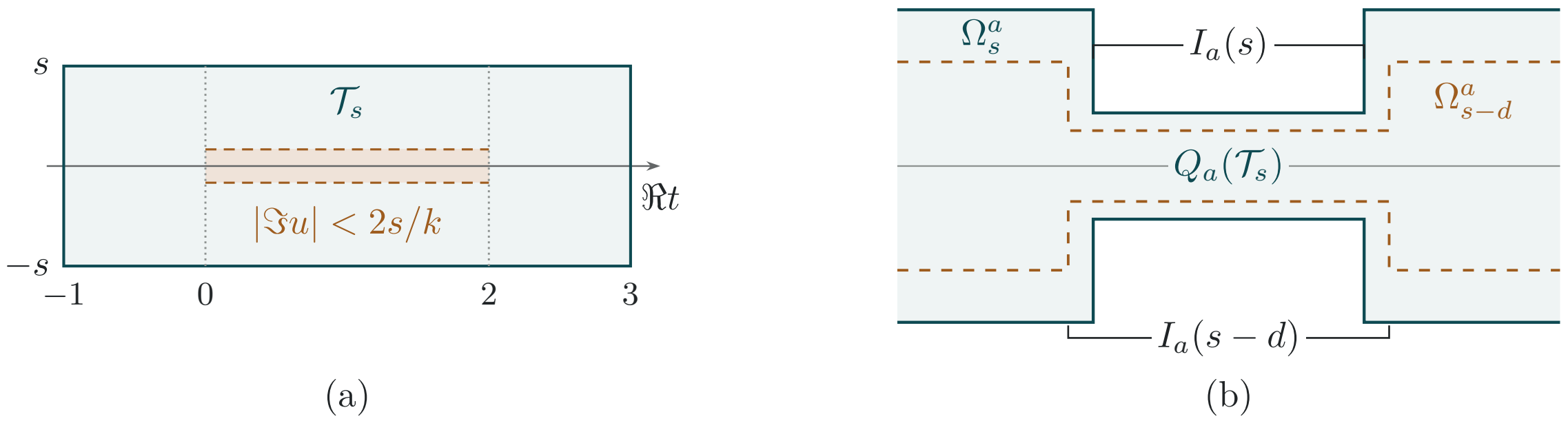

The principal visit can approach the horizontal edges of $\mathcal T_s$, whereas each secondary visit stays in a narrower strip (\figref{domains}).
To move the paths we gain a positive distance from the boundary by decreasing $s$.

More precisely, there is a fixed $c_1>0$ such that for $0<d<s$ and $\|\widetilde z-z\|_{C^0(S_{s-d})}\le c_1d$,
\begin{equation}\label{an:clearance}
 \operatorname{dist}\big(\Omega_{s-d}(\widetilde z),\Omega_s(z)^c\big)\ge c_1d
\end{equation}
whenever both arrays satisfy the path bounds.
The same estimate holds if the new paths satisfy twice the upper bounds and remain in a slightly larger real neighborhood with the same strict geometric inequalities.
Take $c_1<\tfrac14\min(1,c_Q)$ and fix $a$.
Since $I_a(s-d)$ extends $I_a(s)$ by $d$ at both ends, the exterior part of the smaller domain has horizontal clearance $d$ and vertical clearance $C_0d$.
For a point $\widetilde Q_a(t)$ of the smaller chart within horizontal distance $d$ of $I_a(s)$, the fixed real buffers keep $t$ away from the lateral ends of $\mathcal T_s$.
Its distance from the horizontal edges is at least $d$.
Thus for sufficiently small $\rho$,
\[
 \operatorname{dist}\big(\widetilde Q_a(t),Q_a(\mathcal T_s)^c\big)
 \ge c_Q d-|\widetilde Q_a(t)-Q_a(t)|\ge(c_Q-c_1)d .
\]
All other points of the smaller chart have the required clearance in the exterior part since $C_0>2L_\theta+2$.
Intersecting the eight domains gives~\eqref{an:clearance}.

\subsection{Holomorphic localization}\label{sec:localization}

\begin{lemma}[The eight period equations]\label{lem:inverse}
Choose $k$ large enough and then $\zeta$ small enough for this $k$ in~\eqref{an:speeds}.
Fix a smooth realization satisfying these inequalities with a margin and fix the bounds for admissible data.
For $\rho$ sufficiently small and $0<s\le\rho$, let $g=(g_a)$ consist of eight one-periodic holomorphic functions on $S_s$, of mean zero and finite $C^2$ norm.
There is a linear choice of a $2\pi$-periodic holomorphic function $h$ on $\Omega_s(z)$, divisible by $P$, such that $\mathcal L h=g$ and
\begin{equation}\label{an:inverse}
 \|h\|_{C^2(\Omega_s(z))}+\|h/P\|_{C^2(\Omega_s(z))}
 \le C\max_a\|g_a\|_{C^2(S_s)}.
\end{equation}
The bound holds uniformly for admissible data and is independent of $s$.
\end{lemma}

\begin{proof}
Use the maximum $C^2$ norm on the Banach space of vectors $G$ as in the lemma.
For an approximate inverse, define on the principal chart of \figref{domains}
\begin{equation}\label{an:cut}
 H_a(Q_a(t))=\chi_0(\Re t)F_a(t),\qquad
 F_a(t)=\frac{G_a(t)}{A_{a0}(t)P(Q_a(t))}.
\end{equation}
The quotient is needed only on a buffered interval about $\supp\chi_0$ where its denominator is bounded away from zero.
Setting $H_a=0$ elsewhere in $\Omega_s^a(z)$ is consistent on the overlap with the exterior part by the margins in~\eqref{an:domains}.
Since $Q_a$ and $F_a$ are holomorphic, the chain rule gives
\[
 (\partial_{\bar\theta}H_a)(Q_a(t))\,\overline{Q_a'(t)}
   =\partial_{\bar t}(H_a\circ Q_a)(t)
   =\tfrac12\chi_0'(\Re t)F_a(t).
\]

Let $K(\theta)=\tfrac12\cot(\theta/2)$, with singular part $1/\theta$ at zero.
Write $dA$ for planar area and set
\begin{equation}\label{an:cauchy}
 U_a(\theta)=\frac1{2\pi}\int_{\mathcal T_s}
 K(\theta-Q_a(v))Q_a'(v)\chi_0'(\Re v)F_a(v)\,dA(v).
\end{equation}
In this integral the density is zero wherever $\chi_0'$ vanishes.
This is the periodic Cauchy transform of the interior $\bar\partial$ derivative extended by zero outside the chart.
The factor $Q_a'(v)$ in~\eqref{an:cauchy} comes from dividing the Jacobian $|Q_a'(v)|^2$ by $\overline{Q_a'(v)}$.
The identity $\partial_{\bar\theta}(1/\theta)=\pi\delta_0$ gives
$\partial_{\bar\theta}U_a=\partial_{\bar\theta}H_a$ on $\Omega_s^a(z)$.
For a pointwise verification, take a small closed disk contained in this domain.
On its interior the contribution from outside the disk and the regular part of the kernel are holomorphic.
The Cauchy--Pompeiu formula identifies $H_a$ minus the singular integral over the disk with a holomorphic boundary integral.
Thus $H_a-U_a$ is holomorphic on the whole domain.
Conjugation in~\eqref{an:cauchy} shows that real data give real values on the real circle.
Our approximate inverse is
\[
 \mathcal R G=P\sum_a (H_a-U_a).
\]

\smallskip
\noindent\emph{Estimate up to the edges of the time strip.}
At $\theta=Q_a(t)$ write
\[
 K(Q_a(t)-Q_a(v))Q_a'(v)=\frac1{t-v}+W_a(t,v).
\]
The remainder and its first two $t$ derivatives are uniformly bounded.
In fact $(Q_a(t)-Q_a(v))/(t-v)$ is the average of $Q_a'$ on the segment, with modulus bounded below.
Subtracting $Q_a'(v)$ from this average gives a multiple of $t-v$ whose quotient has two bounded derivatives by another integration on that segment.
The remaining regular part of $K$ has bounded derivatives because the angular interval is short.

For the singular term we translate $\Re v$ together with $\Re t$, keeping both imaginary parts fixed.
This leaves $1/(t-v)$ unchanged and moves each horizontal derivative onto the density $\chi_0'(\Re v)F_a(v)$, which has compact horizontal support.
There are no boundary terms, even as $t$ approaches a horizontal edge.
In the part $|\Re(t-v)|<s$ we have $|t-v|<\sqrt5\,s$.
On the complement we bound the kernel by $1/|\Re(t-v)|$, obtaining uniformly for $t\in\mathcal T_s$
\[
 \int_{\mathcal T_s}\frac{dA(v)}{|t-v|}
 \le 2\pi\sqrt5\,s+4s\int_s^4\frac{dx}{x}.
\]
This integrable majorant justifies both differentiations and gives
\begin{equation}\label{an:horizontal}
 \max_{0\le j\le2}\sup_{t\in \mathcal T_s}
 |\partial_{\Re t}^{\,j}(U_a\circ Q_a)(t)|
 \le Cs(1+|\log s|)\|G_a\|_{C^2(S_s)}.
\end{equation}
On the exterior part in~\eqref{an:domains} the distance to the source is bounded below, and the corresponding bounds for $U_a$ are $O(s)\|G_a\|_{C^2}$.
The derivatives in~\eqref{an:horizontal} are horizontal.
For $(H_a-U_a)\circ Q_a$ they equal the complex derivatives by holomorphicity.
Inverting the principal coordinate therefore proves the bound in~\eqref{an:inverse} for $\mathcal R G$ with input $G$.

\smallskip
\noindent\emph{The principal contribution.}
We estimate $\mathcal L\mathcal R G-G$ in the periodic function space.
At the principal passage one has the identity
\[
 \sum_{j:\,t+j\in \mathcal T_s} A_{a0}(t+j)P(Q_a(t+j))H_a(Q_a(t+j))
 = G_a(t)\sum_{j\in\mathbb Z}\chi_0(\Re t+j)=G_a(t).
\]
Here the left side is taken before centering and its summands vanish near the lateral ends of $\mathcal T_s$.
For the corresponding terms from $-P U_a$, estimate~\eqref{an:horizontal} gives an error at most $Cs(1+|\log s|)\|G_a\|_{C^2}$ through two horizontal derivatives.
Only boundedly many translates occur within the principal rectangle.
Near the lateral ends the exterior estimates apply.
Here and below classify each term at the point of evaluation using its real-time hit.
Use the chart formulas on a fixed neighborhood of the source, slightly larger than the support of the cutoff and strictly inside the buffered passage.
On the complement the distance to the source is bounded below for all sufficiently thin strips.
Each estimate holds on a neighborhood of the point, so no indicator function is differentiated.

\smallskip
\noindent\emph{Secondary visits.}
For a visit by arc $b$ to the strip for $a$ other than the principal visit, use the holomorphic function
\[
 \Phi_a(v)=A_{a0}(v)P(Q_a(v))(H_a-U_a)(Q_a(v)).
\]
The contribution at this visit is $\gamma(t)\Phi_a(u(t))$.
By~\eqref{an:cut} and~\eqref{an:horizontal},
\[
 \|\Phi_a\|_{C^2(\mathcal T_s)}
 \le \big(C_{\chi_0}+C s(1+|\log s|)\big)\|G_a\|_{C^2(S_s)} .
\]
In the leading term the coefficient and $P$ cancel before differentiation, leaving exactly $\chi_0(\Re v)G_a(v)$.
We may therefore take $C_{\chi_0}=4\max(1,\|\chi_0\|_{C^2})$, independently of the model and the physical width of its realization.
The second derivative of the contribution is
\[
 \gamma''\Phi_a(u)+2\gamma'\Phi_a'(u)u'
   +\gamma \Phi_a''(u)(u')^2+\gamma \Phi_a'(u)u'' .
\]
For $k\ge4$ the modulus is at most
\[
 \big(8/k^2+(3+4/k)\zeta\big)\|\Phi_a\|_{C^2(\mathcal T_s)}
 \le (8/k^2+4\zeta)\|\Phi_a\|_{C^2(\mathcal T_s)}
\]
by~\eqref{an:speeds}.
At any point the twenty secondary passages contribute at most $20(8k+2)\le170k$ terms.
Thus the part from $\chi_0 G_a$ costs at most
$1360 C_{\chi_0}(k^{-1}+k\zeta)\max_a\|G_a\|_{C^2(S_s)}$.
The part from $U_a$ may use constants depending on the fixed realization.

For all other terms of the $a$-th correction the hits remain a fixed distance from its source.
Only $-P U_a$ occurs there and its derivatives cost $O(s)\|G_a\|_{C^2}$.
The bound survives summation over the infinite tails because $P(\theta_i(t))$ and its first two time derivatives are $O(w^4)$ there by~\eqref{an:weights} and~\eqref{an:factor}.
The other factors have bounded derivatives, with the additional factor $s$ from~\eqref{an:cauchy}, and the remaining real time interval is compact for the fixed realization.

A centered periodic holomorphic function has zero average on every horizontal line.
On each such line the suprema of the function and its first derivative are bounded by the supremum of its second derivative, by integration over one period.
Hence the preceding second derivative estimates give
\begin{equation}\label{an:contraction}
 \|\mathcal L\mathcal R-\mathrm{Id}\|_{C^2\to C^2}
 \le C_*(k^{-1}+k\zeta)+C_{\rm fixed}\,s(1+|\log s|).
\end{equation}
One may take $C_*=1360 C_{\chi_0}$.
The other constant $C_{\rm fixed}$ may depend on the smooth realization and on the fixed derivative bounds.
In particular this constant absorbs the lower bounds for $|Q_a'|$ and $|A_{a0}P(Q_a)|$ on the working intervals through their reciprocals.
We first choose $k$ large and then $\zeta$ small enough that $C_*(k^{-1}+k\zeta)<1/4$.
Once a realization satisfying~\eqref{an:speeds} is fixed, decreasing $\rho$ makes the second term less than $1/4$ for every $0<s\le\rho$.
The Neumann series gives $h=\mathcal R(\mathcal L\mathcal R)^{-1}g$ with~\eqref{an:inverse} on the same strip.
\end{proof}
\section{Analytic approximation of the table}\label{sec:iteration}

\subsection{A quadratic correction}\label{sec:quadratic-correction}
With the choices of Lemma~\ref{lem:inverse}, we measure the size of the chord errors $E_{ai}=(E_{ai}^0,E_{ai}^1)$ in~\eqref{an:edges} by
\[
 \varepsilon=\max_{a,i}\sup_{S_\rho}\frac{|E_{ai}(t)|}{w_a(\Re t)^2}.
\]
In estimates on individual arcs we continue to suppress the index $a$.

\begin{lemma}\label{lem:step}
Let the data be admissible and $0<d<\rho/8<1/8$.
If $\varepsilon d^{-J-2}$ is sufficiently small, one can change the radius by $h$ and the paths by $\Delta z$, preserving the limiting states and the prescribed jets.
On the domains of width $\rho-4d$ the new error is at most $C d^{-4}\varepsilon^2$.
The increments, in $C^J$ for the radius and in the weighted $C^J$ norm for the paths, are bounded by $C_Jd^{-J-2}\varepsilon$.
The constants are uniform as long as the data stay within the fixed bounds.
\end{lemma}

\begin{proof}
\emph{Variation of the radius.}
Applying~\eqref{an:inverse} to the primitives in~\eqref{an:primitive} at width $\rho-d$ gives a single radial correction $h$ satisfying
\begin{equation}\label{an:hbound}
 \|h\|_{C^2(\Omega_{\rho-d}(z))}\le C\varepsilon/d,\qquad
 \|h\|_{C^3(\Omega_{\rho-2d}(z))}\le C\varepsilon/d^2 ,
\end{equation}
where the second bound follows from~\eqref{an:clearance} and Cauchy's estimate.
On the two tails, straight segments to the limiting angles stay in the exterior part of every domain in~\eqref{an:domains}.
The fixed jets give
\[
 |h(\theta_i)|\le C\varepsilon d^{-2}w^3,\qquad
 |h'(\theta_i)|\le C\varepsilon d^{-2}w^2,\qquad
 |h''(\theta_i)|\le C\varepsilon d^{-2}w .
\]
These bounds also hold on the remaining compact time interval since $w$ is bounded below there.
As only the endpoint values of $h$ and $h'$ enter $\dot E_i$, we obtain on $S_{\rho-2d}$
\begin{equation}\label{an:forced}
 |f_i|\le C\varepsilon d^{-2}w^2,\qquad
 |\beta_i|\le C\varepsilon d^{-2}w^3 .
\end{equation}

\smallskip
\noindent\emph{The equations in a moving frame.}
We use the area form $\omega(x,y)=x_1y_2-x_2y_1$ and the momentum vector $e_p=(0,1)$.
On each edge the Hessian of the chord length defines a linear map $T_i:(x,y)\mapsto(X,Y)$ by
\[
 y=-L_{11}x-L_{12}X,\qquad Y=L_{12}x+L_{22}X,
\]
with the derivatives at $(\theta_i,\theta_{i+1})$.
This map is symplectic even for approximate data, as the same mixed derivative occurs in both equations.
To express the two edge errors in the coordinates at the next hit, we introduce
\[
 N_i(a^0,a^1)=e_p a^1-T_i e_p a^0
  =\big(a^0/L_{12},\, a^1+L_{22}a^0/L_{12}\big).
\]
Both matrices and their inverses are bounded by the chord estimates.
Direct differentiation of~\eqref{an:edges} gives
\begin{equation}\label{an:linear}
 \begin{aligned}
 T_i z_i'-z_{i+1}'&=N_i(E_i')=:\Delta_i,\\
 N_i(E_i+dE_i)&=N_i(f_i)+T_i\Delta z_i-\Delta z_{i+1}.
 \end{aligned}
\end{equation}
The vector $\Delta_i$ is the error in transporting the tangent vector to the next collision.
We evaluate $N_i$ at the old edge and use $dE_i$ for the full linear variation under $h,\Delta z$.
Varying the paths contributes the two entries
$-L_{11}\Delta\theta_i-L_{12}\Delta\theta_{i+1}-\Delta p_i$
and $L_{12}\Delta\theta_i+L_{22}\Delta\theta_{i+1}-\Delta p_{i+1}$.
Applying $N_i$ gives the claimed difference, and the same calculation with time derivatives gives the first identity.
Cauchy's estimate yields $|\Delta_i|\le C\varepsilon d^{-1}w^2$.

To separate changes of phase from motion across the path, we use the frame
\[
 l_i=z_i',\qquad n_i=\frac{(-p_i',\theta_i')}{l_i\cdot l_i},
 \qquad \omega(l_i,n_i)=1 .
\]
The lower bound in~\eqref{an:tangent} gives $|n_i|\le C/w$.
Writing $\Delta z_i=l_i\xi_i+n_i\eta_i$, we set
\[
 Y_i=N_i(f_i),\qquad a_i=\omega(T_i n_i,n_{i+1}),\qquad
 c_i=\omega(Y_i,n_{i+1}).
\]
We solve the triangular system
\begin{equation}\label{an:triangle}
 \eta_{i+1}-\eta_i=\beta_i,\qquad
 \xi_{i+1}-\xi_i=c_i+a_i\eta_i .
\end{equation}
The last edge uses $\eta_m(t)=\eta_0(t+1)$ and the analogous convention for $\xi$.

For either right side $r_i(t)$, summing over one return gives the increment $r_{\rm sum}(t)=\sum_{i=0}^{m-1}r_i(t)$ under $t\mapsto t+1$.
We start at $\sum_{j\ge1}r_{\rm sum}(t-j)$ and recover the other entries by forward summation.
In the normal equation the period condition~\eqref{an:period} also expresses this starting value as $-\sum_{j\ge0}r_{\rm sum}(t+j)$.
Using the past sum on the negative tail and the future sum on the positive tail gives $|\eta_i|\le C\varepsilon d^{-2}w^3$ by geometric summation in~\eqref{an:forced}.

In the tangential equation, $|a_i|\le C/w^2$ and $|c_i|\le C\varepsilon d^{-2}w$, so the right side is $O(\varepsilon d^{-2}w)$.
Here the past sum alone suffices.
The phase may approach a periodic function on the positive tail, but its contribution to $\Delta z_i$ decays because $|l_i|=O(w)$.
The sums converge normally on compact sets and give
\begin{equation}\label{an:pathbound}
 |\xi_i|\le C\varepsilon d^{-2},\qquad
 |\Delta z_i|\le C\varepsilon d^{-2} w\qquad(t\in S_{\rho-2d}).
\end{equation}
In particular, both limiting states are unchanged.

\smallskip
\noindent\emph{The remaining error.}
After solving~\eqref{an:triangle}, the only terms left in the linearized equation come from the error $\Delta_i$ in tangent transport.
Symplecticity and~\eqref{an:linear} give
\[
 \begin{aligned}
 T_i n_i&=a_i l_{i+1}
   +\big(1-\omega(\Delta_i,T_i n_i)\big)n_{i+1},\\
 \omega(l_{i+1},Y_i)&=\beta_i+\omega(\Delta_i,T_i e_p)f_i^0 .
 \end{aligned}
\]
The normal coefficient in the first line is $\omega(T_i l_i-\Delta_i,T_i n_i)$, while the second line follows from $\omega(l_{i+1},T_i e_p)=\theta_i'-\omega(\Delta_i,T_i e_p)$.
Substituting~\eqref{an:triangle} into~\eqref{an:linear} now gives exactly
\begin{equation}\label{an:quadratic}
 N_i(E_i+dE_i)=\Delta_i\xi_i+
 \big(\omega(\Delta_i,T_i e_p) f_i^0-\omega(\Delta_i,T_i n_i)\eta_i\big)n_{i+1}.
\end{equation}
This has size $O(\varepsilon^2 d^{-3}w^2)$ by~\eqref{an:forced} and~\eqref{an:pathbound}.

We apply Taylor's formula to~\eqref{an:edges} along $(r+\tau h,z+\tau\Delta z)$, $0\le\tau\le1$.
By~\eqref{an:clearance} with unchanged paths, the old hits on $S_{\rho-3d}$ have clearance at least $c_1d$ in $\Omega_{\rho-2d}(z)$.
Since $\varepsilon d^{-3}$ is small,~\eqref{an:pathbound} keeps the entire segments to the new hits in that domain.
On the tails each segment stays within $O(w)$ of the limiting impact, so the vanishing estimates for $h,h',h''$ hold throughout.

The uniform $C^3$ bounds on the intervening mirrors bound the pure path term by $O((|\Delta z_i|+|\Delta z_{i+1}|)^2)$.
For a mixed term the factor from the mirror variation uses only $h,h',h''$ and is $O(\varepsilon d^{-2}w)$ before multiplication by a path increment.
Two mirror variations give products of $h$ and $h'$ at the endpoints with bounded coefficients.
By~\eqref{an:pathbound} all three contributions are $O(\varepsilon^2d^{-4}w^2)$.
Combining this remainder with~\eqref{an:quadratic} and the uniform bound on $N_i^{-1}$ proves
\begin{equation}\label{an:step}
 \varepsilon_{\rm new}\le C d^{-4}\varepsilon^2 .
\end{equation}

Keep the new data on $S_{\rho-4d}$ and $\Omega_{\rho-4d}(z+\Delta z)$.
By~\eqref{an:clearance},~\eqref{an:hbound},~\eqref{an:pathbound} and Cauchy's estimates,
\begin{equation}\label{an:increments}
 \|h\|_{C^J(\Omega_{\rho-4d}(z+\Delta z))}
 +\max_{a,i,\,0\le j\le J}\sup_{S_{\rho-4d}}
       \frac{|(\Delta z_{ai})^{(j)}|}{w_a}
 \le C_J d^{-J-2}\varepsilon .
\end{equation}
For the second term one first estimates the path derivatives on the smaller time strip, using comparability of the weights over distances at most one.
Once the new paths satisfy the required bounds, apply~\eqref{an:clearance} to the moved domains to obtain the first term.
The choice $C_0>2L_\theta+2$ in \secref{inverse} allows twice the fixed upper bounds in this last application.
The smallness of $\varepsilon d^{-J-2}$ keeps the new paths within these bounds and within the larger real neighborhood used in~\eqref{an:clearance}.
\end{proof}

\subsection{An initial analytic approximation with the endpoint weights}\label{sec:initialization}

\begin{lemma}\label{lem:starting-data}
For every integer $M>J+10$ there are initial data at all sufficiently small widths $\rho$, with uniform derivative bounds and convergence in the real $C^J$ norms, weighted for the paths.
They have the prescribed jets and limits, and their weighted error satisfies
\begin{equation}\label{an:initial}
 \varepsilon_0\le C_M\rho^M .
\end{equation}
\end{lemma}

\begin{proof}
The chord errors decay like $w^2$ because the linear terms at each saddle cancel.
To preserve this cancellation we smooth all path components and the periodic lift of the radius with the same kernel $K_\rho(x)=\rho^{-1}K_0(x/\rho)$.
We take $K_0$ to be a real linear combination of centered normalized Gaussians of distinct widths, with integral one and moments of orders $1,\ldots,M$ zero.
The odd moments vanish by symmetry and the remaining conditions form a Vandermonde system in the squared widths.
For each component $f$ the convolution extends to an entire function
\[
 f_\rho(t)=\int_{\R} K_\rho(t-x)f(x)\,dx .
\]
The angular lifts are bounded by convergence at both ends, and convolution commutes with translation by one, preserving the last edge convention.
Differentiation commutes with convolution as well.
For each fixed $C$ there are constants $C',c>0$ independent of $\rho$ such that
\[
 |K_\rho(t)|\le C'\rho^{-1}\exp\big(-c(\Re t)^2/\rho^2\big)
 \qquad (|\Im t|\le C\rho).
\]
This estimate preserves uniform derivative bounds, including those with weights $w$ and $w^2$ whose ratios grow at most exponentially.
For instance, if $|f|\le w^2$ then $|f_\rho(x+iy)|$ is bounded by
\[
 C'w(x)^2\int_{\R}\rho^{-1}
        \exp(-c v^2/\rho^2+2\max(\tau_-,\tau_+)|v|)\,dv .
\]
Taylor expansion on the real axis and the vanishing moments give errors $O(\rho^M)$ in the same weighted norms using the corresponding higher derivatives.
For a path minus its limit at one end we extend that end's exponential weight to the whole line, where its growth on the opposite half-line controls all bounded derivatives and the function itself.

To restore the two-jet of $r_*$ at $\theta_\ell$, we omit the factor for this node in~\eqref{an:factor} and multiply the remaining product by each of
\[
 1,\qquad \sin(\theta-\theta_\ell),\qquad 1-\cos(\theta-\theta_\ell).
\]
The resulting jets form an invertible triangular matrix at $\theta_\ell$ and vanish at the other nodes.
The correction is $O(\rho^M)$ in every fixed order even on $|\Im\theta|\le C_0\rho$.
We first choose path bounds strictly above the initial ones on $S_\rho$, independently of the radius.
This fixes $L_\theta$ and allows us to choose $C_0$ in~\eqref{an:domains} before bounding the radius derivatives uniformly on $|\Im\theta|\le C_0\rho$.

For one edge let $X_*(t)$ be its pair of original collision states, $Z$ its limit at one end and $\mathcal E_R(X)$ the error at a pair $X$.
For both the original and the smoothed mirror the prescribed jets give $\mathcal E_R(Z)=0$ and $D\mathcal E_R(Z)=\Lambda_Z:=D\mathcal E_{R_*}(Z)$.
Hence near $Z$,
\[
 \mathcal E_R(X)=\Lambda_Z(X-Z)+H_R(X)[X-Z,X-Z],
\]
where $H_R$ is the integral of the second derivative with Taylor weight along $[Z,X]$.
As $\mathcal E_{R_*}(X_*)=0$, the linear term $\Lambda_Z(X_*-Z)$ is $O(w^2)$ with all fixed time derivatives on this tail.
The common kernel of integral one gives
\[
 \Lambda_Z(X_\rho-Z)=K_\rho*[\Lambda_Z(X_*-Z)] .
\]
With the exponential weight extended from this end, the new linear term is $O(w^2)$ on the strip and differs from the old one by $O(\rho^M w^2)$ with derivatives on the real axis.

The same estimates hold for the quadratic term through time order $M$.
On the strip both factors $X_\rho-Z$ are $O(w)$, and on the real line each changes by $O(\rho^M w)$.
The coefficient $H_R$ involves two derivatives of the chord equations and hence uses radius derivatives through order $M+3$.
The smoothing estimates bound these uniformly on the strip and give an $O(\rho^M)$ error at common real arguments.
Moving the arguments in the original coefficient costs the same order by the $C^{M+4}$ bound on $r_*$.
On the remaining compact time interval the unweighted estimates suffice.
Thus the initialized error has real derivatives through order $M-1$ bounded by $C_M\rho^M w^2$ and complex derivative of order $M$ bounded by $C_Mw^2$ throughout $S_\rho$.
Vertical Taylor expansion from the real line proves~\eqref{an:initial}.
\end{proof}

\subsection{Convergence and the invariant circles}

\begin{proof}[Proof of Proposition~\ref{prop:analytic}]
Having chosen $k$ and $\zeta$ as in Lemma~\ref{lem:inverse}, we fix a smooth realization as in \secref{speeds}.
Increasing the given finite order $J$ to at least six, we take $M>J+10$ and start with the data and bounds of Lemma~\ref{lem:starting-data}.
With $\rho_0=\rho$, $d_n=\rho\,2^{-n-4}$ and $\rho_{n+1}=\rho_n-4d_n$, the widths decrease to $\rho/2$.
We fix the constants in the correction estimates by choosing real neighborhoods with strict margins in the geometric inequalities and in the upper bounds through order $J$.
To compare the error with the loss of derivatives in~\eqref{an:increments}, set $A=J+3$ and $a_n=\varepsilon_n d_n^{-A}$.
The quadratic estimate~\eqref{an:step} gives
\[
 a_{n+1}\le 2^A C\,d_n^{A-4}a_n^2 .
\]
As $a_0\to0$ by~\eqref{an:initial} and $A>4$, we may take $\rho$ so small that $a_{n+1}\le a_n/2$ whenever the correction estimates apply.
The increments in~\eqref{an:increments} are then bounded by $C_Jd_n a_n\le C_Jd_0 a_0\,4^{-n}$, with sum tending to zero as $\rho\to0$.
Taking this sum smaller than the margins proves inductively that the hypotheses of Lemma~\ref{lem:step} hold at every step, including the clearance condition for the new domains.

By~\eqref{an:domains} and~\eqref{an:clearance} the radii converge to a holomorphic function on $|\Im\theta|<c_0\rho/2$, and the paths converge on $S_{\rho/2}$ with both limits fixed.
The errors in~\eqref{an:edges} vanish on the real line, giving actual orbits.
Real $C^2$ closeness preserves positive curvature, and the fixed jets preserve the periodic saddles and their linearizations.
As $\rho\to0$ we recover the original radius and paths in real $C^J$, with the weighted norm for the paths.
For any other smooth positive parametrization with lifted polar angle $x+\psi(x)$, we approximate the $2\pi$-periodic $\psi$ in $C^J$ by real trigonometric polynomials.
The angles remain increasing with positive derivative, so composition with the analytic radial graphs gives the required analytic embeddings.

To obtain $C^2$ convergence of the circles as embedded curves, it remains to control the joins at the saddles.
Near each saddle transversality of the finitely many collisions gives $C^{J-1}$ convergence of the returns and their inverses on a fixed neighborhood.
Lemma~\ref{lem:axis} in the common eigenbasis gives $C^2$ convergence of the local stable and unstable parametrizations.
Their centered sum defines a chart in which invariance of the stable axis makes the unstable coordinate transform as $u\mapsto u\,b(u,v)$.
The expanding multiplier and $C^1$ convergence ensure $|b|>1$ uniformly on a smaller common box.
Every orbit staying there in forward time lies on the stable curve, and the reverse assertion holds for the unstable curve.

In disjoint saddle boxes the weighted estimates and exact equations therefore place each tail on its local curve beyond a fixed cut time.
Comparison with the original arcs at the cuts puts the two tails on opposite sides of each saddle.
By~\eqref{an:tangent} each tail has nonzero derivative, so in a graph coordinate it fills the interval up to the saddle monotonically.
The tails thus join smoothly with $C^2$ convergence across the saddle.
On the compact middle pieces, $C^2$ convergence extends one time unit past each cut.
These overlapping charts give small normal graphs over the original circles, with compact separation elsewhere excluding further intersections.

Finally we keep the chart $i$ of \secref{assembly} fixed in physical $(\theta,p)$ coordinates, with domain the disk $W$ of \secref{words}.
The original levels of $i(\Delta_0)$ are compact and transverse, and the return image lies in $i(W)$ with a margin.
Since $m$ is fixed, the maps $i^{-1}B_{\rm new}^m i$ converge in $C^2$ on $\Delta_0$ to $\widehat F_j$.
They preserve planar area since $i^*(d\theta\wedge dp)=\sigma\,dx\wedge dy$ for both tables.
In this chart the four circles converge to the restored ones, and a cutoff extends the outer normal graph to a small ambient diffeomorphism.
The enclosed closed disk and its first $m-1$ images remain close to the old compact levels, preserving the separation and collar inequalities.
Lemma~\ref{lem:model} now applies to the return.
\end{proof}
\begin{proof}[Proof of Theorem~\ref{thm:analytic}]
By \secref{assembly} the given neighborhood contains a positively curved smooth table with a return in the prescribed collar satisfying~\eqref{an:speeds}.
For sufficiently large $J$ a real $C^J$ ball about this table still lies in the neighborhood.
Proposition~\ref{prop:analytic} gives a real analytic table in this ball with the same return time, disjoint levels and four invariant circles in the collar.
The lifted cone estimate~\eqref{eq:cone} applies to this return as well.
Thus~\eqref{eq:entropy-transfer} and the recurrence argument of \secref{assembly} give both bounds in~\eqref{eq:main}.
\end{proof}
\medskip
\noindent\textbf{AI use declaration.}
The problem formulation, overall proof architecture (including the equal-action grazing connection, the reserved-reflection shear approximation, and the simultaneous chord-equation framework for the analytic theorem), and the final manuscript were conceived, directed, and verified line by line by the authors, who take full responsibility for the correctness of all proofs and citations.
During exploratory work, we used GPT-6.3~Astra and Claude~Opus~5.5 in agentic workflows under close human steering.
These systems were particularly helpful in constructing counterexamples that ruled out early dead-end approaches (such as single-speed optical restoration, uncontrolled cross-circle secondary visits in complex strips, and naive single-Gaussian path smoothing at the saddles), and contributed to technical constructions and estimates in the all-order derivative recursion (\S\ref{sec:all-orders}), the periodic Cauchy-transform right inverse (\S\ref{sec:localization}), and the moving-frame reduction and vanishing-moment kernel initialization (\S\ref{sec:quadratic-correction}--\S\ref{sec:initialization}).
They were also used to cross-check algebraic estimates, polish the exposition, and help with the TikZ code for the figures.

\Needspace{7\baselineskip}
\medskip
\noindent\textbf{Author contributions.}
Ren Asagiri constructed counterexamples that ruled out several preliminary approaches and helped develop alternative proof strategies.
Bo Chen developed the main arguments for Theorems~\ref{thm:main} and~\ref{thm:analytic}, using AI tools to explore possible approaches and identify key steps in the proofs.
His work focused on the equal-action construction near grazing, the reserved-reflection approximation, and the simultaneous restoration of the eight heteroclinic connections.
Yixiong Chen helped shape the direction of the research and provided guidance on several key mathematical difficulties.
All three authors contributed to discussions throughout the development of the proofs.

\medskip
\noindent\textbf{Formalization in Lean~4.}
The proofs at \href{https://github.com/bochencs/convex-billiards-lean/tree/bf31a6d1b9ecfd92c5a09edd94233d37cc74a95a}{\nolinkurl{github.com/bochencs/convex-billiards-lean}} cover the approximation of symplectic plane diffeomorphisms by first returns near grazing.
Assuming the planar realization, area-preserving extension and crossing geometry of \secref{model}, they give Theorem~\ref{thm:main} with both bounds in~\eqref{eq:main}.
For Theorem~\ref{thm:analytic} they include estimates for the quadratic correction and the smoothing kernel.

\renewcommand{\bibliofont}{\small\raggedright}
\providecommand{\bysame}{\leavevmode\hbox to3em{\hrulefill}\thinspace}
\providecommand{\MR}{\relax\ifhmode\unskip\space\fi MR }
\providecommand{\MRhref}[2]{%
  \href{http://www.ams.org/mathscinet-getitem?mr=#1}{#2}
}
\providecommand{\href}[2]{#2}

\par\bigskip\bigskip

\begin{thebibliography}{10}

\bibitem{Analytic}
Inmaculada Baldom{\'a}, Anna Florio, Martin Leguil, and Tere M.-Seara, \emph{Chaoticity of generic analytic convex billiards}, \href{https://arxiv.org/abs/2605.19897v1}{arXiv:2605.19897v1}, 2026.

\bibitem{BerAnalytic}
Pierre Berger, \emph{{\href{https://doi.org/10.5802/jep.224}{Coexistence of chaotic and elliptic behaviors among analytic, symplectic diffeomorphisms of any surface}}}, Journal de l'{\'E}cole polytechnique --- Math{\'e}matiques \textbf{10} (2023), 525--547.

\bibitem{Berger}
\bysame, \emph{{\href{https://doi.org/10.1137/25M1810787}{Wild Dynamics on Manifolds}}}, Proceedings of the International Congress of Mathematicians 2026, Volume 5: Invited Lectures (Sections 9--11), Society for Industrial and Applied Mathematics, July 2026, pp.~24--41.

\bibitem{BT}
Pierre Berger and Dmitry Turaev, \emph{{\href{https://doi.org/10.1016/j.aim.2019.04.002}{On {Herman}'s positive entropy conjecture}}}, Advances in Mathematics \textbf{349} (2019), 1234--1288, Corrigendum appended to \href{https://arxiv.org/pdf/1704.02473v2\#page=53}{arXiv:1704.02473v2}.

\bibitem{Generators}
\bysame, \emph{{\href{https://doi.org/10.1007/s11856-024-2709-7}{Generators of groups of {Hamiltonian} maps}}}, Israel Journal of Mathematics \textbf{267} (2025), 237--252.

\bibitem{Bes}
M{\'a}rio Bessa, Gianluigi {Del Magno}, Jo{\~a}o {Lopes Dias}, Jos{\'e}~Pedro Gaiv{\~a}o, and Maria~Joana Torres, \emph{{\href{https://doi.org/10.1016/j.aim.2024.109592}{Billiards in generic convex bodies have positive topological entropy}}}, Advances in Mathematics \textbf{442} (2024), 109592.

\bibitem{Bun}
L.~A. Bunimovich, \emph{{\href{https://doi.org/10.1007/BF01197884}{On the ergodic properties of nowhere dispersing billiards}}}, Communications in Mathematical Physics \textbf{65} (1979), no.~3, 295--312.

\bibitem{Callis}
Keagan~G. Callis, \emph{Absolutely periodic billiard orbits of arbitrarily high order}, \href{https://arxiv.org/abs/2209.11721v1}{arXiv:2209.11721v1}, 2022.

\bibitem{Chen}
Bo~Chen, \emph{{\href{https://github.com/bochencs/pc0690-positive-entropy-smooth-billiards-near-ellipse/blob/3246f0362baf3d7e87cd2d225619c5506ad886eb/PROOF.md}{Positive metric entropy by deforming an elliptical mirror}}}, \href{https://openrsi.foundation/openrsi-physics/\#commons/p/PC-690}{Physics Commons, problem~PC-690}, \href{https://github.com/OpenRSI-Foundation/physics-commons/issues/2751}{GitHub issue~\#2751}, 2026.

\bibitem{Don91}
Victor~J. Donnay, \emph{{\href{https://doi.org/10.1007/BF02101504}{Using integrability to produce chaos: billiards with positive entropy}}}, Communications in Mathematical Physics \textbf{141} (1991), no.~2, 225--257.

\bibitem{Don03}
\bysame, \emph{{\href{https://www.mathnet.ru/eng/znsl988}{Creating transverse homoclinic connections in planar billiards}}}, Zap. Nauchn. Sem. S.-Peterburg. Otdel. Mat. Inst. Steklov. (POMI) \textbf{300} (2003), 122--134.

\bibitem{Fan}
Wentao Fan and Boris Hasselblatt, \emph{{\href{https://doi.org/10.5802/mrr.28}{Strictly convex ergodic billiards}}}, Mathematics Research Reports \textbf{7} (2026), 71--79.

\bibitem{Glut}
Alexey Glutsyuk, \emph{{\href{https://doi.org/10.1017/etds.2023.42}{On infinitely many foliations by caustics in strictly convex open billiards}}}, Ergodic Theory and Dynamical Systems \textbf{44} (2024), no.~5, 1418--1467.

\bibitem{Gut03}
Eugene Gutkin, \emph{{\href{https://doi.org/10.1070/RD2003v008n01ABEH000222}{Billiard dynamics: a survey with the emphasis on open problems}}}, Regular and Chaotic Dynamics \textbf{8} (2003), no.~1, 1--13.

\bibitem{Gut12}
\bysame, \emph{{\href{https://doi.org/10.1063/1.4729307}{Billiard dynamics: an updated survey with the emphasis on open problems}}}, Chaos \textbf{22} (2012), no.~2, 026116.

\bibitem{HP}
Morris~W. Hirsch and Charles~C. Pugh, \emph{{\href{https://doi.org/10.1090/pspum/014/0271991}{Stable manifolds and hyperbolic sets}}}, Global Analysis, Proceedings of Symposia in Pure Mathematics, vol.~14, American Mathematical Society, Providence, RI, 1970, pp.~133--163.

\bibitem{Jin}
Kaiwen Jin, \emph{{\href{https://github.com/yuiyuiui/AIM/blob/de9d882f1708de76c20dd6bf9afd78a224a3e13d/research/solutions/143-positive-entropy-billiards-near-ellipse/paper.tex}{Positive metric entropy for billiards near a fixed ellipse}}}, \href{https://github.com/MColbrook/AIM/blob/b2ec0fac559f532fc0ed04fce81deea0ce07c68b/problems/143-positive-entropy-billiards-near-ellipse.md}{AIM, problem~143}, \href{https://github.com/MColbrook/AIM/pull/201}{GitHub pull~request~\#201}, 2026.

\bibitem{KH}
Anatole Katok and Boris Hasselblatt, \emph{{\href{https://doi.org/10.1017/CBO9780511809187}{Introduction to the Modern Theory of Dynamical Systems}}}, Encyclopedia of Mathematics and its Applications, vol.~54, Cambridge University Press, Cambridge, 1995.

\bibitem{Knill}
Oliver Knill, \emph{Some intriguing open problems in {Hamiltonian} dynamics}, \href{https://people.math.harvard.edu/~knill/seminars/intr/}{Talk at Montana State University, Bozeman, October 19}, 2000.

\bibitem{Laz}
V.~F. Lazutkin, \emph{{\href{https://doi.org/10.1070/IM1973v007n01ABEH001932}{The existence of caustics for a billiard problem in a convex domain}}}, Mathematics of the USSR-Izvestiya \textbf{7} (1973), no.~1, 185--214.

\bibitem{MM}
Shahla Marvizi and Richard Melrose, \emph{{\href{https://doi.org/10.4310/jdg/1214437138}{Spectral invariants of convex planar regions}}}, Journal of Differential Geometry \textbf{17} (1982), no.~3, 475--502.

\bibitem{Str}
Jean-Marie Strelcyn, \emph{{\href{https://doi.org/10.4064/cm-62-2-331-345}{The ``coexistence problem'' for conservative dynamical systems: a review}}}, Colloquium Mathematicum \textbf{62} (1991), no.~2, 331--345.

\bibitem{Tur}
Dmitry Turaev, \emph{{\href{https://doi.org/10.1088/0951-7715/16/1/308}{Polynomial approximations of symplectic dynamics and richness of chaos in non-hyperbolic area-preserving maps}}}, Nonlinearity \textbf{16} (2003), no.~1, 123--135.

\end{thebibliography}
\end{document}